\documentclass[12pt]{article}
\usepackage{amsmath, amssymb, amsthm}
\numberwithin{equation}{section}
\usepackage{geometry}
\usepackage{xcolor}
\usepackage{graphicx}
\usepackage{hyperref}
\usepackage{amssymb, amsthm,amsfonts, amsmath,color}
\usepackage{amstext}
\newtheorem{theorem}{Theorem}[section]
\newtheorem{lemma}[theorem]{Lemma}
\newtheorem{proposition}[theorem]{Proposition}
\newtheorem{corollary}[theorem]{Corollary}
\newtheorem{remark}[theorem]{Remark}

\definecolor{darkblue}{rgb}{0,0,0.75}
\definecolor{darkred}{rgb}{0.75,0,0}

\begin{document}

\title{Energy quantization identity for $n$-Laplace equations and refined blow-up analysis for the Trudinger–Moser functional on the unit ball}
\author{Rou Jiang, Jianwei Xue and Maochun Zhu}
\date{}
\maketitle

\begin{abstract}
Let $n\geq 2$ be an integer and let $B$ be the unit ball in $\mathbb{R}^n$.
We first establish an energy quantization identity for sequences of
positive radial solutions to a class of $n$-Laplace equations with
uniform critical exponential growth. We then carry out a refined blow-up analysis for
positive critical points of the Trudinger--Moser functional
\begin{equation*}
M(u)=\int_{B}\left(e^{\alpha_n|u|^{\frac{n}{n-1}}}-1\right)dx
\end{equation*}
restricted to the constraint manifold
\begin{equation*}
E_{\alpha}:=\left\{u\in W_0^{1,n}(B):
\|u\|^n:=\int_{B}|\nabla u|^{n}dx=\alpha\right\},
\end{equation*} where $\alpha_n$ is the sharp constant in the Trudinger--Moser inequality. Without assuming any a priori bound on the constraint level $\alpha$, we prove that blow-up can occur only at the critical Trudinger–Moser energy level. More precisely, if a sequence $\{u_k\}$ of positive 
constrained critical points blows up, then $\|u_k\|\rightarrow 1.$ Moreover, $u_k\rightharpoonup 0$ in $W_0^{1,n}(B)$ and 
$u_k\rightarrow 0$ in $C_{\mathrm{loc}}^{1}(B\setminus\{0\})$. Furthermore, we establish a higher-order asymptotic expansion 
of the rescaled blow-up solutions with quantitative remainder 
estimates on expanding domains, which in turn yields a refined 
asymptotic estimate for the Dirichlet energy of blowing-up 
sequences of positive critical points. As an application, we prove the existence of a finite threshold $\alpha^*>1$ such that $M|{E_\alpha}$ admits at least two distinct positive critical points for every $\alpha\in(1,\alpha^*)$ and no positive critical points for $\alpha>\alpha^*$. Our results for the constrained functional provide higher-dimensional counterparts to the energy quantization theorem of Malchiodi and Martinazzi (2014, JEMS) and the refined energy estimates and multiplicity result of Mancini and Martinazzi (2017, CVPDE) on the unit disk.
\end{abstract}


\section{Introduction}

Let $\Omega \subset \mathbb{R}^{n}$, $n\geq 2$, be a bounded smooth domain.
For $1\leq p<n$, the Sobolev embedding $W_{0}^{1,p}(\Omega )\hookrightarrow
L^{np/(n-p)}(\Omega )$ holds, whereas the embedding of $W_{0}^{1,n}(\Omega )$
into $L^{\infty }(\Omega )$ fails. In this limiting case $p=n$, one knows
from the work of Yudovi\v{c} \cite{Yudovi}, Poho\v{z}aev \cite{Poho} and Trudinger \cite{Trudinger} that $%
W_{0}^{1,n}(\Omega )$ can be imbedded into the Orlicz space $L_{\phi
_{n}}\left( \Omega \right) $ with $\phi _{n}\left( t\right) =\exp \left(
\left\vert t\right\vert ^{\frac{n}{n-1}}\right) -1$. This result was
subsequently sharpened by Moser \cite{Moser}, which can be stated as follows
\begin{equation}
\sup_{\substack{ u\in W_{0}^{1,n}(\Omega ), \left\Vert \nabla
u\right\Vert _{L^{n}(\Omega )}\leq 1}}\int_{\Omega }e^{\alpha _{n}\left\vert
u\right\vert ^{\frac{n}{n-1}}}dx<\infty,
\label{TMineq}
\end{equation}%
where $\alpha _{n}=n\omega _{n-1}^{1/(n-1)}$ and $\omega _{n-1}$ denotes the
surface measure of the unit sphere in $\mathbb{R}^{n}$. The constant $\alpha
_{n}$ is sharp in the sense that the supremum in \eqref{TMineq} becomes
infinite if $\alpha _{n}$ is replaced by any larger constant.

A natural question arising from \eqref{TMineq} concerns the 
existence of extremals for the Trudinger--Moser functional
\begin{equation*}
M(u):=\int_{\Omega}\left(e^{\alpha_n|u|^{\frac{n}{n-1}}}
-1\right)dx,
\end{equation*}
restricted to the constraint manifold
\begin{equation*}
E_{\alpha}:=\left\{u\in W_0^{1,n}(\Omega):
\|u\|^n:=\int_{\Omega}|\nabla u|^n dx=\alpha\right\}.
\end{equation*}
In the subcritical regime $0<\alpha<1$, the existence of 
a maximizer of $M|_{E_\alpha}$ follows from standard 
compactness arguments. At the critical level $\alpha=1$, 
however, establishing the existence 
of extremals becomes considerably more delicate owing to the 
possible loss of compactness of Palais--Smale sequences.   The first breakthrough was achieved by Carleson and Chang 
\cite{CarlesonChang}, who established the existence of 
extremals on the unit ball in $\mathbb{R}^n$. In dimension 
two, Struwe \cite{Struwe} proved attainability for domains 
close to a disk, and Flucher \cite{Flucher} subsequently 
extended this result to arbitrary bounded planar domains. 
The higher-dimensional counterpart was later obtained 
by Lin \cite{Lin}.  

In the supercritical regime $\alpha>1$, the functional 
$M|_{E_\alpha}$ is unbounded from above and hence admits 
no global maximizers. Nevertheless, it is natural to ask 
whether other critical points, such as local maximizers 
or saddle points, exist. In dimension two, Struwe 
\cite{Struwe} established the existence of at least two 
critical points for almost every 
$\alpha\in(1,\Lambda^*(\Omega))$, where 
$\Lambda^*(\Omega)>1$. Using a parabolic flow approach, Lamm, Robert and Struwe
\cite{LammRobertStruwe} subsequently extended this result
to every $\alpha$ in the same interval.
Furthermore, by means of the Lyapunov--Schmidt reduction,
del Pino, Musso and Ruf \cite{del Pino12} characterized
some of these critical points as one-peak bubbling
solutions that blow up as $\alpha\searrow 1$.
In the same work, when $\Omega$ is a radially symmetric
annulus, they constructed multi-peak critical points
for every positive integer $l$ and every
$\alpha\in(l,\Lambda_l^*(\Omega))$,
where $\Lambda_l^*(\Omega)>l$.
These results suggest that the topology of the underlying
domain plays an important role in the existence of
positive critical points in the supercritical regime.
More recently, Malchiodi, Martinazzi and Thizy
\cite{MalchiodiMartinazziThizy} established the existence
of positive critical points at arbitrary positive energy
levels on smoothly bounded non-contractible planar domains.

\bigskip
  
 In dimension two, to understand the loss of compactness in the critical and supercritical regimes $\alpha\geq 1$, Adimurthi and Struwe \cite{AdimurthiStruwe} studied families of solutions to semilinear elliptic equations with critical exponential growth (behaving like
$e^{4\pi u^2}$ at infinity) and characterized their possible blow-up behavior at the minimal energy level ($\alpha$ close to $1$)    where only a single-bubble phenomenon can occur.
   Based on this blow-up analysis, Adimurthi and Druet \cite{Adimurthi-Druet} established an improvement  of the Trudinger-Moser 
inequality involving the $L^2$ norm. It is worth noting that the blow-up analysis has become a fundamental tool in the 
study of Trudinger-Moser type inequalities and their 
attainability (see, e.g., \cite{Chenluzhu,Li2,liruf,Luzhu-09,Wang Xia 2012,Yang06}). 

Druet \cite
{Druet} subsequently extended the blow-up analysis to the multi-bubble setting, and established an energy quantization result under
suitable assumptions on the nonlinearities. More precisely, he showed that any sequence of solutions $u_{k}$
with uniformly bounded Dirichlet energy satisfies, up to a subsequence,  $u_{k}\rightharpoonup u_{\infty }$ in $H_{0}^{1}\left( \Omega \right) $, where $u_{\infty }$ is a solution to the corresponding limit equation. Furthermore, there exists a nonnegative integer $N$ such that
\begin{equation*}
\lim_{k\rightarrow \infty }\int_{\Omega }\left\vert \nabla u_{k}\right\vert
^{2}dx=\int_{\Omega }\left\vert \nabla u_{\infty }\right\vert ^{2}dx+ N.
\end{equation*}%
Later, Druet and Thizy \cite{DruetThizy}  obtained a refined energy quantization result for
sequences of positive solutions to  semilinear elliptic equations with critical exponential growth of the form
\begin{equation}
\left\{
\begin{alignedat}{2}
-\Delta u_{k} &= \lambda_{k}f_{k}u_{k}e^{4\pi u_{k}^{2}}
&   \  \   &\text{in }\Omega,\\
u_{k} &= 0
&&\text{on }\partial\Omega,
\end{alignedat}
\right.
\label{2dim}
\end{equation}
where $\{\lambda _{k}\}$ is some sequence of positive real numbers and $\{f_k\}$ is some sequence of smooth functions in $\overline{\Omega}$. Under suitable assumptions on $f_{k}$ and the
uniform energy bound%
\begin{equation*}
\underset{k}{\sup }\int_{\Omega }\left\vert \nabla u_{k}\right\vert
^{2}dx<\infty \text{,}
\end{equation*}%
they proved that if $\left\vert \left\vert u_{k}\right\vert \right\vert
_{L^{\infty }\left( \Omega \right) }\rightarrow +\infty $, then, up to a
subsequence,%
\begin{equation*}
\lambda _{k}\rightarrow 0\text{, \ \  }u_{k}\rightharpoonup 0\text{ \ \ in }H_{0}^{1}(\Omega )\text{,}
\end{equation*}%
and there exist $N$ distinct points $x_{1},\dots ,x_{N}\in \Omega $
such that 
\begin{equation*}
\left\vert \nabla u_{k}\right\vert ^{2}dx\rightharpoonup 
\sum_{i=1}^{N}\delta _{x_{i}}\text{, \ }\int_{\Omega }\left\vert \nabla
u_{k}\right\vert ^{2}dx\rightarrow   N\text{.\ }
\end{equation*}

It is worth emphasizing that in the work \cite{MalchiodiMartinazzi},
Malchiodi and Martinazzi obtained a sharper quantization result for the equation (\ref%
{2dim})  in the special case $f_{k}\equiv1$ and $\Omega=B$  by means of a refined blow-up analysis.  In particular, they proved that, whenever blow-up occurs, the weak limit necessarily satisfies $u_0\equiv0$ and the concentration corresponds to exactly one bubble, i.e., $N=1$, without imposing any uniform bound on the Dirichlet energies. This energy quantization result enabled them to establish the nonexistence of positive critical points of the constrained Trudinger-Moser functional on the unit disk at sufficiently high energy levels.

In a subsequent work, Mancini and Martinazzi \cite{ManciniMartinazzi} further refined this blow-up analysis by developing higher-order asymptotic expansions of the critical points $u_k$ at large scales. This refined analysis yields a remarkably precise estimate of the Dirichlet energy, providing a more precise description of how the Dirichlet energy approaches its limiting value.  More precisely,  assume $$c_k := \max_{B} u_k \to \infty,  \text{ as } k \to \infty.$$ Then $$1 + \frac{1}{16\pi^2c_k^4} + o(c_k^{-4}) \leq \|\nabla u_k\|_{L^2}^2 \leq 1 + \frac{3}{32\pi^2c_k^4} + o(c_k^{-4}).$$
This sharp energy estimate provides an alternative approach to the existence theory for extremals of the Trudinger-Moser inequality on the unit disk, yielding a new proof of the Carleson-Chang existence result.

The works \cite{MalchiodiMartinazzi} and \cite{ManciniMartinazzi} provide a deeper understanding of blow-up behavior, revealing not only how solutions concentrate but also how their energies approach the limiting value. These refined blow-up techniques developed there  have played an important role in studying the  nonexistence of extremals for various perturbed Trudinger--Moser maximization problems. For example, based on the refined blow-up analysis, Mancini and Thizy \cite{Man2} obtained a nonexistence result for the Adimurthi-Druet inequality on bounded planar domains. Furthermore,
using a similar approach, Thizy \cite{Thi} established sharp criteria for the existence and nonexistence of extremals for the following perturbed Trudinger-Moser functional on $\Omega\subset\mathbb{R}^{2}$:
\[
S_{g,4\pi}\left(  \Omega\right)  :=\underset{u\in H_{0}^{1}(\Omega),\left\vert
\left\vert \nabla u\right\vert \right\vert _{L^{2}\left(  \Omega\right)  }%
^{2}\leq1}{\sup}\int_{\Omega}\left(  1+g\left(  u\right)  \right)  \exp\left(
4\pi u^{2}\right)  dx,
\]
where $g$ satisfies $g\left(  t\right)  \rightarrow0$ as $t\rightarrow\infty$. Recently,  Hashizume \cite{Has} and Chen et al. \cite{CJZ-SIAM}  further applied the refined blow-up techniques to characterize the existence and nonexistence of extremals for the following  $L^{p}$ perturbed maximization problem \begin{equation*}S_{\Omega}(\lambda,p)=\underset{u\in H_{0}^{1}(\Omega),\left\vert \left\vert \nabla u\right\vert \right\vert _{L^{2}\left(\Omega\right)  }^{2}\leq1}{\sup}\int_{\Omega}\left(  e^{4\pi u^{2}}-1-\lambda|u|^{p}\right)  dx. \end{equation*}

In higher dimensions, Adimurthi and Yang
\cite{AdimurthiYang} studied the multi-bubble
phenomena and obtained an energy quantization  inequality for
$n$-Laplacian equations under suitable uniform
critical exponential growth assumptions.
However, to the best of our knowledge,
both the corresponding energy identity and the refined blow-up analysis in higher
dimensions remain open (see the open problem 4 in \cite{ManciniMartinazzi}). In the present work, we address both problems in the radial setting.

Our first objective is to investigated the energy quantization identity for positive radial solutions of the class of $n$-Laplace equations with uniform critical exponential growth considered by Adimurthi and Yang \cite{AdimurthiYang}. Our first main result reads as follows.

\begin{theorem}\label{th4.1}
Let $n\geq 2$ and let $\{f_k\}$ be a sequence of functions
with uniform exponential critical growth on $B$ (see Section 2 for the definition).
Suppose that $\{u_k\}\subset W_0^{1,n}(B)$ is a sequence
of positive radial weak solutions of
\begin{equation}\label{eq:rq-original}
-\Delta_n u_k=f_k(x,u_k)u_k^{n-2}
\quad\text{in }B.
\end{equation}
Assume that the corresponding energy levels  $J_k(u_k)$ (see \eqref{1214add1} for its definition) converge to some  $\beta\in\mathbb{R}$. Then, after passing to a subsequence, $u_k\rightharpoonup u_0$
in $W_0^{1,n}(B)$, where $u_0$ is a nonnegative radial
weak solution of
\[
-\Delta_n u_0=f_0(x,u_0)u_0^{n-2}
\quad\text{in }B.
\]
Moreover, there exists $m\in\mathbb{N}$ such that
\begin{equation}\label{eq:rq-energy}
\int_B|\nabla u_k|^n\,dx
=\int_B|\nabla u_0|^n\,dx
+mn^{n-1}\omega_{n-1}+o(1),
\end{equation}
and
\begin{equation}\label{eq:rq-identity}
J_k(u_k)=J_0(u_0)+mn^{n-2}\omega_{n-1}+o(1).
\end{equation}
Furthermore,
\begin{equation}\label{eq:rq-measures}
|\nabla u_k|^ndx
\rightharpoonup
|\nabla u_0|^n\,dx+mn^{n-1}\omega_{n-1}\delta_0
\end{equation}
in the sense of measures. 

In particular, if $m=0$, then $u_k\to u_0$ strongly in $W_0^{1,n}(B)$, while 
if $u_k(0)\to+\infty$, then $m\geq 1$.
\end{theorem}

The main challenge in passing from the energy quantization
inequality of Adimurthi and Yang~\cite{AdimurthiYang} to an
identity in the radial setting is to determine the exact mass
of each bubble and to show that the mass in the annuli between
successive concentration scales tends to zero. To overcome this difficulty, we draw inspiration from the
radial blow-up analysis of Lamm, Robert and
Struwe~\cite{LammRobertStruwe} and Naimen~\cite{Naimen}
in dimension two. In logarithmic radial coordinates
$s=\log r$, we set $U_k(s)=u_k(e^s)$, in view of the divergence
structure of the radial $n$-Laplacian we
introducing the auxiliary radial quantity
\[
P_k(s)=(-U_k'(s))^{n-1}\text{ with } U_k(s)=u_k(e^s).
\]
The usefulness of this auxiliary quantity is twofold.
On the one hand, the product of the solution $U_k$
and the auxiliary quantity $P_k$ provides a natural
measure of the nonlinear mass accumulating near each
concentration scale. Its local monotonicity allows us
to compute the exact mass of each bubble through a
suitable change of variables. On the other hand,
the monotonicity of $P_k$ itself provides sufficient
control over the decay of the solutions to show that
the nonlinear mass in the intervening annuli tends
to zero.

Theorem \ref{th4.1} identifies the origin as the only possible point of concentration. In the blow-up case, it leaves open whether the multiplicity \(m\) in \eqref{eq:rq-measures} can exceed one and whether the weak limit can be nonzero.

Our second objective is to obtain a more precise description of the blow-up behavior of positive solutions to a particular \(n\)-Laplace equation with critical exponential growth. This equation arises naturally as the Euler–Lagrange equation associated with the constrained Trudinger–Moser functional \(M|_{E_\alpha}\) on the unit ball \(B\). More precisely, for each \(k\), let \(u_k\) be a positive critical point of \(M|_{E_{\alpha_k}}\). Then, for some \(\lambda_k>0\), \(u_k\) satisfies
\begin{equation} \label{eq of uk}
    \begin{cases}-\Delta_n u = \lambda_k u^{\frac{1}{n-1}} e^{\alpha_n u^{\frac{n}{n-1}}} & \text{in } B, \\u = 0 & \text{on } \partial B, \\\int_{B} |\nabla u|^n  dx = \alpha_k,\end{cases}
\end{equation}
where $\lambda_k>0$ and $\Delta_{n}u=\operatorname{div}\left( \left\vert\nabla
u\right\vert^{n-2}\nabla u\right)$ denotes the $n$-Laplacian operator. 

By Serra’s symmetry theorem (see \cite{Serra1}), every positive solution of \eqref{eq of uk} is radially symmetric and radially nonincreasing. For this particular nonlinearity, we are able to establish a stronger energy quantization result without imposing any a priori bound on the Dirichlet energies \(\alpha_k\). More precisely, we obtain the following higher-dimensional counterpart of the energy quantization theory of Malchiodi and Martinazzi \cite{MalchiodiMartinazzi}.
\begin{theorem}
\label{Th1.1} Let $u_{k}$ be a sequence of positive solutions of 
\eqref{eq
of uk} with parameters $\lambda _{k}$ and $\alpha _{k}$. Then, up to
extracting a subsequence, one of the following alternatives holds as $%
k\rightarrow \infty $:

\begin{itemize}
\item[(i)] There exist $\lambda _{\infty }\geq 0$ and $u_{\infty }\in
W_{0}^{1,n}(B)$ such that $\lambda _{k}\rightarrow \lambda _{\infty }$, $%
u_{k}\rightarrow u_{\infty }$ in $C^{1}(\overline{B})$.

\item[(ii)] We have $\lambda _{k}\rightarrow 0$, $\int_{B}\left\vert \nabla
u_{k}\right\vert ^{n}dx\rightarrow 1$, and $u_{k}\rightharpoonup 0$ in $%
W_{0}^{1,n}(B)$, $u_{k}\rightarrow 0$ in $C_{\mathrm{loc}}^{1}(\overline{B}%
\setminus \{0\})$. Moreover, 
\begin{equation}
\left\vert \nabla u_{k}\right\vert ^{n}dx\rightharpoonup \delta _{0}, 
\lambda _{k}u_{k}^{\frac{n}{n-1}}e^{\alpha _{n}u_{k}^{\frac{n}{n-1}%
}}dx\rightharpoonup \delta _{0}  \label{weakly}
\end{equation}%
weakly in the sense of measures.
\end{itemize}
\end{theorem}
A major difficulty in extending the energy quantization result of Malchiodi and Martinazzi \cite{MalchiodiMartinazzi} to higher dimensions stems from the quasilinear nature of the $n$-Laplacian. Unlike in dimension two, where the linearity of the Laplacian yields a remainder equation whose right-hand side depends only on the remainder itself and the radial variable $r$, a direct expansion of the $n$-Laplacian in higher dimensions introduces terms that depend nonlinearly on the gradient of the remainder. This nonlinear dependence, combined with the degeneracy of the linearized operator at the blow-up point, makes the estimates for the remainder considerably more delicate.  

To overcome these difficulties, we further exploit the idea of introducing the radial flux in the proof of Theorem 1.1. More precisely, for the rescaled solution \(\eta_k\), we consider the corresponding auxiliary radial quantity

To overcome these difficulties, we further exploit the idea of introducing the auxiliary radial quantity $P_k(r)$ (see \eqref{Pk}) associated with the $n$-Laplacian and perform simultaneous asymptotic expansions of the rescaled solution and this auxiliary quantity. This allows us to reformulate the original degenerate equation for the rescaled solution as a coupled first-order system for the two remainders, whose right-hand sides are independent of their derivatives.
Since the auxiliary radial quantity vanishes like $r^n$ at the origin, we divide it by $r^n$ and perform a Taylor expansion to establish local estimates for the two remainders. Based on these local estimates, we obtain quantitative estimates for the remainders on an expanding interval by adapting the weighted contraction mapping argument of Malchiodi and Martinazzi to the related coupled system. These estimates, together with the negativity of the first-order correction for sufficiently large radii, ensure that the rescaled solution lies below the limiting profile for all sufficiently large radii within this interval. Finally, using the asymptotic behavior and monotonicity of the auxiliary radial quantity, we extend this comparison to the remaining part of the rescaled domain.

\bigskip

 Theorem \ref{Th1.1} shows that the Dirichlet energy of a blowing-up sequence converges to the critical level \(1\). It is then natural to ask whether the energy approaches this critical level from above or below and at what convergence rate.  It is worth noting that the sign of $\alpha_k-1$ plays a crucial
role in establishing the multiplicity of positive critical points
in the supercritical regime. Indeed, in dimension two,
Mancini and Martinazzi~\cite[Theorem~5]{ManciniMartinazzi}
exploited the fact that the Dirichlet energy approaches the
critical level from above to establish a multiplicity result
on the unit disk. A key ingredient in their argument was a refined lower bound for the Dirichlet energy, which they obtained by means of a higher-order asymptotic expansion of the rescaled blow-up solutions. In the same paper, Mancini and Martinazzi \cite[Open Problem 4]{ManciniMartinazzi} asked whether their refined energy estimates on the unit disk could be extended to higher dimensions.

Motivated by this question, we further refine the blow-up analysis developed in the proof of Theorem \ref{Th1.1}  by carrying the asymptotic expansion of the rescaled solutions one order further and establishing quantitative remainder estimates on expanding domains. This enables us to characterize more precisely the asymptotic behavior of the Dirichlet energy in higher dimensions. Our next main result reads as follows.

\begin{theorem}
\label{Th1.2} Let $n\geq 2$, and let $u_{k}\in W_{0}^{1,n}(B)$ be a sequence
of positive radially symmetric solutions of \eqref{eq of uk} with $\lambda
_{k}>0$. Assume that $c_{k}=u_{k}(0)=\max_{B}u_{k}\rightarrow +\infty $. Then 
\begin{equation}\label{eq:energy-expansion}
\begin{aligned}
\int_B|\nabla u_k|^n dx
&=1+\frac{e^{-H_{n-1}}\Gamma\left(\frac{2n-1}{n-1}\right)}
{\alpha_n^{n/(n-1)}}c_k^{-n^2/(n-1)^2}\\
&\quad+\frac{n(n-1)H_{n-1}^{(2)}}{2\alpha_n^2}
c_k^{-2n/(n-1)}
+o\left(c_k^{-n^2/(n-1)^2}\right)
+o\left(c_k^{-2n/(n-1)}\right).
\end{aligned}
\end{equation}
Here $H_{n-1}=\sum_{j=1}^{n-1}\frac{1}{j}$ and $H_{n-1}^{(2)}=\sum_{j=1}^{n-1}\frac{1}{j^{2}}$. In particular, the energy of a blowing-up sequence approaches $1$ from above.
\end{theorem}

\begin{remark}
    The two correction terms in (\ref{eq:energy-expansion}) are of the same order when
$n=2$, whereas the second is of strictly smaller order than the first when 
$n\geq 3$. This distinction is made explicit in the following
corollary.
\end{remark}

\begin{corollary}
\label{1.55}
Under the assumptions of Theorem~\ref{Th1.2}, if $n=2$,  then
\[
\int_B|\nabla u_k|^2dx
=1+\frac{1}{16\pi^2c_k^4}
\left(1+\frac{2}{e}\right)+o(c_k^{-4});
\]
while if $n\geq 3$, then
\[
\int_B|\nabla u_k|^n dx
=1+\frac{e^{-H_{n-1}}\Gamma\left(\frac{2n-1}{n-1}\right)}
{\alpha_n^{n/(n-1)}}c_k^{-n^2/(n-1)^2}
+o\left(c_k^{-n^2/(n-1)^2}\right).
\]
\end{corollary}

\begin{remark}

In dimension two, our results sharpen the energy estimates obtained by Mancini and Martinazzi in \cite[Proposition~12]{ManciniMartinazzi}. The main improvement lies in the complementary region away from the blow-up point, where we derive a precise asymptotic formula for the Dirichlet energy rather than merely an upper bound. This refinement allows us to identify the exact coefficient $\frac{1+2/e}{16\pi^2}$ in the expansion of the total Dirichlet energy. 
\end{remark}

Our approach to deriving the refined energy estimates also differs substantially from that of Mancini and Martinazzi \cite{ManciniMartinazzi}. In their analysis near the blow-up point $0$ on a larger scale, the energy correction is obtained through delicate integral computations involving both the first and second order correction terms. These computations rely on the exact value of the logarithmic growth coefficient of the second-order correction $z$ at infinity. In contrast, by employing a Pohozaev-type identity (see (\ref{Jk})), we avoid the need to explicitly determine the logarithmic growth coefficient of the second-order correction and express the coefficient of the energy correction entirely in terms of two explicit integrals involving only the limiting profile $\eta_0$, namely, $\int_{\mathbb R^n}e^{\eta_0}\eta_0dx$ and $\int_{\mathbb R^n}e^{\eta_0}\eta_0^2dx$.

Another essential improvement is that we derive a precise asymptotic formula for the energy contribution from the remaining region, whereas Mancini and Martinazzi obtained only an upper bound. The key idea is to retain the first-order correction to the gradient of the rescaled solution, since its contribution after integration over large scales cannot be neglected. Meanwhile, we show that the error arising from approximating the radial derivative remains negligible even after integration over large scales.

 Following the argument of Mancini and Martinazzi
\cite[Theorem~5]{ManciniMartinazzi} and using the refined
energy estimates in Theorem~\ref{Th1.2}, we obtain
the following multiplicity and nonexistence results
in the supercritical regime.
\begin{corollary}\label{cor:multiplicity}
There exists a finite constant $\alpha^*>1$
such that the following assertions hold:
\begin{enumerate}

    \item[(i)] For every $\alpha\in(1,\alpha^*)$,
    $M|_{E_\alpha}$ admits at least two distinct
    positive critical points.

    \item[(ii)] For $\alpha>\alpha^*$,
    $M|_{E_\alpha}$ admits no positive
    critical points.
\end{enumerate}
\end{corollary}

\bigskip

 The paper is organized as follows. In Section~2, we establish
an energy quantization identity for positive radial solutions
to a class of $n$-Laplace equations with uniform critical
exponential growth and give the proof of Theorem~\ref{th4.1}.
In Section~3, we investigate the asymptotic behavior of the
rescaled blow-up solutions associated with the constrained
Trudinger--Moser functional. In particular, we show that the
rescaled solutions lie below the limiting profile for all
sufficiently large radii, which is a crucial step in the proof
of Theorem~\ref{Th1.1}. In Section~4, we establish a higher-order expansion of the  rescaled blow-up solutions, from which we derive a refined asymptotic expansion of the Dirichlet energy and thereby complete the proof of Theorem \ref{Th1.2}.
 Finally, using the refined energy estimates, we establish the multiplicity
and nonexistence results in Corollary~\ref{cor:multiplicity}

Throughout the paper, $C$ denotes a positive constant that may change from
line to line. For a radial function we write $u(x)=u(r)$, $r=\left\vert
x\right\vert $, and use the expression 
\begin{equation*}
\Delta _{n}u(r)=\frac{1}{r^{n-1}}\frac{d}{dr}\left( r^{n-1}\left\vert
u^{\prime }(r)\right\vert ^{n-2}u^{\prime }(r)\right) .
\end{equation*}
\section{Energy quantization identity  for n-Laplace equations with uniform exponential critical growth}
\label{sec:general-radial-quantization}
In this section, we establish an energy quantization identity for positive radial solutions to a class of $n$-Laplace equations with uniform critical exponential growth. Our result strengthens the energy quantization inequality obtained by Adimurthi and Yang~\cite{AdimurthiYang} to an identity in the radial setting.

For each $k\in\mathbb{N}$, let
$h_k,\varphi_k:\overline{B}\times\mathbb{R}\to\mathbb{R}$
be smooth functions, and set
\[
    f_k(x,t)=h_k(x,t)e^{\varphi_k(x,t)}.
\]
We say that the sequence $\{f_k\}$ has uniform
exponential critical growth on $B$ if the
following assumptions are satisfied:

\begin{itemize}

\item[\textup{(H1)}]
For all $k\in\mathbb{N}$, $x\in B$ and $t>0$,
\[
    f_k(x,0)=0,\quad f_k(x,t)>0,\quad
    f_k(x,-t)=(-1)^{n-1}f_k(x,t).
\]

\item[\textup{(H2)}]
The sequence $\{f_k\}$ is bounded in
$C_{\mathrm{loc}}^2(\overline{B}\times(0,\infty))$
and converges to $f_0$ in
$C_{\mathrm{loc}}^1(\overline{B}\times(0,\infty))$.
Moreover, for some $\delta>0$,
\[
    f_k(x,t)t^{n-2}\to f_0(x,t)t^{n-2}
    \quad\text{in }C^0(\overline{B}\times[0,\delta]),
\]
where $f_0(x,t)t^{n-2}$ is extended by zero at $t=0$.

\item[\textup{(H3)}]
There exist $\sigma\in(0,1)$ and $M>0$
such that
\[
    F_k(x,t)\le M\bigl(1+f_k(x,t)t^{n-2+\sigma}\bigr)
\]
for all $k\in\mathbb{N}$, $x\in\overline{B}$ and $t>0$,
where, for $k\geq 0$,
\[
    F_k(x,t):=\int_0^t f_k(x,s)s^{n-2}\,ds.
\]

\item[\textup{(H4)}]
As $t\to+\infty$,
\[
    \frac{\partial_t\varphi_k(x,t)}{t^{1/(n-1)}}
    \to\frac{n}{n-1},
    \quad
    \frac{\partial_t h_k(x,t)}
    {h_k(x,t)t^{1/(n-1)}}\to 0,
\]
uniformly in $x\in\overline{B}$ and $k\in\mathbb{N}$.

\item[\textup{(H5)}]
There exist $t_0>0$, $k_0\in\mathbb{N}$
and a continuous function $\psi:\mathbb{R}\to\mathbb{R}$
with $\psi(0)=0$ such that
\[
    |\varphi_k(x,t)-\varphi_k(y,t)|
    +\left|\frac{h_k(x,t)}{h_k(y,t)}-1\right|
    \le \psi(|x-y|)
\]
for all $t\ge t_0$, $k\ge k_0$ and $x,y\in B$.

\end{itemize}

For $k\geq 0$, we define
\begin{equation}\label{1214add1}
    J_k(u):=\frac{1}{n}\int_B|\nabla u|^n\,dx
    -\int_B F_k(x,u)dx
\end{equation}
for nonnegative $u\in W_0^{1,n}(B)$.

\begin{proof}
For $k\geq 0$, write $G_k(x,t)=f_k(x,t)t^{n-2}$
for $t>0$ and $G_k(x,0)=0$.

\medskip
\noindent\textbf{Step 1.} We first establish a uniform bound
on the Dirichlet energy and reduce the energy quantization
problem to a shrinking neighborhood of the origin.
By (H4),
\begin{equation}\label{eq:rq-loggrowth}
    \lim_{T\to+\infty}
    \sup_{\substack{k\in\mathbb{N},\,x\in\overline B\\t\geq T}}
    \left|\frac{\partial_t\log f_k(x,t)}{t^{\frac{1}{n-1}}}-\frac{n}{n-1}\right|=0.
\end{equation}
Integrating this estimate and using (H2), we obtain
\begin{equation}
0\leq G_k(x,t)\leq Ce^{Ct^{\frac{n}{n-1}}},
\qquad x\in B,\quad t\geq 0.
\label{eq:Gk-growth}
\end{equation}
where $C>0$ is independent of $k$.
The same estimate holds for $G_0$.
By the Trudinger--Moser inequality \eqref{TMineq} and the density
of $C_c^\infty(B)$ in $W_0^{1,n}(B)$,  we have
$e^{a|w|^{\frac{n}{n-1}}}\in L^1(B)$ for every
$w\in W_0^{1,n}(B)$ and $a>0$.
Consequently, $G_k(\cdot,u_k)\in L^p(B)$ for every
$1\leq p<\infty$.
Standard elliptic regularity then yields
$u_k\in L^\infty(B)$ for each $k$.

Testing \eqref{eq:rq-original} with $u_k$, we obtain
\begin{equation}\label{eq:rq-testing}
    E_k:=\int_B|\nabla u_k|^n\,dx
    =\int_B G_k(x,u_k)u_k\,dx.
\end{equation}
By (H2), both $G_k$ and $F_k$ are uniformly bounded
on $\overline B\times[0,T]$ for every fixed $T>0$.
It follows from (H3) and \eqref{eq:rq-testing} that
\[
\begin{aligned}
    \int_B F_k(x,u_k)\,dx
    &\leq C_T+M\int_{\{u_k>T\}}
    G_k(x,u_k)u_k^\sigma\,dx\\
    &\leq C_T+MT^{\sigma-1}E_k\\
    &\leq C_T+\frac{1}{2n}E_k,
\end{aligned}
\]
where $C_T$ is independent of $k$ and $T$ is chosen
sufficiently large.
Consequently,
\[
    J_k(u_k)\geq \frac{1}{2n}E_k-C_T.
\]
Since $J_k(u_k)\to\beta$, the sequence $\{E_k\}$
is bounded.

Passing to a subsequence, we may assume that
$u_k\rightharpoonup u_0$ in $W_0^{1,n}(B)$
and $u_k\to u_0$ a.e. in $B$,
where $u_0$ is nonnegative and radial.
By (H2), $G_k\to G_0$ and $F_k\to F_0$ uniformly
on $\overline{B}\times[0,T]$ for every fixed $T>0$.
Consequently,
\[
G_k(x,u_k)\to G_0(x,u_0),\quad
F_k(x,u_k)\to F_0(x,u_0)
\quad\text{a.e. in }B.
\]
Moreover, by \eqref{eq:rq-testing} and (H3), we have
\[
    \int_{\{u_k>T\}}G_k(x,u_k)\,dx\leq\frac{E_k}{T},
\]
and
\[
    \int_{\{u_k>T\}}F_k(x,u_k)\,dx
    \leq M|\{u_k>T\}|+MT^{\sigma-1}E_k.
\]
Since $\{E_k\}$ is bounded and
$|\{u_k>T\}|\leq CT^{-n}$,
both integrals above tend to zero uniformly in $k$
as $T\to+\infty$.
Together with the uniform bounds for $G_k$ and $F_k$
on $\overline B\times[0,T]$, this yields the uniform
integrability of $\{G_k(\cdot,u_k)\}$ and
$\{F_k(\cdot,u_k)\}$.
Hence, by Vitali's convergence theorem,
\begin{equation}\label{eq:rq-L1}
    G_k(\cdot,u_k)\to G_0(\cdot,u_0),\quad
    F_k(\cdot,u_k)\to F_0(\cdot,u_0)
    \quad\text{in }L^1(B).
\end{equation}
Since $J_k(u_k)\to\beta$, it follows from \eqref{eq:rq-L1} that
\[
E:=\lim_{k\to\infty}E_k
=n\beta+n\int_B F_0(x,u_0)\,dx.
\]

Integrating the radial form of \eqref{eq:rq-original} and using the finiteness
of the Dirichlet energy of $u_k$, we obtain
\[
-r^{n-1}|u_k'(r)|^{n-2}u_k'(r)
=\frac{1}{\omega_{n-1}}\int_{B_r}G_k(x,u_k)\,dx>0
\]
for $0<r\leq 1$. In particular, $u_k'(r)<0$ for $0<r<1$,
and hence
\begin{equation}\label{eq:rq-flux-radial}
    (-ru_k'(r))^{n-1}
    =\frac{1}{\omega_{n-1}}\int_{B_r}G_k(x,u_k)\,dx,
    \quad 0<r\leq1.
\end{equation}
By \eqref{eq:rq-L1} and \eqref{eq:rq-flux-radial},
$u_k'$ converges uniformly on $[\rho,1]$ for every
$\rho\in(0,1)$.
Since $u_k(1)=0$ and $u_k\to u_0$ a.e. in $B$,
it follows that $u_k\to u_0$ in $C^1([\rho,1])$.
Consequently, $\nabla u_k\to\nabla u_0$ a.e. in $B$.
This, together with the boundedness of $\{E_k\}$, yields
\[
    |\nabla u_k|^{n-2}\nabla u_k
    \rightharpoonup |\nabla u_0|^{n-2}\nabla u_0
    \quad\text{in }L^{\frac{n}{n-1}}(B).
\]
By the above weak convergence and \eqref{eq:rq-L1},
passing to the limit in \eqref{eq:rq-original} yields
\begin{equation}\label{eq:rq-limit}
    -\Delta_n u_0=G_0(x,u_0)
    \quad\text{in }B.
\end{equation}
Since $G_0(\cdot,u_0)\in L^n(B)$, applying H\"older's
inequality to the analogue of \eqref{eq:rq-flux-radial}
for $u_0$ yields
\[
    |u_0'(r)|^{n-1}
    \leq C\|G_0(\cdot,u_0)\|_{L^n(B)},
    \quad 0<r<1.
\]
Since $u_0(1)=0$, we conclude that $u_0\in L^\infty(B)$.

Testing \eqref{eq:rq-limit} with $u_0$, we obtain
\[
    E_0:=\int_B|\nabla u_0|^n\,dx
    =\int_B G_0(x,u_0)u_0\,dx.
\]
If $c_k:=u_k(0)$ admits a bounded subsequence,
radial monotonicity and dominated convergence in
\eqref{eq:rq-testing} yield $E=E_0$.
Thus all the conclusions of the theorem hold with $m=0$
along this subsequence.
It remains to consider the case $c_k\to+\infty$.

For each fixed $M>\|u_0\|_{L^\infty(B)}$ and all sufficiently
large $k$, the strict radial monotonicity of $u_k$ yields a unique
$r_k(M)\in(0,1)$ such that $u_k(r_k(M))=M$.
The uniform convergence away from the origin implies
$r_k(M)\to0$. By (H2) and dominated convergence,
\[
    \int_{\{u_k\leq M\}}G_k(x,u_k)u_k\,dx\to E_0,
    \quad
    r_k(M)^n f_k(0,M)M^{n-1}\to0.
\]
A diagonal argument yields a sequence $M_k\to+\infty$
with $M_k<c_k$ such that, setting $R_k=r_k(M_k)$ and
$S_k=\log R_k$, we have
\begin{equation}\label{eq:rq-cutoff}
    R_k\to0,\quad
    R_k^n f_k(0,M_k)M_k^{n-1}\to0,\quad
    \int_{B\setminus B_{R_k}}G_k(x,u_k)u_k\,dx\to E_0.
\end{equation}
Combining \eqref{eq:rq-testing} and \eqref{eq:rq-cutoff},
we obtain
\[
    E-E_0=\lim_{k\to\infty}
    \int_{B_{R_k}}G_k(x,u_k)u_k\,dx.
\]
It remains to quantize this limit.

\medskip
\noindent\textbf{Step 2.} We derive a radial system in logarithmic
coordinates and establish preliminary estimates.
Set $s=\log r\in(-\infty,0]$ and define
\[
    U_k(s)=u_k(e^s),\quad
    P_k(s)=(-U_k'(s))^{n-1},\quad
    A_k(s)=U_k(s)P_k(s).
\]
For $s<0$, define
\[
    H_k(s)=e^{ns}f_k(0,U_k(s))U_k(s)^{n-1},\quad
    \widetilde H_k(s)=\frac{e^{ns}U_k(s)^{n-1}}{\omega_{n-1}}
    \int_{\mathbb S^{n-1}}f_k(e^s\theta,U_k(s))\,d\theta.
\]
By \eqref{eq:rq-flux-radial}, we have
\begin{equation}\label{eq:rq-fluxsys}
    U_k'=-P_k^{\frac{1}{n-1}},\quad
    P_k'=\frac{\widetilde H_k}{U_k}\geq0,\quad
    A_k'=\widetilde H_k-P_k^{\frac{n}{n-1}}.
\end{equation}
Since $P_k$ is nondecreasing by \eqref{eq:rq-fluxsys}
and $U_k(0)=0$, we obtain
\begin{equation}\label{eq:rq-Abound}
    A_k(s)=P_k(s)\int_s^0(-U_k'(t))\,dt
    \leq\int_s^0 P_k(t)^{\frac{n}{n-1}}\,dt
    \leq\frac{E_k}{\omega_{n-1}}\leq C.
\end{equation}
For $s\leq S_k$, we have $U_k(s)\geq U_k(S_k)=M_k$.
Hence, by \eqref{eq:rq-Abound},
\begin{equation}\label{eq:rq-smallP}
    P_k(s)^{\frac{n}{n-1}}=\frac{A_k(s)^{\frac{n}{n-1}}}{U_k(s)^{\frac{n}{n-1}}}\leq CM_k^{-{\frac{n}{n-1}}}.
\end{equation}
Since $R_k\to0$ and $M_k\to+\infty$, (H5) yields
\begin{equation}\label{eq:rq-freeze}
    \sup_{s\leq S_k}
    \left|\frac{\widetilde H_k(s)}{H_k(s)}-1\right|
    \leq
    \sup_{\substack{|x|\leq R_k\\t\geq M_k}}
    \left|\frac{f_k(x,t)}{f_k(0,t)}-1\right|
    \to0.
\end{equation}

For $t>0$, set $g_k(t)=f_k(0,t)t^{n-1}$ and
$d_k(t)=t^{-\frac{1}{n-1}}(\log g_k)'(t)$.
By \eqref{eq:rq-loggrowth} and $M_k\to+\infty$,
\begin{equation}\label{eq:rq-d}
    \epsilon_k:=\sup_{t\geq M_k}\left|d_k(t)-\frac{n}{n-1}\right|\to0.
\end{equation}
Differentiating $H_k(s)=e^{ns}g_k(U_k(s))$ and using
\eqref{eq:rq-fluxsys}, we obtain
\begin{equation}\label{eq:rq-Hprime}
    H_k'=\big(n-d_k(U_k)A_k^{\frac{1}{n-1}}\big)H_k.
\end{equation}
Combining this with \eqref{eq:rq-Abound} and
\eqref{eq:rq-d}, we obtain
\begin{equation}\label{eq:rq-logH}
    |(\log H_k)'|\leq C,\quad s\leq S_k.
\end{equation}
By \eqref{eq:rq-testing} and \eqref{eq:rq-freeze},
\[
    \int_{-\infty}^{S_k}H_k\,ds
    \leq C\int_{-\infty}^{S_k}\widetilde H_k\,ds
    =\frac{C}{\omega_{n-1}}
    \int_{B_{R_k}}G_k(x,u_k)u_k\,dx\leq C.
\]
It then follows from \eqref{eq:rq-logH} that
\begin{equation*}\label{eq:rq-Hbound}
    0<H_k(s)\leq C\int_{s-1}^s H_k(t)\,dt\leq C,
    \quad s\leq S_k.
\end{equation*}
By \eqref{eq:rq-testing} and \eqref{eq:rq-cutoff},
\begin{equation}\label{eq:rq-target}
    H_k(S_k)\to0,\quad
    \int_{-\infty}^{S_k}\widetilde H_k\,ds
    \to D:=\frac{E-E_0}{\omega_{n-1}}\geq0.
\end{equation}
Moreover, for each fixed $k$, $U_k$ is bounded and
$P_k(s)\to0$ as $s\to-\infty$ by \eqref{eq:rq-flux-radial}.
Hence, $A_k(s),H_k(s)\to0$ as $s\to-\infty$.

\medskip
\noindent\textbf{Step 3.}
Let $a_k\in[-\infty,S_k)$ and assume that
\begin{equation}
    A_k(a_k)\to0,\qquad H_k(a_k)\to0,\qquad
    \int_{a_k}^{S_k}\widetilde H_k\,ds\to D_*>0.
   \label{eq:rq-start}
\end{equation}
Choose a constant $d\in(0,L_n)$ such that
\[
    \frac{2n-1}{n-1}d^{\frac{1}{n-1}}<\frac{n}{2}.
\]
By \eqref{eq:rq-d} and \eqref{eq:rq-Hprime}, for sufficiently large $k$,
\[
    H_k'\geq
    \left(n-\frac{2n-1}{n-1}A_k^{\frac{1}{n-1}}\right)H_k.
\]
Hence, whenever $A_k\leq d$,
\begin{equation}
    H_k'\geq\frac{n}{2}H_k.\label{eq:rq-smallA}
\end{equation}
Combining \eqref{eq:rq-freeze} and \eqref{eq:rq-smallA}, we obtain
\begin{equation}
    \int_{a_k}^{s}\widetilde H_k(\tau)\,d\tau
    \leq C\int_{a_k}^{s}H_k'(\tau)\,d\tau
    \leq CH_k(s),
   \label{eq:rq-leftbound}
\end{equation}
provided that $s\in(a_k,S_k]$ and $A_k\leq d$ on $(a_k,s)$.

Suppose that $A_k\leq d$ on $(a_k,S_k)$ along a subsequence. It follows from (\ref{eq:rq-leftbound}) and (\ref{eq:rq-target}) that
\[
    \int_{a_k}^{S_k}\widetilde H_k\,ds
    \leq CH_k(S_k)\to0,
\]
which contradicts (\ref{eq:rq-start}). Since $A_k(a_k)\to0$, by continuity,
for sufficiently large $k$ there exists
$s_k\in(a_k,S_k)$ such that
\[
    A_k(s)<d\quad\text{for }s\in(a_k,s_k),
    \qquad A_k(s_k)=d.
\]
By (\ref{eq:rq-fluxsys}) and (\ref{eq:rq-leftbound}),
\[
    d-A_k(a_k)
    \leq\int_{a_k}^{s_k}\widetilde H_k\,ds
    \leq CH_k(s_k).
\]
Consequently,
\begin{equation}
\liminf_{k\to\infty} H_k(s_k) \geq \frac{d}{C}>0.
\label{eq:Hk-sk}
\end{equation}

Set
\[
\delta_k:=\left(H_k(a_k)+H_k(S_k)+M_k^{-q}\right)^{1/2}.
\]
In view of (\ref{eq:rq-target}) and (\ref{eq:rq-start}), we have
$\delta_k\to 0$, with \eqref{eq:Hk-sk}, we have
\[
\max\{H_k(a_k),H_k(S_k)\}<\delta_k<H_k(s_k).
\]
Moreover, by (\ref{eq:rq-smallA}) and the choice of $s_k$,
$H_k$ is strictly increasing on $(a_k,s_k]$.
Hence, there exist points $x_k\in(a_k,s_k)$
and $y_k\in(s_k,S_k)$ such that
\begin{equation}\label{eq:rq-layer-threshold}
H_k(x_k)=H_k(y_k)=\delta_k,\qquad
H_k(s)\geq\delta_k\quad\text{for }s\in[x_k,y_k],
\end{equation}
where $y_k$ is the first point after $s_k$ with $H_k(y_k)=\delta_k$.

By \eqref{eq:rq-leftbound} and (\ref{eq:rq-layer-threshold}),
\begin{equation}
\int_{a_k}^{x_k}\widetilde H_k\,ds
\leq C\delta_k\to 0.
\label{eq:initial-mass}
\end{equation}
This, together with (\ref{eq:rq-fluxsys}) and (\ref{eq:rq-start}), yields
\[
0\leq A_k(x_k)\leq A_k(a_k)
+\int_{a_k}^{x_k}\widetilde H_k\,ds\to 0.
\]
This indicates $A_k(x_k)\to 0$ as $k\to \infty $.
By \eqref{eq:rq-smallP},
\eqref{eq:rq-freeze} and \eqref{eq:rq-layer-threshold},
we have
\[
\frac{P_k^{\frac{n}{n-1}}}{H_k}
\leq \frac{CM_k^{-\frac{n}{n-1}}}{\delta_k}
\leq C\delta_k=o(1),\qquad
\frac{\widetilde H_k}{H_k}=1+o(1).
\]
uniformly on $[x_k,y_k]$. Hence, by (\ref{eq:rq-fluxsys}),
for all sufficiently large $k$,
\begin{equation}\label{eq:rq-layer-monotonicity}
A_k'=(1+o(1))H_k>0
\quad\text{on }[x_k,y_k],
\end{equation}
which implies $A_k$ is strictly increasing on $[x_k,y_k]$
and hence admits a continuously differentiable inverse
on $I_k:=[A_k(x_k),A_k(y_k)]$. Define
\[
\mathcal H_k(t):=H_k(A_k^{-1}(t)),\qquad t\in I_k.
\]
From \eqref{eq:rq-Abound}, \eqref{eq:rq-d},
\eqref{eq:rq-Hprime} and \eqref{eq:rq-layer-monotonicity},
we obtain
\begin{equation}\label{eq:rq-approx-first-integral}
\mathcal H_k'(t)
=\frac{H_k'(A_k^{-1}(t))}
{A_k'(A_k^{-1}(t))}=n-\frac{n}{n-1}t^{\frac{1}{n-1}}+o(1),
\end{equation}
Integrating (\ref{eq:rq-approx-first-integral}) over $I_k$ and using the uniform
boundedness of $A_k$, we obtain
\[
\begin{aligned}
H_k(y_k)-H_k(x_k)
={}&n\big(A_k(y_k)-A_k(x_k)\big)\\
&-\left(A_k(y_k)^{\frac{n}{n-1}}
-A_k(x_k)^{\frac{n}{n-1}}\right)+o(1).
\end{aligned}
\]
Recalling that $H_k(x_k)=H_k(y_k)=\delta_k$
and $A_k(x_k)\to 0$, we deduce that
\[
nA_k(y_k)-A_k(y_k)^{\frac{n}{n-1}}=o(1).
\]
Since $A_k(y_k)\geq A_k(s_k)=d>0$ by (\ref{eq:rq-layer-monotonicity}),
we conclude that
\begin{equation}
A_k(y_k)\to n^{n-1}.
\label{eq:layer-flux}
\end{equation}
Finally, by \eqref{eq:rq-freeze} and
\eqref{eq:rq-layer-monotonicity},
$\widetilde H_k=(1+o(1))A_k'$ uniformly on $[x_k,y_k]$.
Consequently,
\[
 \int_{x_k}^{y_k}\widetilde H_k\,ds
 =(1+o(1))\big(A_k(y_k)-A_k(x_k)\big)
 \rightarrow n^{n-1}.
\]
Combining the above integral estimates with (\ref{eq:rq-start})
and (\ref{eq:initial-mass}), we obtain
\begin{equation}\label{eq:rq-afterlayer}
D_*=\lim_{k\to\infty}\int_{a_k}^{S_k}\widetilde H_k\,ds
\geq\lim_{k\to\infty}\int_{a_k}^{y_k}\widetilde H_k\,ds
=n^{n-1}.
\end{equation}
\medskip
\noindent\textbf{Step 4.}
We show that there exists a sequence $z_k\in(y_k,S_k]$
such that
\[
\int_{y_k}^{z_k}\widetilde H_k(s)\,ds\to 0,
\]
and that $A_k(z_k)\to 0$ as $k\to \infty$
for which $z_k<S_k$.

By (\ref{eq:rq-fluxsys}), for $s\in[y_k,S_k]$, we have
\[
U_k(y_k)-U_k(s)
=\int_{y_k}^{s}P_k(t)^{\frac{1}{n-1}}\,dt
\geq P_k(y_k)^{\frac{1}{n-1}}(s-y_k).
\]
This, together with the definition of $A_k$
and \eqref{eq:layer-flux}, yields
\begin{equation}
n(s-y_k)
\leq \frac{nU_k(y_k)^{\frac{1}{n-1}}}
{A_k(y_k)^{\frac{1}{n-1}}}
\big(U_k(y_k)-U_k(s)\big),
\qquad
\frac{n}{A_k(y_k)^{\frac{1}{n-1}}}\to 1.
\label{eq:rq-drop}
\end{equation}
By \eqref{eq:rq-d}, for $M_k\leq u\leq U_k(y_k)$, we have
\begin{equation}
\begin{aligned}
\log\frac{g_k(u)}{g_k(U_k(y_k))}
&=-\int_u^{U_k(y_k)}d_k(t)t^{\frac{1}{n-1}}\,dt\\
&\leq -\left(1-\frac{n-1}{n}\epsilon_k\right)
\left(U_k(y_k)^{\frac{n}{n-1}}
-u^{\frac{n}{n-1}}\right).
\end{aligned}
\label{eq:rq-ratio-g}
\end{equation}
Combining \eqref{eq:rq-drop} and
\eqref{eq:rq-ratio-g} with the definition of $H_k$,
we obtain
\begin{equation}
\begin{aligned}\label{eq:rq-ratio-H}
\log\frac{H_k(s)}{H_k(y_k)}
&\leq \frac{nU_k(y_k)^{\frac{1}{n-1}}}
{A_k(y_k)^{\frac{1}{n-1}}}
\big(U_k(y_k)-U_k(s)\big)\\
&\quad-\left(1-\frac{n-1}{n}\epsilon_k\right)
\left(U_k(y_k)^{\frac{n}{n-1}}
-U_k(s)^{\frac{n}{n-1}}\right).
\end{aligned}
\end{equation}
For $0<t<1$, we have
\[
1+\frac{t}{n-1}
\leq \frac{1-t^{\frac{n}{n-1}}}{1-t}
\leq \frac{n}{n-1}.
\]
Set
\[
\rho_k:=\epsilon_k+
\left|\frac{n}{A_k(y_k)^{\frac{1}{n-1}}}-1\right|
+H_k(y_k),
\qquad
\theta_k:=\sqrt{\rho_k}.
\]
In view of \eqref{eq:rq-d}, (\ref{eq:rq-layer-threshold}) and (\ref{eq:rq-drop}),
$\rho_k\to0$
and $\theta_k\to0$.
Hence, for all sufficiently large $k$ and $\theta_k\leq t<1$,
\[
\begin{aligned}
\left(1-\frac{n-1}{n}\epsilon_k\right)
\frac{1-t^{\frac{n}{n-1}}}{1-t}
-\frac{n}{A_k(y_k)^{\frac{1}{n-1}}}
&\geq \frac{t}{n-1}-\rho_k\\
&\geq \frac{\theta_k}{n-1}-\theta_k^2 \geq \frac{\theta_k}{2(n-1)}.
\end{aligned}
\]
Since $U_k$ is strictly decreasing, there exists
a unique $z_k\in(y_k,S_k]$ such that
\[
U_k(z_k)=\max\{M_k,\theta_k U_k(y_k)\}.
\]
In particular,
\[
U_k(s)\geq\theta_k U_k(y_k),
\qquad s\in[y_k,z_k].
\]
Applying the preceding inequality with
$t=U_k(s)/U_k(y_k)$ to \eqref{eq:rq-ratio-H},
we obtain
\begin{equation}
H_k(s)\leq H_k(y_k)
\exp\left[
-\frac{\theta_k}{2(n-1)}
U_k(y_k)^{\frac{1}{n-1}}
\big(U_k(y_k)-U_k(s)\big)
\right],
\quad y_k\leq s\leq z_k.\label{eq:rq-neck-decay}
\end{equation}
With the change of variables
$\tau=U_k(y_k)-U_k(s)$,
(\ref{eq:rq-fluxsys}), (\ref{eq:rq-freeze}) and (\ref{eq:rq-neck-decay}) yield
\begin{equation}
\begin{aligned}\label{eq:rq-neck-mass}
\int_{y_k}^{z_k}\widetilde H_k(s)\,ds
&\leq
\frac{CH_k(y_k)}{P_k(y_k)^{\frac{1}{n-1}}}
\int_0^\infty
e^{-\frac{\theta_k}{2(n-1)}
U_k(y_k)^{\frac{1}{n-1}}\tau}\,d\tau\\
&\leq
\frac{CH_k(y_k)}
{\theta_k A_k(y_k)^{\frac{1}{n-1}}}
\leq C\sqrt{\rho_k},
\end{aligned}
\end{equation}
where the last inequality follows from (\ref{eq:rq-drop})
and the definitions of $\rho_k$ and $\theta_k$. In view of (\ref{eq:rq-layer-threshold}), (\ref{eq:rq-neck-decay}) and (\ref{eq:rq-neck-mass}),
we have
\begin{equation}\label{eq:rq-reset}
\int_{y_k}^{z_k}\widetilde H_k\,ds\to 0,
\qquad H_k(z_k)\to 0.
\end{equation}
It follows from (\ref{eq:rq-afterlayer}) and (\ref{eq:rq-reset}) that
\begin{equation}\label{4.35}
\int_{z_k}^{S_k}\widetilde H_k\,ds
\to D_*-n^{n-1}.
\end{equation}
If $z_k<S_k$, then $U_k(z_k)=\theta_k U_k(y_k)$. Integrating the equation for $P_k$ in (\ref{eq:rq-fluxsys})
and multiplying by $U_k(z_k)$, we obtain
\begin{equation}
\begin{aligned}\label{eq:rq-reset-A}
A_k(z_k)
&=\theta_k A_k(y_k)
+\int_{y_k}^{z_k}
\frac{U_k(z_k)}{U_k(s)}
\widetilde H_k(s)\,ds\\
&\leq \theta_k A_k(y_k)
+\int_{y_k}^{z_k}\widetilde H_k(s)\,ds.
\end{aligned}
\end{equation}
This, together with (\ref{eq:layer-flux}) and (\ref{eq:rq-reset}), gives
\begin{equation}\label{eq:rq-reset2}
A_k(z_k)\to 0 ~~~\text{as}~ k\to \infty.
\end{equation}

If $D_*=n^{n-1}$, the remaining mass tends to zero.
Otherwise, (\ref{4.35}) implies $z_k<S_k$ for all sufficiently
large $k$, and (\ref{eq:rq-reset}), (\ref{4.35}) and (\ref{eq:rq-reset2}) verify (\ref{eq:rq-start})
for the next extraction, with $(a_k,D_*)$ replaced by
$(z_k,D_*-n^{n-1})$.

\medskip
\noindent\textbf{Step 5.}
We prove that $D=mn^{n-1}$ for some $m\in\mathbb{N}_0$.
The case $D=0$ is trivial.
If $D>0$, it follows from Step 2 that (\ref{eq:rq-start})
holds with $a_k=-\infty$ and $D_*=D$.

Applying Steps 3--4, we obtain a nonnegative remainder
$D-n^{n-1}$ by (\ref{eq:rq-afterlayer}) and (\ref{4.35}).
Whenever the remainder is positive, Step 4 ensures
that (\ref{eq:rq-start}) holds for the next extraction.
Thus, after $j$ extractions, the remaining mass is
\[
D-jn^{n-1}\geq 0.
\]
Since $D$ is finite, the process must terminate
after finitely many extractions with zero remainder.
Consequently,
\[
D=mn^{n-1},\qquad m\in\mathbb{N}_0.
\]
This, together with (\ref{eq:rq-target}), proves (\ref{eq:rq-energy}).
Combining (\ref{eq:rq-energy}) with (\ref{eq:rq-L1}), we obtain (\ref{eq:rq-identity}).
Moreover, (\ref{eq:rq-energy}) and the $C^1$-convergence away from
the origin established in Step 1 yield (\ref{eq:rq-measures}).

Finally, we consider $m=0$. Since $u_k\rightharpoonup u_0$ in $W_0^{1,n}(B)$,
it follows from (\ref{eq:rq-energy}) that
\begin{equation}
u_k\to u_0\quad\text{in }W_0^{1,n}(B).
\label{eq:strong-convergence}
\end{equation}
In view of \eqref{eq:Gk-growth} and $u_0\in L^\infty(B)$,
we have
\[
\begin{aligned}
\|G_k(\cdot,u_k)\|_{L^2(B)}^2
&\leq C\int_B e^{C|u_k|^{\frac{n}{n-1}}}\,dx\\
&\leq C\int_B e^{C|u_k-u_0|^{\frac{n}{n-1}}}\,dx\leq C,
\end{aligned}
\]
where the last inequality follows from (\ref{TMineq})
and \eqref{eq:strong-convergence}.
Applying H\"older's inequality to (\ref{eq:rq-flux-radial}), we obtain
\[
0\leq -u_k'(r)\leq Cr^{\frac{n}{2(n-1)}-1},
\qquad 0<r\leq 1.
\]
Since $u_k(1)=0$, we have
\[
u_k(0)=-\int_0^1u_k'(r)\,dr
\leq C\int_0^1r^{\frac{n}{2(n-1)}-1}\,dr
\leq C.
\]
Consequently, $u_k(0)\to+\infty$ implies $m\geq 1$.
This completes the proof.
\end{proof}
\begin{remark}\label{1214add2}
In the blow-up case, the origin is the only possible
blow-up point, and the integer $m$ in (\ref{eq:rq-measures}) represents
the multiplicity of energy concentration at the origin.
Theorem \ref{th4.1} ensures that $m\geq 1$, but does not rule out
the possibility that $m\geq 2$.
\end{remark}
\section{Blow-up analysis and single-bubble concentration}
As pointed out in Remark~\ref{1214add2}, the energy quantization identity established in the preceding section does not exclude the possibility of concentration at several distinct scales at the origin. In this section, we investigate the blow-up behavior of positive critical points of the constrained Trudinger--Moser
functional. We show that, without any a priori energy bound,
the Dirichlet energy of every blowing-up sequence converges
to $1$ and concentrates  at the origin.

Let $u_k$ be a sequence of positive solutions to (\ref{eq of uk}). We first consider the blow-up case $$c_k := u_k(0) = \|u_k\|_{L^\infty(B)} \to +\infty.$$
In the following lemmas, we investigate the asymptotic behavior of $u_k$ near the origin as well as its decay away from the origin. The estimates established below will play an important role in the proof of Theorem \ref{Th1.1}. 
\begin{lemma}
\label{th1.1}Let $r_{k}>0$ be such that $r_{k}^{n}\lambda _{k}c_{k}^{\frac{n%
}{n-1}}e^{\alpha _{n}c_{k}^{\frac{n}{n-1}}}=1$. Define 
\begin{equation*}
\eta _{k}\left( x\right) :=\frac{n}{n-1}\alpha _{n}c_{k}^{\frac{1}{n-1}%
}\left( u_{k}\left( r_{k}x\right) -c_{k}\right) \text{.}
\end{equation*}
Then we have $r_{k}\rightarrow 0$ as $k\rightarrow \infty $. Moreover,%
\begin{equation}
\eta _{k}\left( x\right) \rightarrow \eta _{0}\left( x\right) :=-n\log
\left( 1+\frac{\alpha _{n}}{n^{\frac{n}{n-1}}}\left\vert x\right\vert ^{%
\frac{n}{n-1}}\right) \text{ in }C_{\mathrm{loc}}^{1}\left( \mathbb{R}^{n}\right) 
\text{,}  \label{conver}
\end{equation}%
where $\eta _{0}$ satisfies%
\begin{equation}
-\Delta _{n}\eta _{0}=\left( \frac{n\alpha _{n}}{n-1}\right) ^{n-1}e^{\eta
_{0}}\text{ in }\mathbb{R}^{n}\text{, \ }\eta _{0}\left( 0\right) =0\text{.}
\label{Liuwel}
\end{equation}
\end{lemma}

\begin{proof}
The proof follows along the same lines as that of Malchiodi and Martinazzi \cite[Lemma 3]{MalchiodiMartinazzi}, using the corresponding Harnack inequality and elliptic regularity estimates for the \(n\)-Laplacian (see \cite{Serrin2}, \cite{Peter}). In particular, we obtain \(r_k\to 0\) and, up to a subsequence,
\[
    \eta_k\to\eta_0
    \quad\text{in } C_{\mathrm{loc}}^1(\mathbb R^n),
\]
where $\eta_0$ satisfies
\[
    -\Delta_n\eta_0
    =\left(\frac{n\alpha_n}{n-1}\right)^{n-1}
    e^{\eta_0}
    \quad\text{in }\mathbb R^n,\qquad
    \eta_0(0)=0.
\]
Since $\eta_0$ is radially symmetric, the classification 
result of Kawohl and Lucia \cite{Kawohl-Lucia}, 
together with $\eta_0(0)=0$, yields 
the explicit expression in \eqref{conver}.
\end{proof}

To obtain more precise estimates for $u_k$, we next
derive a higher-order asymptotic expansion of $\eta_k$.
\begin{lemma}
\label{omegak}Set $\omega _{k}:=c_{k}^{\frac{n}{n-1}}\left( \eta _{k}-\eta
_{0}\right) $ and $C_{0}=\left( \frac{n\alpha _{n}}{n-1}\right) ^{n-1}$.
Then $\omega _{k}\rightarrow \omega $ in $C_{\mathrm{loc}}^{1}\left( \mathbb{R}%
^{n}\right) $, where $\omega $ is the unique radial solution to \ 
\begin{equation}
\left\{
\begin{array}{ll}
-L_{\eta_0}\omega
=C_0e^{\eta_0}\omega+\frac{C_0}{n\alpha_n}
e^{\eta_0}\left(\eta_0+\frac{\eta_0^2}{2}\right)
& \text{in }\mathbb{R}^n,\\
\omega(0)=\omega'(0)=0. &
\end{array}
\right.
\label{eqofomega}
\end{equation}
where $L_{\eta _{0}}\omega =\frac{n-1}{r^{n-1}}\left[ r^{n-1}\left\vert \eta
_{0}^{\prime }\right\vert ^{n-2}\omega ^{\prime }\right] ^{\prime }$.
\end{lemma}

\begin{proof}
Set $\varepsilon _{k}:=c_{k}^{-\frac{n}{n-1}}$.
Fix $R>0$. It follows from \eqref{conver} that $\eta_k$
is uniformly bounded in $B_R$. Thus, a Taylor expansion gives
\begin{equation}
\begin{aligned}
-\Delta_n\eta_k
&=C_0\left(1+\frac{\varepsilon_k\eta_k(n-1)}
{n\alpha_n}\right)^{\frac{1}{n-1}}
\exp\left\{\frac{\alpha_n}{\varepsilon_k}
\left[\left(1+\frac{\varepsilon_k\eta_k(n-1)}
{n\alpha_n}\right)^{\frac{n}{n-1}}-1\right]\right\}\\
&=:C_0F_{\varepsilon_k}(\eta_k)\\
&=C_0e^{\eta_k}\left[
1+\frac{\varepsilon_k}{n\alpha_n}
\left(\eta_k+\frac{\eta_k^2}{2}\right)
+O(\varepsilon_k^2)\right].
\end{aligned}
\label{Taylor}
\end{equation}
By radial symmetry, \eqref{Taylor} can be rewritten as
\begin{equation*}
-\left( r^{n-1}\left\vert \eta _{k}^{\prime }\right\vert ^{n-2}\eta
_{k}^{\prime }\right) ^{\prime }=C_{0}r^{n-1}F_{\varepsilon _{k}}\left( \eta
_{k}\right) \text{.}
\end{equation*}%
Integrating this identity over $(\rho,r)$ and letting
$\rho\to 0$, we obtain
\begin{equation*}
-r^{n-1}\left\vert \eta _{k}^{\prime }\left( r\right) \right\vert ^{n-2}\eta
_{k}^{\prime }\left( r\right) +\underset{\rho \rightarrow 0}{\lim }\rho
^{n-1}\left\vert \eta _{k}^{\prime }\left( \rho \right) \right\vert
^{n-2}\eta _{k}^{\prime }\left( \rho \right)
=C_{0}\int_{0}^{r}s^{n-1}F_{\varepsilon _{k}}\left( \eta _{k}\left( s\right)
\right) ds\text{.}
\end{equation*}%
Since $\eta _{k}^{\prime }\left( 0\right) =0$, we have
\begin{equation*}
\underset{\rho \rightarrow 0}{\lim }\rho ^{n-1}\left\vert \eta _{k}^{\prime
}\left( \rho \right) \right\vert ^{n-2}\eta _{k}^{\prime }\left( \rho
\right) =0\text{.}
\end{equation*}%
Therefore,%
\begin{equation}
-r^{n-1}\left\vert \eta _{k}^{\prime }\left( r\right) \right\vert ^{n-2}\eta
_{k}^{\prime }\left( r\right) =C_{0}\int_{0}^{r}s^{n-1}F_{\varepsilon
_{k}}\left( \eta _{k}\left( s\right) \right) ds\text{.}  \label{geq}
\end{equation}%
Similarly,%
\begin{equation}
-r^{n-1}\left\vert \eta _{0}^{\prime }\left( r\right) \right\vert ^{n-2}\eta
_{0}^{\prime }\left( r\right) =C_{0}\int_{0}^{r}s^{n-1}e^{\eta _{0}\left(
s\right) }ds\text{.}  \label{limit}
\end{equation}
Subtracting (\ref{limit}) from (\ref{geq}), one has%
\begin{equation}
\left( -r\eta _{k}^{\prime }\right) ^{n-1}-\left( -r\eta _{0}^{\prime
}\right) ^{n-1}=C_{0}\int_{0}^{r}s^{n-1}\left[ F_{\varepsilon _{k}}\left(
\eta _{k}\left( s\right) \right) -e^{\eta _{0}\left( s\right) }\right] ds. \label{importants}
\end{equation}%
By the Fundamental Theorem of Calculus, we get 
\begin{equation}
\left( -\eta _{k}^{\prime }\right) ^{n-1}-\left( -\eta _{0}^{\prime }\right)
^{n-1}=h_{k}\left( r\right) \left( \eta _{0}^{\prime }-\eta _{k}^{\prime
}\right) \text{,}  \label{n-1}
\end{equation}%
where%
\begin{equation*}
h_{k}\left( r\right):=\left( n-1\right) \int_{0}^{1}\left( \left( 1-t\right)
\left( -\eta _{0}^{\prime }\right) +t\left( -\eta _{k}^{\prime }\right)
\right) ^{n-2}dt\text{.}
\end{equation*}%
From the definition of $\omega _{k}$, it follows that%
\begin{equation*}
\omega _{k}^{\prime }\left( r\right) =\frac{\eta _{k}^{\prime }\left(
r\right) -\eta _{0}^{\prime }\left( r\right) }{\varepsilon _{k}}\text{.}
\end{equation*}%
Then (\ref{n-1}) can be rewritten as 
\begin{equation}
\left( -\eta _{k}^{\prime }\right) ^{n-1}-\left( -\eta _{0}^{\prime }\right)
^{n-1}=-\varepsilon _{k}\omega _{k}^{\prime }h_{k}\text{.}  \label{L}
\end{equation}%
We now turn to the right-hand side of \eqref{importants}.
Set
\begin{equation*}
g_{k}=\frac{F_{\varepsilon _{k}}\left( \eta _{0}\right) -e^{\eta _{0}}}{%
\varepsilon _{k}}\text{,}
\end{equation*}%
which is equivalent to 
\begin{equation}
F_{\varepsilon _{k}}\left( \eta _{0}\right) -e^{\eta _{0}}=\varepsilon
_{k}g_{k}\text{.}  \label{gk}
\end{equation}%
By the Fundamental Theorem of Calculus once more, one has%
\begin{equation}
F_{\varepsilon _{k}}\left( \eta _{k}\right) -F_{\varepsilon _{k}}\left( \eta
_{0}\right) =\left( \eta _{k}-\eta _{0}\right) \int_{0}^{1}\partial
_{s}F_{\varepsilon _{k}}\left( \eta _{0}+t\left( \eta _{k}-\eta _{0}\right)
\right) dt=\tilde{h}_{k}\varepsilon _{k}\omega _{k}\text{,}  \label{splict}
\end{equation}%
where 
\begin{equation*}
\tilde{h}_{k}:=\int_{0}^{1}\partial _{s}F_{\varepsilon _{k}}\left( \eta
_{0}+t\left( \eta _{k}-\eta _{0}\right) \right) dt\text{.}
\end{equation*}%
Combining (\ref{gk}) with (\ref{splict}), we obtain%
\begin{eqnarray}
C_{0}\left( F_{\varepsilon _{k}}\left( \eta _{k}\right) -e^{\eta
_{0}}\right) &=&C_{0}\left( F_{\varepsilon _{k}}\left( \eta _{k}\right)
-F_{\varepsilon _{k}}\left( \eta _{0}\right) \right) +C_{0}\left(
F_{\varepsilon _{k}}\left( \eta _{0}\right) -e^{\eta _{0}}\right)  \notag \\
&=&C_{0}\varepsilon _{k}\left( \tilde{h}_{k}\omega _{k}+g_{k}\right) \text{.}
\label{R}
\end{eqnarray}%
Inserting (\ref{L}) and (\ref{R}) into (\ref{importants}), we obtain%
\begin{equation}
-h_{k}\left( r\right) \omega _{k}^{\prime }\left( r\right)
=r^{1-n}C_{0}\int_{0}^{r}s^{n-1}\left( \tilde{h}_{k}\left( s\right) \omega
_{k}\left( s\right) +g_{k}\left( s\right) \right) ds\text{.}  \label{conform}
\end{equation}

In the following, we estimate $\tilde{h}_{k}$, $g_{k}$ and $h_{k}$. By the
definition of $F_{\varepsilon }\left( s\right) $, as $\varepsilon
\rightarrow 0$, we have%
\begin{equation}
\partial _{s}F_{\varepsilon }\left( s\right) =F_{\varepsilon }\left(
s\right) \left[ \frac{\varepsilon }{n\alpha _{n}+\varepsilon \left(
n-1\right) s}+\left( 1+\frac{\varepsilon \left( n-1\right) s}{n\alpha _{n}}%
\right) ^{\frac{1}{n-1}}\right] \rightarrow e^{s}\text{,}  \label{partial}
\end{equation}%
and 
\begin{eqnarray*}
g_{k}\left( r\right) &=&\frac{F_{\varepsilon _{k}}\left( \eta _{0}\left(
r\right) \right) -e^{\eta _{0}\left( r\right) }}{\varepsilon _{k}} \\
&=&e^{\eta _{0}}\left( \frac{1}{n\alpha _{n}}\left( \eta _{0}+\frac{\eta
_{0}^{2}}{2}\right) +O\left( \varepsilon _{k}\right) \right) \\
&\rightarrow &g_{0}:=\frac{e^{\eta _{0}}}{n\alpha _{n}}\left( \eta _{0}+%
\frac{\eta _{0}^{2}}{2}\right) \text{.}
\end{eqnarray*}%
It follows from \eqref{partial} and \eqref{conver} that
\begin{equation*}
\tilde{h}_{k}\left( r\right) =\int_{0}^{1}\partial _{s}F_{\varepsilon
_{k}}\left( \eta _{0}+t\left( \eta _{k}-\eta _{0}\right) \right)
dt\rightarrow \tilde{h}_{0}:=e^{\eta _{0}}\text{ as }k\rightarrow \infty 
\text{.}
\end{equation*}%
From (\ref{conver}), (\ref{geq}) and the boundedness of $F_{\varepsilon
_{k}}\left( \eta _{k}\right) $, we deduce that there exist constants $%
0<C_{R}\leq \bar{C}_{R}$ such that%
\begin{equation}
C_{R}r^{\frac{n-2}{n-1}}\leq h_{k}\left( r\right) \leq \bar{C}_{R}r^{\frac{%
n-2}{n-1}}\text{ for }0\leq r\leq R\text{.}  \label{range of hk}
\end{equation}

Now, we claim that $\omega _{k}$ is uniformly bounded on $\left[ 0,R\right] $
for any fixed $R>0$. Indeed, set 
\begin{equation*}
H_{k}\left( r\right) =\underset{0\leq s\leq r}{\sup }\left\vert \omega
_{k}\left( s\right) \right\vert \text{.}
\end{equation*}%
Then there exists a constant $C_{R}>0$ such that 
\begin{equation*}
\int_{0}^{r}s^{n-1}\left( \left\vert \tilde{h}_{k}\right\vert \left\vert
\omega _{k}\right\vert +\left\vert g_{k}\right\vert \right) ds\leq
C_{R}\left( 1+H_{k}\left( r\right) \right) r^{n}\text{,}
\end{equation*}%
which together with (\ref{conform}) and (\ref{range of hk}) gives%
\begin{equation}
\left\vert \omega _{k}^{\prime }\left( r\right) \right\vert \leq C_{R}r^{%
\frac{1}{n-1}}\left( 1+H_{k}\left( r\right) \right) \text{.}  \label{derive}
\end{equation}%
Integrating the above inequality from $0$ to $r$, one has%
\begin{equation*}
H_{k}\left( r\right) \leq C_{R}\int_{0}^{r}s^{\frac{1}{n-1}}\left(
1+H_{k}\left( s\right) \right) ds.
\end{equation*}%
Using Gr\"{o}nwall's lemma, for any $0\leq r\leq R$, we get 
\begin{equation}
H_{k}\left( r\right) \leq C_{R}\exp \left( \frac{n-1}{n}r^{\frac{n}{n-1}%
}\right) \leq C_{R}\text{.}  \label{Mk}
\end{equation}%
Combining (\ref{Mk}) and (\ref{derive}), we deduce that%
\begin{equation*}
\underset{0\leq r\leq R}{\sup }\left( \left\vert \omega _{k}\left( r\right)
\right\vert +\left\vert \omega _{k}^{\prime }\left( r\right) \right\vert
\right) \leq C_{R}\text{,}
\end{equation*}%
and the claim is proved. By the Arzel\`a--Ascoli theorem, we may extract a subsequence, still denoted by 
$\omega _{k}$ such that $\omega _{k}\rightarrow \omega $ uniformly in $\left[
0,R\right] $.

It suffices to show that $\omega _{k}^{\prime }\rightarrow \omega ^{\prime }$
uniformly in $\left[ 0,R\right] $. Fix $0<\delta<R$. By \eqref{conver} and the definition
of $h_k$, we have
\begin{equation*}
h_k(r)\to h_0(r):=(n-1)\left(-\eta_0'(r)\right)^{n-2}>0
\end{equation*}
uniformly on $[\delta,R]$ as $k\to\infty$. Since $\tilde{h}_k\omega_k+g_k\to\tilde{h}_0\omega+g_0$
uniformly on $[0,R]$, it follows from \eqref{conform}
and the above convergence of $h_k$ that $\omega_k'$
converges uniformly on $[\delta,R]$.
Together with the uniform convergence of $\omega_k$
to $\omega$ on $[0,R]$, this implies that
$\omega\in C^1([\delta,R])$ and $\omega_k'\to\omega'$
uniformly on $[\delta,R]$. Moreover,
\begin{equation*}
\omega'(r)=-\frac{C_0r^{1-n}}{h_0(r)}
\int_0^r s^{n-1}
\left(\tilde{h}_0(s)\omega(s)+g_0(s)\right) ds
\quad\text{for }r\in[\delta,R].
\end{equation*}

Subsequently, we consider $r\in \left[ 0,\delta \right] $. By (\ref{derive}%
), for fixed $r>0$, we get%
\begin{equation}
\left\vert \omega ^{\prime }\left( r\right) \right\vert =\underset{%
k\rightarrow \infty }{\lim }\left\vert \omega _{k}^{\prime }\left( r\right)
\right\vert \leq C_{R}r^{\frac{1}{n-1}}\text{.}  \label{near0}
\end{equation}%
Thus,%
\begin{equation}
\underset{r\rightarrow 0}{\lim }\omega ^{\prime }\left( r\right) =0.
\label{0s}
\end{equation}%
By the mean value theorem and (\ref{near0}), for $0<r\leq R$, we have
\begin{equation*}
\left\vert \frac{1}{r}\left( \omega \left( r\right) -\omega \left( 0\right)
\right) \right\vert \leq \underset{0<t<r}{\sup }\left\vert \omega ^{\prime
}\left( t\right) \right\vert \leq C_{R}r^{\frac{1}{n-1}}\text{.}
\end{equation*}%
Letting $r\to 0$ and using \eqref{0s}, we obtain
\begin{equation*}
\underset{r\rightarrow 0}{\lim }\omega ^{\prime }\left( r\right) =\omega
^{\prime }\left( 0\right) =0\text{,}
\end{equation*}%
which implies that $\omega \in C^{1}\left[ 0,R\right] $. From (\ref{derive}) and (%
\ref{near0}), we deduce that%
\begin{equation*}
\underset{0\leq r\leq \delta }{\sup }\left\vert \omega _{k}^{\prime }\left(
r\right) -\omega ^{\prime }\left( r\right) \right\vert \leq \underset{0\leq
r\leq \delta }{\sup }\left\vert \omega _{k}^{\prime }\left( r\right)
\right\vert +\underset{0\leq r\leq \delta }{\sup }\left\vert \omega ^{\prime
}\left( r\right) \right\vert \leq 2C_{R}\delta ^{\frac{1}{n-1}}\text{.}
\end{equation*}%
Given any $\varepsilon >0$, choose $\delta >0$ such that $2C_{R}\delta ^{\frac{%
1}{n-1}}<\frac{\varepsilon }{2}$.
By the uniform convergence of $\omega_k'$ to $\omega'$
on $[\delta,R]$, there exists $K>0$ such that
for all $k>K$,
\begin{equation*}
\underset{\delta \leq r\leq R}{\sup }\left\vert \omega _{k}^{\prime }\left(
r\right) -\omega ^{\prime }\left( r\right) \right\vert \leq \frac{%
\varepsilon }{2}\text{.}
\end{equation*}%
Consequently,
\begin{equation*}
\underset{0\leq r\leq R}{\sup }\left\vert \omega _{k}^{\prime }\left(
r\right) -\omega ^{\prime }\left( r\right) \right\vert \leq \underset{0\leq
r\leq \delta }{\sup }\left\vert \omega _{k}^{\prime }\left( r\right) -\omega
^{\prime }\left( r\right) \right\vert +\underset{\delta \leq r\leq R}{\sup }%
\left\vert \omega _{k}^{\prime }\left( r\right) -\omega ^{\prime }\left(
r\right) \right\vert \leq \varepsilon \text{.}
\end{equation*}%
This proves that $\omega _{k}\rightarrow \omega $ in $C_{\mathrm{loc}}^{1}\left( 
\mathbb{R}^{n}\right) $. Passing to the limit in (\ref{conform}) and differentiating, we have%
\begin{equation}
-L_{\eta _{0}}\omega -C_{0}e^{\eta _{0}}\omega =\frac{C_{0}}{n\alpha _{n}}%
e^{\eta _{0}}\left( \eta _{0}+\frac{\eta _{0}^{2}}{2}\right),
\label{eq of omega}
\end{equation}%
where $L_{\eta _{0}}\omega =\frac{n-1}{r^{n-1}}\left[ r^{n-1}\left\vert \eta
_{0}^{\prime }\right\vert ^{n-2}\omega ^{\prime }\right] ^{\prime }$.

Finally, we prove the uniqueness of the radial solution to (\ref{eqofomega}%
). Suppose that $\omega _{1}$ and $\omega _{2}$ are two radial solutions of (%
\ref{eqofomega}). Let $\phi =\omega _{1}-\omega _{2}$, then $\phi$ satisfies%
\begin{equation}
-L_{\eta _{0}}\phi =C_{0}e^{\eta _{0}}\phi \text{, \ }\phi \left( 0\right) =0%
\text{, \ }\phi ^{\prime }\left( 0\right) =0\text{.}  \label{eqofphi}
\end{equation}%
Integrating (\ref{eqofphi}) from $0$ to $t$, we obtain%
\begin{equation*}
-\left( n-1\right) t^{n-1}\left\vert \eta _{0}^{\prime }\right\vert
^{n-2}\phi ^{\prime }=C_{0}\int_{0}^{t}s^{n-1}e^{\eta _{0}\left( s\right)
}\phi \left( s\right) ds\text{,}
\end{equation*}%
which together with (\ref{conver}) gives%
\begin{equation*}
\left\vert \phi ^{\prime }\left( t\right) \right\vert \leq C_{R}t^{\frac{1}{%
n-1}}\underset{0<s<t}{\sup }\left\vert \phi \left( s\right) \right\vert 
\text{.}
\end{equation*}%
Set $H_{1}\left( r\right) =\underset{0<s<r}{\sup }\left\vert \phi \left(
s\right) \right\vert $. Integrating the above inequality from $0$ to $r$
and using $\phi(0)=0$, we obtain
\begin{equation*}
H_1(r)\leq\int_0^r|\phi'(t)| dt
\leq C_R\int_0^r t^{\frac{1}{n-1}}H_1(t) dt.
\end{equation*}
By Gr\"{o}nwall's lemma, we have $H_{1}\left( r\right) =0$. Thus, $\omega _{1}=\omega
_{2}$. The proof is finished.
\end{proof}

\begin{lemma}
\label{aloglemmas} Let $\omega $ be given in Lemma \ref{omegak}, then%
\begin{equation}
\omega \left( r\right) =A\log r+A_0+O\left( r^{-\frac{n}{n-1}}\left( \log
r\right) ^{2}\right),\text{ as }r\rightarrow \infty \text{,}  \label{Alog}
\end{equation}%
where $A=-\frac{n}{\alpha _{n}\left( n-1\right) }\left(
n\sum\limits_{k=1}^{n}\frac{1}{k}-1\right) $ and $A_0$ is a constant.
Moreover, $\omega $ satisfies 
\begin{equation*}
\underset{r\in \lbrack 0,\infty )}{\sup }\left\vert \frac{n^{2}}{\left(
n-1\right) A}\omega \left( r\right) +\eta _{0}\left( r\right) \right\vert
<\infty \text{.} 
\end{equation*}
\end{lemma}

\begin{proof}
We claim that $r\omega ^{\prime }\left( r\right) \rightarrow A$ as $%
r\rightarrow \infty $ where $A$ is a constant to be determined later. Set $%
Y\left( r\right) =r^{n-1}\left\vert \eta _{0}^{\prime }\right\vert
^{n-2}\omega ^{\prime }$. By Lemma \ref{omegak} and \eqref{conver}, we have%
\begin{eqnarray*}
-\left( n-1\right) Y^{\prime }\left( r\right) &=&C_{0}r^{n-1}e^{\eta
_{0}}\omega +r^{n-1}\frac{C_{0}}{n\alpha _{n}}e^{\eta _{0}}\left( \eta _{0}+%
\frac{\eta _{0}^{2}}{2}\right) \\
&=&O\left( r^{-1-\frac{n}{n-1}}\omega \right) +O\left( r^{-1-\frac{n}{n-1}%
}\left( \log r\right) ^{2}\right) \text{,}
\end{eqnarray*}%
from which we obtain%
\begin{equation}
\left\vert Y^{\prime }\left( r\right) \right\vert \leq Cr^{-1-\frac{n}{n-1}%
}\left( \left( \log r\right) ^{2}+\left\vert \omega \left( r\right)
\right\vert \right) \text{.}  \label{Y-D}
\end{equation}%
Fix a sufficiently large $R>0$. Integrating the above
inequality from $R$ to $r>R$, we obtain
\begin{equation}
\left\vert Y\left( r\right) \right\vert \leq \left\vert Y\left( R\right)
\right\vert +C\int_{R}^{r}t^{-1-\frac{n}{n-1}}\left( \log t\right)
^{2}dt+C\int_{R}^{r}t^{-1-\frac{n}{n-1}}\left\vert \omega \left( t\right)
\right\vert dt\text{.}  \label{threeterm}
\end{equation}%
Since the first two terms on the right-hand side of
\eqref{threeterm} are uniformly bounded in $r$,
it remains to estimate the last term. By the definition of $Y$ and \eqref{conver}, we have 
\begin{equation}
\left\vert \omega ^{\prime }\left( r\right) \right\vert =\left\vert \frac{%
Y\left( r\right) }{r^{n-1}\left\vert \eta _{0}^{\prime }\right\vert ^{n-2}}%
\right\vert \leq \frac{C}{r}\left\vert Y\left( r\right) \right\vert \text{,}
\label{pd}
\end{equation}%
Integrating this inequality from $R$ to $t$, we obtain%
\begin{equation}
\left\vert \omega \left( t\right) \right\vert \leq \left\vert \omega \left(
R\right) \right\vert +C\int_{R}^{t}\frac{\left\vert Y\left( s\right)
\right\vert }{s}ds\text{ for }t>R\text{.}  \label{DE}
\end{equation}%
By \eqref{DE} and Fubini's theorem, we obtain
\begin{eqnarray}
\int_{R}^{r}t^{-1-\frac{n}{n-1}}\left\vert \omega \left( t\right)
\right\vert dt &\leq &\left\vert \omega \left( R\right) \right\vert
\int_{R}^{r}t^{-1-\frac{n}{n-1}}dt+C\int_{R}^{r}t^{-1-\frac{n}{n-1}}\left(
\int_{R}^{t}\frac{\left\vert Y\left( s\right) \right\vert }{s}ds\right) dt 
\notag \\
&\leq &C_{R}+C\int_{R}^{r}\left( \int_{s}^{r}t^{-1-\frac{n}{n-1}}\frac{%
\left\vert Y\left( s\right) \right\vert }{s}dt\right) ds  \label{Gro} \\
&\leq &C_{R}+C\int_{R}^{r}s^{-1-\frac{n}{n-1}}\left\vert Y\left( s\right)
\right\vert ds\text{.}  \notag
\end{eqnarray}%
Taking (\ref{Gro}) into (\ref{threeterm}), it holds that%
\begin{equation*}
\left\vert Y\left( r\right) \right\vert \leq C_{R}+C\int_{R}^{r}s^{-1-\frac{n%
}{n-1}}\left\vert Y\left( s\right) \right\vert ds\text{.}
\end{equation*}%
By Gr\"{o}nwall's lemma, we have
\begin{equation*}
\left\vert Y\left( r\right) \right\vert \leq C_{R}\exp \left(
\int_{R}^{r}s^{-1-\frac{n}{n-1}}ds\right) \leq C_{R}\text{,}
\end{equation*}%
which implies%
\begin{equation}
\underset{r\geq R}{\sup }\left\vert Y\left( r\right) \right\vert <\infty 
\text{.}  \label{Yr}
\end{equation}%
Combining \eqref{Yr} with \eqref{pd}, one has $\left\vert \omega
^{\prime }\left( r\right) \right\vert \leq \frac{C}{r}$, and then%
\begin{equation}
\left\vert \omega \left( r\right) \right\vert \leq \left\vert \omega \left(
R\right) \right\vert +C\int_{R}^{r}\frac{1}{s}ds\leq C_{R}\left( 1+\log
r\right).\label{W-D}
\end{equation}%
This, together with \eqref{Y-D}, yields
\begin{equation*}
|Y(r_2)-Y(r_1)|
\leq\int_{r_1}^{r_2}|Y'(s)| ds<\varepsilon,
\end{equation*}
for any $\varepsilon>0$ and $r_2>r_1\geq R_\varepsilon$,
where $R_\varepsilon>R$ is sufficiently large.

By the Cauchy criterion, $Y_\infty:=\lim_{r\to\infty}Y(r)$
exists. Hence,
\begin{equation*}
r\omega ^{\prime }=\frac{Y\left( r\right) }{\left\vert r\eta _{0}^{\prime
}\right\vert ^{n-2}}\rightarrow \frac{Y_{\infty }}{\left( \frac{n^{2}}{n-1}%
\right) ^{n-2}}=A\text{,}
\end{equation*}%
as $r\rightarrow  +\infty$. From (\ref{conver}) and \eqref{Yr}, it follows that 
\begin{equation}
\left\vert \frac{Y\left( r\right) }{\left\vert r\eta _{0}^{\prime
}\right\vert ^{n-2}}-\frac{Y_{\infty }}{\left( \frac{n^{2}}{n-1}\right)
^{n-2}}\right\vert =\frac{1}{\left( \frac{n^{2}}{n-1}\right) ^{n-2}}%
\left\vert Y\left( r\right) -Y_{\infty }+O\left( r^{-\frac{n}{n-1}}\right)
\right\vert \text{.}  \label{explict}
\end{equation}%
Combining (\ref{Y-D}) and (\ref{W-D}), we have 
\begin{equation}
\left\vert Y\left( r\right) -Y_{\infty }\right\vert \leq \int_{r}^{\infty
}\left\vert Y^{\prime }\left( s\right) \right\vert ds\leq C\int_{r}^{\infty
}s^{-1-\frac{n}{n-1}}\left( \log s\right) ^{2}ds=O\left( r^{-\frac{n}{n-1}%
}\left( \log r\right) ^{2}\right) \text{.}  \label{chazhi}
\end{equation}%
Inserting (\ref{chazhi}) into (\ref{explict}), we obtain 
\begin{equation*}
r\omega ^{\prime }=A+O\left( r^{-\frac{n}{n-1}}\left( \log r\right)
^{2}\right) \text{\ \ as } r\rightarrow \infty,
\end{equation*}%
and then  
\begin{equation*}
\omega \left( r\right) =A\log r+A_0+O\left( r^{-\frac{n}{n-1}}\left( \log
r\right) ^{2}\right) \text{\ \ as } r\rightarrow \infty,
\end{equation*}%
for some constant $A_0$. 

We now determine the value of $A$. For any $\lambda >0$, we
define $\eta _{\lambda }:=\eta _{0}\left( \lambda x\right) +n\log \lambda $.
A direct computation using \eqref{Liuwel} shows that
\begin{equation}
-\Delta_n\eta_\lambda-C_0e^{\eta_\lambda}=0
\quad\text{in }\mathbb{R}^n.
\label{etalambda}
\end{equation}
Set%
\begin{equation*}
Z_{0}:=\frac{\partial \eta _{\lambda }}{\partial \lambda }|_{\lambda =1}=n%
\frac{1-\frac{a}{n-1}r^{\frac{n}{n-1}}}{1+ar^{\frac{n}{n-1}}}\text{,}
\end{equation*}%
where $a=\frac{\alpha _{n}}{n^{\frac{n}{n-1}}}$. Differentiating both sides
of (\ref{etalambda}) with respect to $\lambda $, we have%
\begin{equation}
-L_{\eta _{0}}Z_{0}-C_{0}e^{\eta _{0}}Z_{0}=0\text{,}  \label{eq of z}
\end{equation}%
with $L_{\eta _{0}}$ defined in Lemma \ref{omegak}. Multiplying \eqref{eq of omega} by $Z_0$ and subtracting
$\omega$ times \eqref{eq of z}, we obtain
\begin{equation*}
-\left( n-1\right) \left[ r^{n-1}\left\vert \eta _{0}^{\prime }\right\vert
^{n-2}\left( Z_{0}\omega ^{\prime }-\omega Z_{0}^{\prime }\right) \right]
^{\prime }=r^{n-1}\frac{C_{0}}{n\alpha _{n}}e^{\eta _{0}}Z_{0}\left( \eta
_{0}+\frac{\eta _{0}^{2}}{2}\right) \text{.}
\end{equation*}%
Integrating the above identity over $(\delta,R)$ yields
\begin{eqnarray*}
&&\left( n-1\right) \delta ^{n-1}\left\vert \eta _{0}^{\prime }\left( \delta
\right) \right\vert ^{n-2}\left( Z_{0}\left( \delta \right) \omega ^{\prime
}\left( \delta \right) -\omega \left( \delta \right) Z_{0}^{\prime }\left(
\delta \right) \right) \\
&&-\left( n-1\right) R^{n-1}\left\vert \eta _{0}^{\prime }\left( R\right)
\right\vert ^{n-2}\left( Z_{0}\left( R\right) \omega ^{\prime }\left(
R\right) -\omega \left( R\right) Z_{0}^{\prime }\left( R\right) \right) \\
&=&\int_{\delta }^{R}r^{n-1}\frac{C_{0}}{n\alpha _{n}}e^{\eta
_{0}}Z_{0}\left( \eta _{0}+\frac{\eta _{0}^{2}}{2}\right) dr\text{.}
\end{eqnarray*}%
Letting $\delta \rightarrow 0$, we have
\begin{equation}
-\left( n-1\right) R^{n-1}\left\vert \eta _{0}^{\prime }\left( R\right)
\right\vert ^{n-2}\left( Z_{0}\left( R\right) \omega ^{\prime }\left(
R\right) -\omega \left( R\right) Z_{0}^{\prime }\left( R\right) \right)
=\int_{0}^{R}r^{n-1}\frac{C_{0}}{n\alpha _{n}}e^{\eta _{0}}Z_{0}\left( \eta
_{0}+\frac{\eta _{0}^{2}}{2}\right) dr\text{.}  \label{equality}
\end{equation}%
As $R\to\infty$, a direct calculation yields
\begin{equation}\label{complex}
\begin{aligned}
&R^{n-1}|\eta_0'(R)|^{n-2}Z_0(R)\omega'(R)\\
=&-\frac{n}{n-1}\left(\frac{n^2}{n-1}\right)^{n-2}A
+O\left(R^{-\frac{n}{n-1}}(\log R)^2\right)\\
\to&-\frac{n}{n-1}\left(\frac{n^2}{n-1}\right)^{n-2}A,
\end{aligned}
\end{equation}
and%
\begin{equation}
R^{n-1}\left\vert \eta _{0}^{\prime }\left( R\right) \right\vert
^{n-2}\omega \left( R\right) Z_{0}^{\prime }\left( R\right) =O\left( R^{-%
\frac{n}{n-1}}\log R\right) \rightarrow 0.\label{easy}
\end{equation}%
Letting $R\to\infty$ in \eqref{equality} and using
\eqref{complex} and \eqref{easy}, we obtain
\begin{equation*}
A=\frac{1}{n\left( n\frac{n}{n-1}\right) ^{n-2}}\int_{0}^{\infty }r^{n-1}%
\frac{C_{0}}{n\alpha _{n}}e^{\eta _{0}}Z_{0}\left( \eta _{0}+\frac{\eta
_{0}^{2}}{2}\right) dr=-\frac{n}{\alpha _{n}\left( n-1\right) }\left(
n\sum_{k=1}^{n}\frac{1}{k}-1\right),
\end{equation*}
and the proof is finished.
\end{proof}

Lemma \ref{th1.1} describes the asymptotic behavior of
$\eta_k$ on every fixed ball $B_R$, but does not provide
estimates on the entire annular region
$B_{r_k^{-1}}\setminus B_R$.
Combining Lemmas \ref{th1.1}-\ref{aloglemmas}, we obtain the following crucial estimate
for $u_k$ away from the blow-up point.

\begin{lemma}
\label{leq} Fix $R_{0}>1$ such that $\omega \leq -1$ on $%
[R_{0},\infty )$, where $\omega $ is given by \eqref{eqofomega}; such an $%
R_{0}$ exists thanks to \eqref{Alog}. Then for $k$ large enough, 
\begin{equation*}
\eta _{k}(r)\leq \eta _{0}(r)\quad \text{for }r\in \lbrack R_{0},r_{k}^{-1}],
\end{equation*}%
or equivalently 
\begin{equation*}
u_{k}(r)\leq c_{k}-\frac{n-1}{\alpha _{n}c_{k}^{\frac{1}{n-1}}}\log \left( 1+%
\frac{\alpha _{n}}{n^{\frac{n}{n-1}}}\left(\frac{r}{r_k}\right) ^{%
\frac{n}{n-1}}\right) \quad \text{for }r\in \lbrack r_{k}R_{0},1].
\end{equation*}
\end{lemma}

\begin{proof}
Write 
\begin{equation*}
\eta _{k}=\eta _{0}+\varepsilon _{k}\omega +\psi _{k},
\end{equation*}%
where $\psi _{k}=o(\varepsilon _{k})$ in $C_{\mathrm{loc}}^{1}([0,\infty ))$ due to
Lemma \ref{omegak}. Define 
\begin{equation}
Q_{1}(r):=-(n-1)r^{n-1}|\eta _{0}^{\prime }|^{n-2}\omega ^{\prime }(r),
\label{Q1}
\end{equation}%
\begin{equation}
P_{k}(r):=(-r\eta _{k}^{\prime })^{n-1},\ \ P_{0}(r):=(-r\eta
_{0}^{\prime })^{n-1}  \label{Pk}
\end{equation}%
and 
\begin{equation*}
\chi _{k}(r):=P_{k}(r)-P_{0}(r)-\varepsilon _{k}Q_{1}(r).
\end{equation*}

Step 1. In this step, we estimate $\psi_k$ and $\chi_k$ on a fixed
interval $[0,T]$.
It follows from the definitions of $P_{k},P_{0},Q_{1},\chi _{k}$  
that 
\begin{align}
\psi_k'(r)
&=\eta_k'-\eta_0'-\varepsilon_k\omega' \notag\\
&=-\frac{1}{r}\left[
\bigl((-r\eta_k')^{n-1}\bigr)^{\frac{1}{n-1}}
-\bigl((-r\eta_0')^{n-1}\bigr)^{\frac{1}{n-1}}
-\frac{\varepsilon_k}{n-1}
\bigl((-r\eta_0')^{n-1}\bigr)^{\frac{2-n}{n-1}}Q_1
\right] \notag\\
&=-\frac{1}{r}\left[
\bigl(P_0+\varepsilon_k Q_1+\chi_k\bigr)^{\frac{1}{n-1}}
-P_0^{\frac{1}{n-1}}
-\frac{\varepsilon_k}{n-1}P_0^{\frac{2-n}{n-1}}Q_1
\right] \notag\\
&=-r^{\frac{1}{n-1}}\left[
\left(\frac{P_0+\varepsilon_k Q_1+\chi_k}{r^n}\right)^{\frac{1}{n-1}}
-\left(\frac{P_0}{r^n}\right)^{\frac{1}{n-1}}
-\frac{\varepsilon_k}{n-1}
\left(\frac{P_0}{r^n}\right)^{\frac{2-n}{n-1}}
\frac{Q_1}{r^n}
\right].
\label{phi'}
\end{align}
In view of \eqref{Liuwel}, \eqref{eqofomega}, (\ref{Taylor}) and the fact that $\eta _{k},\eta
_{0}$ are radially decreasing, we have 
\begin{equation}
P_{k}^{\prime }(r)=-r^{n-1}\Delta _{n}\eta _{k}=C_{0}r^{n-1}F_{\varepsilon
_{k}}(\eta _{k}(r)),  \label{Pkdef}
\end{equation}%
\begin{equation}
P_{0}^{\prime }(r)=-r^{n-1}\Delta _{n}\eta _{0}=C_{0}r^{n-1}e^{\eta _{0}(r)}
\label{P0def}
\end{equation}%
and 
\begin{equation}
Q_{1}^{\prime }(r)=C_{0}r^{n-1}e^{\eta _{0}(r)}\left[ \omega (r)+\frac{1}{%
n\alpha _{n}}\left( \eta _{0}(r)+\frac{\eta _{0}^{2}(r)}{2}\right) \right] .
\label{Qdef}
\end{equation}%
Integrating \eqref{P0def} from $0$ to $r$, and using $P_{0}(0)=0$, we have 
\begin{equation*}
P_{0}(r)=C_{0}\int_{0}^{r}s^{n-1}e^{\eta _{0}(s)} ds.
\end{equation*}%
Since $\eta _{0}(0)=0$, we obtain 
\begin{equation*}
P_{0}(r)=C_{0}\int_{0}^{r}s^{n-1}(1+o(1))ds=\frac{C_{0}}{n}%
r^{n}+o(r^{n}),   
\end{equation*}%
as $r\rightarrow 0$. Then, for any fixed $T>0$, there exist constants $c_{T},C_{T}>0$ such that 
\begin{equation}
c_{T}\leq \frac{P_{0}(r)}{r^{n}}\leq C_{T},~~  0< r\leq T.
\label{P0rn}
\end{equation}%
From \eqref{Qdef}, $Q_{1}(0)=0$ and $\eta _{0}$, $\omega $ are uniformly
bounded in $[0,T]$, we have 
\begin{equation}
\frac{|Q_{1}(r)|}{r^{n}}\leq C_{T}, \ \   0<r\leq T.  \label{Qrn}
\end{equation}%
Combining \eqref{Pkdef}-\eqref{Qdef} and using the fact that $P_{k}(0)=P_{0}(0)=Q_{1}(0)=0$%
, we obtain 
\begin{align}
\frac{\chi _{k}(r)}{r^{n}}& =\frac{P_{k}(r)-P_{0}(r)-\varepsilon _{k}Q_{1}(r)%
}{r^{n}}  \notag \\
& =\frac{C_{0}}{r^{n}}\int_{0}^{r}s^{n-1}\left\{ F_{\varepsilon _{k}}(\eta
_{k})-e^{\eta _{0}}-\varepsilon _{k}e^{\eta _{0}}\left[ \omega +\frac{1}{%
n\alpha _{n}}\left( \eta _{0}+\frac{\eta _{0}^{2}}{2}\right) \right]
\right\} ds.  \label{chi}
\end{align}%
Since $\psi _{k}=o(\varepsilon _{k})$ in $C^{1}([0,T])$, we get 
\begin{equation*}
e^{\eta _{k}}=e^{\eta _{0}+\varepsilon _{k}\omega +\psi _{k}}=e^{\eta
_{0}}[1+\varepsilon _{k}\omega +\psi _{k}+O((\varepsilon _{k}\omega +\psi
_{k})^{2})]
\end{equation*}%
and 
\begin{align*}
\eta _{k}+\frac{\eta _{k}^{2}}{2}& =\eta _{0}+\varepsilon _{k}\omega +\psi
_{k}+\frac{1}{2}(\eta _{0}+\varepsilon _{k}\omega +\psi _{k})^{2} \\
& =\eta _{0}+\varepsilon _{k}\omega +\psi _{k}+\frac{1}{2}\eta _{0}^{2}+\eta
_{0}(\varepsilon _{k}\omega +\psi _{k})+\frac{1}{2}(\varepsilon _{k}\omega
+\psi _{k})^{2} \\
& =\eta _{0}+\frac{1}{2}\eta _{0}^{2}+(1+\eta _{0})(\varepsilon _{k}\omega
+\psi _{k})+\frac{1}{2}(\varepsilon _{k}\omega +\psi _{k})^{2}.
\end{align*}%
Hence, 
\begin{align*}
F_{\varepsilon _{k}}(\eta _{k})=F_{\varepsilon _{k}}(\eta _{0}+\varepsilon
_{k}\omega +\psi _{k})={}& e^{\eta _{0}}+\varepsilon _{k}e^{\eta _{0}}\left[
\omega +\frac{1}{n\alpha _{n}}\left( \eta _{0}+\frac{\eta _{0}^{2}}{2}%
\right) \right]+e^{\eta _{0}}\psi _{k}+O\left( \varepsilon _{k}^{2}\right) .
\end{align*}%
This, together with \eqref{chi} implies 
\begin{equation}
\left\vert \frac{\chi _{k}(r)}{r^{n}}\right\vert \leq C_{T}\left[
\sup_{0\leq s\leq r}\left\vert \psi _{k}(s)\right\vert +\varepsilon _{k}^{2}%
\right] ,\ \ 0< r\leq T,  \label{ckrn}
\end{equation}%
for big enough $k$.

Expanding $\left(\frac{P_0+\varepsilon_k Q_1+\chi_k}
{r^n}\right)^{\frac{1}{n-1}}$ in a Taylor series
about $\frac{P_0}{r^n}$, we have
\begin{equation*}
\left( \frac{P_{0}+\varepsilon _{k}Q_{1}+\chi _{k}}{r^{n}}\right) ^{\frac{1}{%
n-1}}=\left( \frac{P_{0}}{r^{n}}\right) ^{\frac{1}{n-1}}+\frac{1}{n-1}\left( 
\frac{P_{0}}{r^{n}}\right) ^{\frac{2-n}{n-1}}\left( \varepsilon _{k}\frac{%
Q_{1}}{r^{n}}+\frac{\chi _{k}}{r^{n}}\right) +O\left[ \left( \varepsilon _{k}%
\frac{Q_{1}}{r^{n}}+\frac{\chi _{k}}{r^{n}}\right) ^{2}\right] .
\end{equation*}%
Using this expansion in \eqref{phi'}, we obtain
\begin{align}
|\psi _{k}^{\prime }(r)|& =r^{\frac{1}{n-1}}\left\vert \frac{1}{n-1}\left( 
\frac{P_{0}}{r^{n}}\right) ^{\frac{2-n}{n-1}}\frac{\chi _{k}}{r^{n}}+O\left[
\left( \varepsilon _{k}\frac{Q_{1}}{r^{n}}+\frac{\chi _{k}}{r^{n}}\right)
^{2}\right] \right\vert  \label{p'k} \\
& \leq C_{T}r^{\frac{1}{n-1}}\left[ \sup_{0\leq s\leq r}|\psi
_{k}(s)|+\varepsilon _{k}^{2}\right] ,  \notag
\end{align}%
where we have used \eqref{P0rn}, \eqref{Qrn} and \eqref{ckrn}.

By \eqref{p'k} and $\psi _{k}(0)=0$, for any $0\leq r\leq T$, we have 
\begin{equation*}
|\psi _{k}(r)|\leq \int_{0}^{r}|\psi _{k}^{\prime }(t)|dt\leq
C_{T}\int_{0}^{r}t^{\frac{1}{n-1}}\left (\sup_{0\leq s\leq t}|\psi
_{k}(s)|+\varepsilon _{k}^{2}\right) dt.
\end{equation*}%
Setting $H_k(r):=\sup\limits_{0\leq s\leq r}|\psi_k(s)|$
and taking the supremum of $|\psi_k(\rho)|$
over $0\leq\rho\leq r$, we obtain
\begin{equation*}
H_{k}(r)\leq C_{T}\int_{0}^{r}t^{\frac{1}{n-1}}\left( H_{k}(t)+\varepsilon
_{k}^{2}\right) dt.
\end{equation*}%
Using Gr\"{o}nwall's lemma, one has 
\begin{equation*}
H_{k}(r)\leq \varepsilon _{k}^{2}\left( \exp \left\{ C_{T}\int_{0}^{r}t^{%
\frac{1}{n-1}}dt\right\} -1\right) \text{ for }  0\leq r\leq T.
\end{equation*}%
Hence, 
\begin{equation}
\sup_{0\leq r\leq T}|\psi _{k}(r)|\leq C_{T}\varepsilon _{k}^{2}.
\label{phibound}
\end{equation}%
Inserting \eqref{phibound} into \eqref{ckrn}, we get 
\begin{equation*}
\frac{|\chi _{k}(r)|}{r^{n}}\leq C_{T}\varepsilon _{k}^{2} \text{\ \ for }  0<
r\leq T.
\end{equation*}%
In particular, we have
\begin{equation}
|\psi _{k}(T)|+|\chi _{k}(T)|\leq C_{T}\varepsilon _{k}^{2}.  \label{pkT}
\end{equation}%

Step 2. In this step, we establish some estimates to be used in the sequel. For simplicity, we set 
\begin{equation*}
E_{k}(r,\phi ):=F_{\varepsilon _{k}}\left( \eta _{0}(r)+\varepsilon
_{k}\omega (r)+\phi \right) -e^{\eta _{0}(r)}-\varepsilon _{k}e^{\eta
_{0}(r)}\left[ \omega (r)+\frac{1}{n\alpha _{n}}\left( \eta _{0}(r)+\frac{1}{%
2}\eta _{0}(r)^{2}\right) \right] .
\end{equation*}%
Indeed, we have
\begin{align*}
E_{k}(r,\phi )& =e^{\eta _{0}(r)}(e^{\varepsilon _{k}\omega (r)+\phi
}-1-\varepsilon _{k}\omega ) \\
& \text{ \ }+e^{\eta _{0}(r)}\frac{\varepsilon _{k}}{n\alpha _{n}}\left[
e^{\varepsilon _{k}\omega (r)+\phi }\left( \eta _{0}+\varepsilon _{k}\omega
+\phi +\frac{1}{2}(\eta _{0}+\varepsilon _{k}\omega +\phi )^{2}\right)
-(\eta _{0}+\frac{1}{2}\eta _{0}^{2})\right] \\
\text{ \ \ \ \ \ }& \text{\ \ }+e^{\eta _{0}(r)}e^{\varepsilon _{k}\omega
(r)+\phi }O(\varepsilon _{k}^{2}(1+|\eta _{0}+\varepsilon _{k}\omega +\phi
|)^{4}) \\
\text{ }:& =E_{1}+E_{2}+E_{3}.
\end{align*}%
By the definition of $\eta _{0}$ and Lemma \ref{aloglemmas}, we see that 
\begin{equation*}
|\eta _{0}(r)|+|\omega (r)|\leq C(1+\log (1+r)).  
\end{equation*}%
Assume that 
\begin{equation}
|\phi |\leq \delta, \ \ \varepsilon _{k}\left( 1+\log (1+r)\right)
^{2}\leq \delta \text{,}  \label{phi}
\end{equation}%
for some $\delta >0$ small enough. Then 
\[
\begin{aligned}
|E_1|
&\leq e^{\eta_0(r)}
\left(|\phi|+C|\varepsilon_k\omega(r)+\phi|^2\right)\\
&\leq Ce^{\eta_0(r)}
\left(|\phi|+\varepsilon_k^2(1+\log(1+r))^2
+\varepsilon_k(1+\log(1+r))|\phi|\right).
\end{aligned}
\]
Moreover,%
\begin{align*}
|E_{2}|& =e^{\eta _{0}(r)}\frac{\varepsilon _{k}}{n\alpha _{n}}\left\vert
\left( e^{\varepsilon _{k}\omega +\phi }-1\right) \left( \eta _{0}+\frac{1}{2%
}\eta _{0}^{2}\right) +e^{\varepsilon _{k}\omega +\phi }\left[ \left( 1+\eta
_{0}\right) \left( \varepsilon _{k}\omega +\phi \right) +\frac{1}{2}\left(
\varepsilon _{k}\omega +\phi \right) ^{2}\right] \right\vert \\
& \leq Ce^{\eta _{0}(r)}\varepsilon _{k}|\varepsilon _{k}\omega +\phi
|(1+\log (1+r))^{2}+Ce^{\eta _{0}(r)}\varepsilon _{k}|\varepsilon _{k}\omega
+\phi |^{2} \\
& \leq Ce^{\eta _{0}(r)}\left[ \varepsilon _{k}\phi ^{2}+\varepsilon
_{k}(1+\log (1+r))^{2}|\phi |+\varepsilon _{k}^{2}(1+\log (1+r))^{3}\right]
\end{align*}%
and 
\begin{equation*}
|E_{3}|\leq Ce^{\eta _{0}(r)}\left( \varepsilon _{k}^{2}(1+\log
(1+r))^{4}\right) .
\end{equation*}%
Combining the above estimates, we get 
\begin{equation}
|E_{k}(r,\phi )|\leq Ce^{\eta _{0}(r)}\left[ |\phi |+\varepsilon _{k}(1+\log
(1+r))^{2}|\phi |+\varepsilon _{k}^{2}(1+\log (1+r))^{4}\right] .  \label{Ek}
\end{equation}%
Similarly, if $\widetilde{\phi }$ is another function satisfying \eqref{phi}%
, one has
\begin{equation}
|E_{k}(r,\phi )-E_{k}(r,\widetilde{\phi })|\leq Ce^{\eta _{0}(r)}|\phi -%
\widetilde{\phi }|.  \label{2Ek}
\end{equation}
According to the definition of $\eta _{0}$, we have 
\begin{equation}
r^{n-1}e^{\eta _{0}(r)}=O\left( r^{-1-\frac{n}{n-1}}\right) \text{ as }%
r\rightarrow \infty \text{.}  \label{rn-1}
\end{equation}%
For $T\geq 1$, define%
\begin{equation*}
J_{T}:=\int_{T}^{\infty }r^{n-1}e^{\eta _{0}(r)}(1+\log r)^{4} dr,\ \  
I_{T}:=\int_{T}^{\infty }r^{n-1}e^{\eta _{0}(r)}\log \frac{r}{T} dr\text{.}
\end{equation*}%
By \eqref{rn-1}, we obtain\ 
\begin{equation*}
0\leq I_{T}\leq J_{T}\rightarrow 0\quad \text{as }T\rightarrow \infty .
\end{equation*}

Step 3. In this step, we will construct a self-map of a suitable closed set. Integrating \eqref{phi'} from $T$ to $r$, we obtain 
\begin{equation*}
\psi _{k}(r)=\psi _{k}(T)-\int_{T}^{r}\frac{1}{s}\left[ (P_{0}+\varepsilon
_{k}Q_{1}+\chi _{k})^{\frac{1}{n-1}}-P_{0}^{\frac{1}{n-1}}-\frac{\varepsilon
_{k}}{n-1}P_{0}^{\frac{2-n}{n-1}}Q_{1}\right] ds.
\end{equation*}%
From (\ref{chi}), we can rewrite $\chi _{k}$ as 
\begin{equation*}
\chi _{k}(r)=\chi _{k}(T)+C_{0}\int_{T}^{r}s^{n-1}E_{k}(s,\psi _{k}(s)) ds.
\end{equation*}%
Let $S>1$ be a constant to be determined in Step 6,
and set
\begin{equation*}
L_k:=\min\{Sc_k,r_k^{-1}\}.
\end{equation*}
Since $c_k\to\infty$ and $r_k^{-1}\to\infty$,
we have $T<L_k\leq Sc_k$ for sufficiently large $k$. Now, we consider a pair of continuous functions on $[T,L_{k}]$ satisfying 
\begin{equation*}
\phi (T)=\psi _{k}(T),\ \ \chi (T)=\chi _{k}(T).
\end{equation*}%
For any pair $(\phi ,\chi )$ for which the following expressions are well-defined, set 
\begin{equation}
\widetilde{\phi }(r):=\psi _{k}(T)-\int_{T}^{r}\frac{1}{s}\left[ \left(
P_{0}+\varepsilon _{k}Q_{1}+\chi \right) ^{\frac{1}{n-1}}-P_{0}^{\frac{1}{n-1%
}}-\frac{\varepsilon _{k}}{n-1}P_{0}^{\frac{2-n}{n-1}}Q_{1}\right] ds
\label{phiphik}
\end{equation}%
and 
\begin{equation}
\widetilde{\chi }(r):=\chi _{k}(T)+C_{0}\int_{T}^{r}s^{n-1}E_{k}(s,\phi
(s)) ds.  \label{chichik}
\end{equation}%
Fix $T_{0}\geq \max \{R_{0},1\}$. Since $P_0(r)\geq P_0(T_0)>0$ for $r\geq T_0$
and $\sup\limits_{r\geq T_0}|Q_1(r)|<\infty$,
Taylor's formula yields
\begin{equation*}
\left\vert (P_{0}+\varepsilon _{k}Q_{1}+\chi )^{\frac{1}{n-1}}-P_{0}^{\frac{1%
}{n-1}}-\frac{\varepsilon _{k}}{n-1}P_{0}^{\frac{2-n}{n-1}}Q_{1}\right\vert
\leq \overline{C}\left( |\chi |+\varepsilon _{k}^{2}\right)  
\end{equation*}%
for sufficiently large $k$ and sufficiently small $|\chi|$, where $\overline{C}>0$ is independent of $T$ and $k$. Hence 
\begin{equation}
|\widetilde{\phi }(r)-\psi _{k}(T)|\leq \overline{C}\int_{T}^{r}\frac{|\chi
(s)|+\varepsilon _{k}^{2}}{s} ds.  \label{wppT}
\end{equation}%
Denote by 
\begin{equation*}
\Vert h\Vert _{\ast }:=\sup_{T<r\leq L_{k}}\frac{|h(r)|}{\log (r/T)}\text{.}
\end{equation*}%
Fix $N\geq 1$ independent of $k,T$ such that 
\begin{equation}
\frac{\overline{C}}{N}\leq \frac{1}{4},  \label{chooseN}
\end{equation}%
then choose $T\geq T_{0}$ so large that 
\begin{equation}
CNI_{T}\leq \frac{1}{4}\text{.}  \label{chooseT}
\end{equation}%
Next, we choose $M\geq 1$ (to be fixed later) and work with the following
set of functions 
\begin{eqnarray*}
\mathcal{B}_{k} &=&\left\{ (\phi ,\chi ):\phi (T)=\psi _{k}(T),\chi (T)=\chi
_{k}(T),\Vert \phi -\psi _{k}(T)\Vert _{\ast }\leq MN\varepsilon
_{k}^{2},\right. \\
&&\left. \sup_{T\leq r\leq L_{k}}|\chi (r)|\leq M\varepsilon
_{k}^{2}.\right\}
\end{eqnarray*}%
For $(\phi ,\chi )\in \mathcal{B}_{k}$, using \eqref{pkT}, we have 
\begin{equation}
|\phi (r)|\leq C_{T}\varepsilon _{k}^{2}+MN\varepsilon _{k}^{2}\log \frac{r}{%
T}.  \label{pr}
\end{equation}%
Since $\varepsilon_k=c_k^{-\frac{n}{n-1}}$
and $L_k\leq Sc_k$, we obtain
\begin{equation}
\varepsilon _{k}\bigl(1+\log L_{k}\bigr)^{2}\leq \varepsilon _{k}\bigl(%
1+\log (Sc_{k})\bigr)^{2}\rightarrow 0.  \label{eS0}
\end{equation}
Now, for $(\phi ,\chi )\in \mathcal{B}_{k}$, by \eqref{wppT}, \eqref{chooseN}
and the fact that $M\geq 1$, we have 
\begin{equation*}
|\widetilde{\phi }(r)-\psi _{k}(T)|\leq \overline{C}(M+1)\varepsilon
_{k}^{2}\log \frac{r}{T}\leq 2\overline{C}M\varepsilon _{k}^{2}\log \frac{r}{%
T}\leq MN\varepsilon _{k}^{2}\log \frac{r}{T},
\end{equation*}%
this implies 
\begin{equation}
\Vert \widetilde{\phi }-\psi _{k}(T)\Vert _{\ast }\leq MN\varepsilon
_{k}^{2}.  \label{wp*}
\end{equation}%
From \eqref{pr} and \eqref{eS0}, for $k$ sufficiently large, such a $\phi $
satisfies \eqref{phi}, then \eqref{Ek} yields 
\begin{equation*}
|E_{k}(s,\phi (s))|\leq Ce^{\eta _{0}(s)}\left( |\phi (s)|+\varepsilon
_{k}^{2}(1+\log s)^{4}\right) .
\end{equation*}%
It follows from \eqref{pkT}, \eqref{rn-1}, \eqref{chichik} and \eqref{pr}
that 
\begin{align}
& \sup_{T\leq r\leq L_{k}}|\widetilde{\chi }(r)|  \notag \\
\leq {}& C_{T}\varepsilon _{k}^{2}+C\int_{T}^{L_k}s^{n-1}e^{\eta
_{0}(s)}|\phi (s)| ds+C\varepsilon _{k}^{2}\int_{T}^{L_k}s^{n-1}e^{\eta
_{0}(s)}(1+\log s)^{4} ds  \notag \\
\leq {}& C_{T}\varepsilon _{k}^{2}+C\left( C_{T}\varepsilon
_{k}^{2}J_{T}+MN\varepsilon _{k}^{2}I_{T}\right) +C\varepsilon _{k}^{2}J_{T}
\notag \\
\leq {}& \varepsilon _{k}^{2}\left[ C_{T}+C(1+C_{T})J_{T}+CMNI_{T}\right] .
\label{wchi}
\end{align}%
Choose $M$ big enough such that 
\begin{equation}
C_{T}+C(1+C_{T})J_{T}\leq \frac{M}{2}.  \label{2M}
\end{equation}%
Inserting \eqref{chooseT} and \eqref{2M} into \eqref{wchi}, we derive that 
\begin{equation}
\sup_{T\leq r\leq L_{k}}|\widetilde{\chi }(r)|\leq \varepsilon
_{k}^{2}\left( \frac{M}{2}+\frac{M}{4}\right) \leq M\varepsilon _{k}^{2}.
\label{wcM}
\end{equation}%
Combining \eqref{wp*} and \eqref{wcM}, we obtain 
\begin{equation*}
\text{ if }(\phi ,\chi )\in \mathcal{B}_{k},\text{ then }  (\widetilde{\phi 
},\widetilde{\chi })\in \mathcal{B}_{k},
\end{equation*}%
that is, $(\phi ,\chi )\mapsto (\widetilde{\phi },\widetilde{\chi })$ sends $%
\mathcal{B}_{k}$ into itself.

Step 4. In this step, we will show that $(\phi ,\chi )\mapsto (\widetilde{\phi },%
\widetilde{\chi })$ is a contraction. For $(\phi ,\chi ),(\widehat{\phi },%
\widehat{\chi })\in \mathcal{B}_{k}$, using \eqref{phiphik} and the mean
value theorem, we have 
\begin{equation*}
\begin{aligned}
|\widetilde{\phi}-\widetilde{\widehat{\phi}}|
=\left|\int_T^r\frac{1}{s}
\left[(P_0+\varepsilon_k Q_1+\chi)^{\frac{1}{n-1}}
-(P_0+\varepsilon_k Q_1+\widehat{\chi})^{\frac{1}{n-1}}
\right]ds\right|\leq\widehat{C}\int_T^r\frac{1}{s}
|\chi-\widehat{\chi}| ds.
\end{aligned}
\end{equation*}
where $\frac{\widehat{C}}{N}\leq \frac{1}{4}$, provided that $N$ is chosen
sufficiently large in Step 3. This implies 
\begin{equation}
\Vert \widetilde{\phi }-\widetilde{\widehat{\phi }}\Vert _{\ast }\leq \widehat{C}
\sup_{T\leq r\leq L_{k}}|\chi (r)-\widehat{\chi }(r)|.  \label{st}
\end{equation}%
From \eqref{2Ek} and \eqref{chichik}, we get 
\begin{align}
\sup_{T\leq r\leq L_{k}}|\widetilde{\chi }(r)-\widetilde{\widehat{\chi }}%
(r)|\leq {}& C\int_{T}^{L_k}s^{n-1}e^{\eta _{0}(s)}|\phi (s)-\widehat{%
\phi }(s)| ds  \notag \\
\leq {}& C\Vert \phi -\widehat{\phi }\Vert _{\ast }\int_{T}^{\infty
}s^{n-1}e^{\eta _{0}(s)}\log (s/T) ds\leq CI_{T}\Vert \phi -\widehat{\phi }%
\Vert _{\ast }.  \label{org}
\end{align}%
Let $\mathcal{B}_{k}$ be equipped with the metric 
\begin{equation*}
d\left( \left( \phi ,\chi \right) ,(\widehat{\phi },\widehat{\chi })\right)
=\max \left\{ \Vert \phi -\widehat{\phi }\Vert _{\ast },N\Vert \chi -%
\widehat{\chi }\Vert _{\infty }\right\} .
\end{equation*}%
From \eqref{chooseN}, \eqref{chooseT}, \eqref{st} and \eqref{org}, we have%
\begin{eqnarray*}
d\left( \left( \widetilde{\phi },\widetilde{\chi }\right),\left( \widetilde{%
\widehat{\phi }},\widetilde{\widehat{\chi }}\right) \right) &=&\max \left\{
\Vert \widetilde{\phi }-\widetilde{\widehat{\phi }}\Vert _{\ast },N\Vert 
\widetilde{\chi }-\widetilde{\widehat{\chi }}\Vert _{\infty }\right\} \\
&\leq &\max \left\{ \frac{\hat{C}}{N}N\Vert \chi -\widehat{\chi }\Vert
_{\infty },CNI_{T}\Vert \phi -\widehat{\phi }\Vert _{\ast }\right\} \\
&\leq &\frac{1}{4}d\left( \left( \phi ,\chi \right) ,(\widehat{\phi },%
\widehat{\chi })\right) .
\end{eqnarray*}%

It remains to show that $(\mathcal{B}_{k},d)$ is complete. Let $\left\{
\left( \phi _{j},\chi _{j}\right) \right\} $ be a Cauchy sequence in $\left( 
\mathcal{B}_{k},d\right) $. Since%
\begin{equation*}
\left\vert \left\vert \phi _{i}-\phi _{j}\right\vert \right\vert _{\infty
}\leq \log \left( L_{k}/T\right) \left\vert \left\vert \phi _{i}-\phi
_{j}\right\vert \right\vert _{\ast }\text{,}
\end{equation*}%
both $\left\{ \phi _{j}\right\} $ and $\left\{ \chi _{j}\right\} $ are
Cauchy sequences in $C\left( \left[ T,L_{k}\right] \right) $. Hence there
exist $\phi $, $\chi \in C\left( \left[ T,L_{k}\right] \right) $ such that $%
\phi _{j}\rightarrow \phi $, $\chi _{j}\rightarrow \chi $ uniformly on $%
\left[ T,L_{k}\right] $, which yields 
\begin{equation*}
\phi \left( T\right) =\psi _{k}(T),\text{ \ }\chi (T)=\chi _{k}(T)
\end{equation*}%
and%
\begin{equation*}
\Vert \phi -\psi _{k}(T)\Vert _{\ast }\leq MN\varepsilon _{k}^{2}\text{, \ \ 
}\left\vert \left\vert \chi \right\vert \right\vert _{\infty }\leq
M\varepsilon _{k}^{2}\text{.}
\end{equation*}%
Hence, $\left( \phi ,\chi \right) \in \mathcal{B}_{k}$. Moreover, $\Vert
\phi -\phi _{i}\Vert _{\ast }\leq \underset{j\rightarrow \infty }{\lim \inf }%
\Vert \phi _{j}-\phi _{i}\Vert _{\ast }\rightarrow 0$ as $i\rightarrow
\infty $. Thus, $d\left( \left( \phi _{i},\chi _{i}\right) ,\left( \phi
,\chi \right) \right) \rightarrow 0$, which proves the completeness of $%
\left( \mathcal{B}_{k},d\right) $. Finally, by \eqref{pkT} and the choice
of $M$, the constant pair $(\psi _{k}(T),\chi _{k}(T))$ belongs to $\mathcal{%
B}_{k}$, so that $\mathcal{B}_{k}$ is nonempty.

Therefore, the mapping $(\phi ,\chi )\mapsto\left( \widetilde{\phi},\widetilde{%
\chi}\right) $ is a strict contraction on $\mathcal{B}_{k}$. By Banach's
fixed point theorem, it admits a unique fixed point.

In particular the map has a fixed point $(\phi ,\chi )\in \mathcal{B}_{k}$%
, which satisfies
\begin{equation}
\left\{
\begin{array}{l}
\phi'=-\frac{1}{r}\left[
(P_0+\varepsilon_k Q_1+\chi)^{\frac{1}{n-1}}
-P_0^{\frac{1}{n-1}}
-\frac{\varepsilon_k}{n-1}P_0^{\frac{2-n}{n-1}}Q_1
\right],\\[6pt]
\chi'=C_0r^{n-1}E_k(r,\phi),
\end{array}
\right.
\label{sys}
\end{equation}
with initial data 
\begin{equation*}
\phi (T)=\psi _{k}(T),\ \ \chi (T)=\chi _{k}(T).
\end{equation*}%
Since 
\begin{equation*}
P_{0}+\varepsilon _{k}Q_{1}+\chi >0\text{ \ in }[T,L_{k})\text{,}
\end{equation*}%
the right-hand side of \eqref{sys} is locally Lipschitz
with respect to $(\phi,\chi)$ for $r\in[T,L_k)$.
Hence, by uniqueness for the Cauchy problem, we have 
\begin{equation*}
(\phi ,\chi )=(\psi _{k},\chi _{k})\quad \text{on }[T,L_{k}),
\end{equation*}%
that is, the fixed point must be $(\psi _{k},\chi _{k})$. By continuity, $(\phi,\chi)=(\psi_k,\chi_k)$
also holds on $[T,L_k]$. Consequently, for $T\leq r\leq L_{k},$ we have
\begin{equation*}
|\psi _{k}(r)|\leq C_{T}\varepsilon _{k}^{2}+MN\varepsilon _{k}^{2}\log
(r/T) 
\end{equation*}%
and 
\begin{equation}
|\chi _{k}(r)|\leq M\varepsilon _{k}^{2}. 
\label{cMe}
\end{equation}%
In view of $\varepsilon _{k}^{2}\log (Sc_{k})=o(\varepsilon _{k})$ and $%
L_{k}\leq Sc_{k}$, we have 
\begin{equation}
\sup_{T\leq r\leq L_{k}}|\psi _{k}(r)|=o(\varepsilon _{k}).  \label{poe}
\end{equation}

Step 5. We prove that $\eta _{k}<\eta _{0}$ in $[R_{0},L_{k}]$. Recall that $%
\omega \leq -1$ on $[R_{0},\infty )$. Using \eqref{phibound} and (\ref{poe}%
), one has 
\begin{equation*}
\eta _{k}(r)-\eta _{0}(r)=\varepsilon _{k}\omega (r)+\psi _{k}(r)\leq
-\varepsilon _{k}+C_{T}\varepsilon _{k}^{2}<0\text{,\ \ for }r\in \lbrack R_{0},T],
\end{equation*}%
for sufficiently large $k$. By \eqref{poe}, for any  $r\in \lbrack T,L_{k}]$,  we get 
\begin{equation*}
\eta _{k}(r)-\eta _{0}(r)=\varepsilon _{k}\omega (r)+\psi _{k}(r)\leq
-\varepsilon _{k}+o(\varepsilon _{k})<0\text{.}
\end{equation*}%
Thus, 
\begin{equation}
\eta _{k}(r)<\eta _{0}(r)\text{,\ \ for }r\in \lbrack R_{0},L_k].  \label{eke0}
\end{equation}%

Step 6. We prove that $\eta_k<\eta_0$ on
$[R_0,r_k^{-1}]$.
If $L_k=r_k^{-1}$, the desired conclusion follows
immediately from \eqref{eke0}.
It therefore remains to consider the case
\begin{equation*}
L_k=Sc_k<r_k^{-1}.
\end{equation*}
In this case, it suffices to show that $\eta_k<\eta_0$
on $(Sc_k,r_k^{-1}]$. A direct computation gives 
\begin{equation}
P_{0}(r)=\left( \frac{n^{2}}{n-1}\right) ^{n-1}\left[ \frac{\frac{\alpha _{n}%
}{n^{\frac{n}{n-1}}}r^{\frac{n}{n-1}}}{1+\frac{\alpha _{n}}{n^{\frac{n}{n-1}}%
}r^{\frac{n}{n-1}}}\right] ^{n-1}.  \label{P0}
\end{equation}%
Set 
\begin{equation*}
P_{\infty }:=\left( \frac{n^{2}}{n-1}\right) ^{n-1}.
\end{equation*}%
It is easy to see that $P_{0}(r)\rightarrow P_{\infty }$ as $r\rightarrow
\infty $ and 
\begin{equation}
P_{\infty }-P_{0}(r)=\frac{P_{\infty }(n-1)n^{\frac{n}{n-1}}}{\alpha _{n}}%
r^{-\frac{n}{n-1}}+O\left( r^{-\frac{2n}{n-1}}\right) .  \label{PiP0}
\end{equation}%

We claim that 
\begin{equation}
P_{k}(Sc_{k})>P_{\infty },  \label{PkPi}
\end{equation}%
for $k$ sufficiently large. Indeed, using \eqref{cMe} and \eqref{PiP0}, we
obtain 
\begin{align*}
P_{k}(Sc_{k})-P_{\infty }&
=P_{k}(Sc_{k})-P_{0}(Sc_{k})+P_{0}(Sc_{k})-P_{\infty } \\
& =\varepsilon _{k}Q_{1}(Sc_{k})-\frac{P_{\infty }(n-1)n^{\frac{n}{n-1}}}{%
\alpha _{n}}(Sc_{k})^{-\frac{n}{n-1}}+O\left( (Sc_{k})^{-\frac{2n}{n-1}%
}\right) +O(\varepsilon _{k}^{2}).
\end{align*}
From Lemma \ref{aloglemmas}, one has 
\begin{equation*}
Q_{1}(Sc_{k})\rightarrow Q_{\infty }:=-(n-1)A\left( \frac{n^{2}}{n-1}\right)
^{n-2}>0.
\end{equation*}%
Since $(Sc_{k})^{-\frac{n}{n-1}}=S^{-\frac{n}{n-1}}\varepsilon _{k}$, we get 
\begin{equation*}
P_{k}(Sc_{k})-P_{\infty }=\varepsilon _{k}\left[ Q_{\infty }-\frac{P_{\infty
}(n-1)n^{\frac{n}{n-1}}}{\alpha _{n}}S^{-\frac{n}{n-1}}+o(1)\right] .
\end{equation*}%
As $Q_{\infty }>0$, choosing $S$ sufficiently large yields \eqref{PkPi} for all sufficiently large $k$.

Since $P_k$ is nondecreasing on $[Sc_k,r_k^{-1}]$
(as $P_k'(r)\geq0$) and $P_0(r)<P_\infty$ by
\eqref{P0}, it follows from \eqref{PkPi} that
\begin{equation}
P_k(r)\geq P_k(Sc_k)>P_\infty>P_0(r),
\ \ \text{for }r\in[Sc_k,r_k^{-1}].
\label{PkP0}
\end{equation}
Due to $\eta _{k}^{\prime }(r)=-\frac{P_{k}(r)^{1/(n-1)}}{r}$, $\eta
_{0}^{\prime }(r)=-\frac{P_{0}(r)^{1/(n-1)}}{r}$ and using \eqref{PkP0}, we
get 
\begin{equation*}
\eta _{k}^{\prime }(r)<\eta _{0}^{\prime }(r),\text{\ \ for }  r\in \lbrack
Sc_{k},r_{k}^{-1}],
\end{equation*}%
which, together with $\eta _{k}(Sc_{k})<\eta _{0}(Sc_{k})$ gives 
\begin{equation*}
\eta _{k}(r)-\eta _{0}(r)=\eta _{k}(Sc_{k})-\eta
_{0}(Sc_{k})+\int_{Sc_{k}}^{r}\bigl(\eta _{k}^{\prime }(s)-\eta _{0}^{\prime
}(s)\bigr) ds<0, \text{\ \ for }  r\in \lbrack Sc_{k},r_{k}^{-1}].
\end{equation*}%
In view of \eqref{eke0}, we conclude that
\begin{equation*}
\eta _{k}(r)<\eta _{0}(r) \text{\ \ for } r\in [R_{0},r_{k}^{-1}],
\end{equation*}%
and the proof is finished.\medskip
\end{proof}

\bigskip With the above estimates, we are now in a position to prove Theorem \ref{Th1.1}.

\begin{proof}[Proof of Theorem \protect\ref{Th1.1}]
If $c_{k}$ is uniformly bounded, we claim that 
\begin{equation}
\lambda _{k}\leq \lambda _{1}(B)c_{k}^{n-1-\frac{1}{n-1}}\leq C,  \label{eig}
\end{equation}%
where $\lambda _{1}(B)$ is the first Dirichlet eigenvalue of the $n$%
-Laplacian on $B$. Let $\varphi _{1}$ be a positive eigenfunction associated
with $\lambda _{1}(B)$. 
Applying Picone's inequality and testing \eqref{eq of uk}
with $\frac{\varphi_1^n}{(u_k+\delta)^{n-1}}$ for $\delta>0$,
we obtain
\begin{align*}
\lambda_1(B)\int_B\varphi_1^n dx
&=\int_B|\nabla\varphi_1|^n dx\\
&\geq\int_B|\nabla u_k|^{n-2}\nabla u_k
\cdot\nabla\left(
\frac{\varphi_1^n}{(u_k+\delta)^{n-1}}
\right) dx\\
&=\lambda_k\int_B
\frac{u_k^{\frac{1}{n-1}}}{(u_k+\delta)^{n-1}}
e^{\alpha_n u_k^{\frac{n}{n-1}}}\varphi_1^n dx.
\end{align*}
Letting $\delta\to0^+$ and using the monotone convergence
theorem, we obtain
\begin{equation*}
\lambda_1(B)\int_B\varphi_1^n dx
\geq\lambda_k\int_B
u_k^{\frac{1}{n-1}-(n-1)}
e^{\alpha_n u_k^{\frac{n}{n-1}}}\varphi_1^n dx.
\end{equation*}
Since $0<u_{k}\leq c_{k}$, we obtain%
\begin{equation*}
\lambda _{1}\left( B\right) \int_{B}\varphi _{1}^{n}dx\geq \lambda
_{k}c_{k}^{\frac{1}{n-1}-\left( n-1\right) }\int_{B}\varphi _{1}^{n}dx\text{,%
}
\end{equation*}%
which leads to (\ref{eig}). Thus, by (\ref{eq of uk}), $-\Delta _{n}u_{k}$
is uniformly bounded in $B$. By standard elliptic regularity estimates, up
to a subsequence, we have 
\begin{equation*}
\lambda _{k}\rightarrow \lambda _{\infty }, \text{ and }  u_{k}\rightarrow u_{\infty
}  \text{\ \ in }C^{1}(\overline{B}),
\end{equation*}%
which gives case (i).

We may therefore assume that $c_{k}\rightarrow +\infty $. It follows from Lemma \ref{leq} that
\begin{equation*}
u_k(r)\leq
-\frac{n}{\alpha_n c_k^{\frac{1}{n-1}}}
\log\left(\frac{\alpha_n^{\frac{n-1}{n}}}{n}
\frac{r}{r_k}\right)+c_k
\quad\text{for }r_kR_0\leq r\leq 1.
\end{equation*}
By the definition of $r_k$, the right-hand side
vanishes at
\begin{equation*}
r=\rho_k:=\frac{n}{\alpha_n^{\frac{n-1}{n}}}
\lambda_k^{-\frac{1}{n}}c_k^{-\frac{1}{n-1}}.
\end{equation*}
Since $%
u_{k}>0$ in $B$, we have $\rho _{k}\geq 1$ for $k$ large enough.
Consequently,%
\begin{equation*}
\frac{n}{\alpha _{n}^{\frac{n-1}{n}}}\lambda _{k}^{-\frac{1}{n}}c_{k}^{-%
\frac{1}{n-1}}\geq 1
\end{equation*}%
which implies $\lambda _{k}\rightarrow 0$ as $k\rightarrow \infty $.

Set 
\begin{equation*}
f_{k}:=\lambda _{k}u_{k}^{\frac{n}{n-1}}e^{\alpha _{n}u_{k}^{\frac{n}{n-1}}}%
\text{.}
\end{equation*}%
From Lemma \ref{th1.1}, we have%
\begin{eqnarray}
\underset{R\rightarrow \infty }{\lim }\underset{k\rightarrow \infty }{\limsup }%
\int_{B_{Rr_{k}}}f_{k}dx&=&\underset{R\rightarrow \infty }{\lim }\underset{%
k\rightarrow \infty }{\limsup }\int_{B_{R}}\left( \frac{u_{k}\left(
r_{k}x\right) }{c_{k}}\right) ^{\frac{n}{n-1}}e^{\alpha _{n} \left(
u^{\frac{n}{n-1}}_{k}\left( r_{k}x\right)  -c_{k}^{\frac{n}{n-1}%
}\right) }dx  \notag \\
&=&\underset{R\rightarrow \infty }{\lim }\int_{B_{R}}e^{\eta _{0}}dx=1\text{.%
}  \notag
\end{eqnarray}
To establish the weak convergence of $f_k dx$
in \eqref{weakly}, it remains to show that
\begin{equation}
\underset{R\rightarrow \infty }{\lim }\underset{k\rightarrow \infty }{\limsup }%
\int_{B\backslash B_{Rr_{k}}}f_{k}dx=0\text{.}  \label{ball out}
\end{equation}%

Combining the definition of $r_{k}$ with Lemma \ref{leq}, we obtain, for $%
r\in \left[ R_{0}r_{k},1\right] $ and $k$ large enough, 
\begin{eqnarray*}
r^{n}f_{k}\left( r\right) &=&\left( \frac{r}{r_{k}}\right) ^{n}\left( \frac{%
u_{k}}{c_{k}}\right) ^{\frac{n}{n-1}}e^{\frac{\left\vert \frac{u_{k}}{c_{k}}%
\right\vert ^{\frac{n}{n-1}}-1}{\frac{n}{n-1}\left( \frac{u_{k}}{c_{k}}%
-1\right) }\eta _{k}} \\
&\leq &\left( \frac{r}{r_{k}}\right) ^{n}\left( \frac{u_{k}}{c_{k}}\right) ^{%
\frac{n}{n-1}}e^{\frac{n-1+\frac{u_{k}}{c_{k}}}{n}\eta _{0}} \\
&=&\frac{\left( \frac{r}{r_{k}}\right) ^{n}}{\left( 1+\frac{\alpha _{n}}{n^{%
\frac{n}{n-1}}}\left(\frac{r}{r_k}\right) ^{\frac{n}{n-1}}\right)
^{n-1}}\left( \frac{u_{k}}{c_{k}}\right) ^{\frac{n}{n-1}}\left( 1+\frac{%
\alpha _{n}}{n^{\frac{n}{n-1}}}\left(\frac{r}{r_k}\right) ^{\frac{%
n}{n-1}}\right) ^{-u_{k}\left( r\right) /c_{k}} \\
&\leq &C\left( \frac{u_{k}}{c_{k}}\right) ^{\frac{n}{n-1}}\left( 1+\frac{%
\alpha _{n}}{n^{\frac{n}{n-1}}}\left(\frac{r}{r_k}\right) ^{\frac{%
n}{n-1}}\right) ^{-u_{k}\left( r\right) /c_{k}}\text{.}
\end{eqnarray*}%
where in the first inequality we have used the concavity of $t^{p-1}$ for $0<t\leq 1$, with $p=\frac{n}{n-1}\in(1,2]$. 
To further estimate the right-hand side, observe that,
for each fixed $r$, the function
\begin{equation*}
g_k(t)=t^{\frac{n}{n-1}}
\left(1+\frac{\alpha_n}{n^{\frac{n}{n-1}}}
\left(\frac{r}{r_k}\right)^{\frac{n}{n-1}}\right)^{-t}
\end{equation*}
attains its maximum on $[0,\infty)$ at
\begin{equation*}
t_k=\frac{n}{(n-1)\log\left(
1+\frac{\alpha_n}{n^{\frac{n}{n-1}}}
\left(\frac{r}{r_k}\right)^{\frac{n}{n-1}}
\right)}.
\end{equation*}
Evaluating $g_k$ at $t_k$, we obtain
\begin{equation*}
r^nf_k(r)\leq Cg_k(t_k)
\leq \frac{C}{\log^{\frac{n}{n-1}}\left(
1+\frac{\alpha_n}{n^{\frac{n}{n-1}}}
\left(\frac{r}{r_k}\right)^{\frac{n}{n-1}}
\right)}.
\end{equation*}
Consequently,
\begin{equation}
\log^{\frac{n}{n-1}}\left(\frac{r}{r_k}\right)
r^nf_k(r)
\leq C\log^{\frac{n}{n-1}}\left(
1+\frac{\alpha_n}{n^{\frac{n}{n-1}}}
\left(\frac{r}{r_k}\right)^{\frac{n}{n-1}}
\right)r^nf_k(r)
\leq C.
\label{log}
\end{equation}
Fix $R>R_0$. In view of \eqref{log}, we have
\begin{align*}
\int_{B\setminus B_{Rr_k}}f_k dx
&=\omega_{n-1}\int_{Rr_k}^{1}r^{n-1}f_k(r) dr\\
&\leq\int_{Rr_k}^{1}
\frac{C}{r\log^{\frac{n}{n-1}}(r/r_k)} dr\\
&\leq C\left[
(\log R)^{-\frac{1}{n-1}}
-\left(\log\frac{1}{r_k}\right)^{-\frac{1}{n-1}}
\right]\\
&\leq C(\log R)^{-\frac{1}{n-1}}.
\end{align*}
Taking the limit superior as $k\to\infty$ and then
letting $R\to\infty$, we obtain \eqref{ball out}.

Next, we employ the weak convergence of $f_{k}dx$ in (\ref{weakly}) to establish the first assertion therein. Using (\ref{eq of uk}) and integration by parts,
we obtain 
\begin{equation}
\int_{B}\left\vert \nabla u_{k}\right\vert ^{n}dx=\int_{B}u_{k}\left(
-\Delta _{n}u_{k}\right) dx=\int_{B}f_{k}dx\rightarrow 1\text{\ \ as }%
k\rightarrow \infty \text{.}  \label{graduate}
\end{equation}%
Consequently, passing to a subsequence, $u_{k}\rightharpoonup u_{\infty }$
in $W_{0}^{1,n}\left( B\right) $ for some $u_{\infty }\in W_{0}^{1,n}\left(
B\right) $. We now claim that 
\begin{equation}
\underset{K}{\sup }u_{k}\leq C_{K}\text{\ \ for }K\subset \subset B\backslash
\left\{ 0\right\} \text{.}  \label{cla}
\end{equation}%
Indeed, by H\"older's inequality, we have
\begin{equation*}
\left\vert u_{k}\left( r\right) \right\vert \leq \int_{r}^{1}\left\vert
u_{k}^{\prime }\left( s\right) \right\vert ds\leq \omega _{n-1}^{-\frac{1}{n}%
}\left\vert \left\vert \nabla u_{k}\right\vert \right\vert _{L^{n}\left(
B\right) }\left( \log \frac{1}{\left\vert x\right\vert }\right) ^{1-\frac{1}{%
n}}\text{.}
\end{equation*}%
Let $\rho =\underset{x\in K}{\min }\left\vert x\right\vert $. Since $u_{k}$
is non-increasing, we have%
\begin{equation*}
u_{k}\left( r\right) \leq u_{k}\left( \rho \right) \leq C\left( \log \frac{1%
}{\rho }\right) ^{1-\frac{1}{n}}\text{.}
\end{equation*}%
This establishes the claim (\ref{cla}).

In what follows, we show that $u_{\infty }=0$. Since $\lambda_k\to0$ as $k\to\infty$, it follows
from \eqref{cla} that
\begin{equation*}
0\leq \lambda _{k}u_{k}^{\frac{1}{n-1}}e^{\alpha _{n}u_{k}^{\frac{n}{n-1}%
}}\leq \lambda _{k}C_{K}^{\frac{1}{n-1}}e^{\alpha _{n}C_{K}^{\frac{n}{n-1}%
}}\rightarrow 0\text{\ \ as }k\rightarrow \infty \text{,}
\end{equation*}%
which implies%
\begin{equation*}
\lambda _{k}u_{k}^{\frac{1}{n-1}}e^{\alpha _{n}u_{k}^{\frac{n}{n-1}%
}}\rightarrow 0\text{\ \ in }L_{\mathrm{loc}}^{\infty }\left( B\backslash \left\{
0\right\} \right) \text{.}
\end{equation*}%
By interior and boundary regularity estimates, we obtain
\begin{equation*}
u_{k}\rightarrow u_{\infty }\text{\ \ in }C_{\mathrm{loc}}^{1}\left( \overline{B}\backslash
\left\{ 0\right\} \right) \text{,}
\end{equation*}%
where $u_{\infty }$ satisfies $-\Delta _{n}u_{\infty }=0$ in $B\backslash
\left\{ 0\right\} $. From this we deduce that%
\begin{equation*}
u_{\infty }^{\prime }\left( r\right) =\frac{b}{r}\text{ for some constant }%
b\leq 0\text{.}
\end{equation*}%
Hence, we obtain%
\begin{equation*}
u_{\infty }=b\log r+C.
\end{equation*}%
If $b\neq0$, then
\begin{equation*}
\int_B|\nabla u_\infty|^n dx
=\omega_{n-1}|b|^n\int_0^1\frac1r dr
=+\infty,
\end{equation*}
which contradicts the fact that
$u_\infty\in W_0^{1,n}(B)$.
Thus $b=0$, and the zero boundary condition implies
that $u_\infty=0$.

Testing \eqref{eq of uk} with $u_k\varphi$ for any
$\varphi\in C^1(\overline{B})$, we obtain
\[
\begin{aligned}
\int_B|\nabla u_k|^n\varphi dx
&=\int_B f_k\varphi dx
-\int_B u_k|\nabla u_k|^{n-2}
\nabla u_k\cdot\nabla\varphi dx\\
&=\int_B f_k\varphi dx+o_k(1),
\end{aligned}
\]
where the last equality follows from H\"older's
inequality, \eqref{graduate}, and the strong
convergence of $u_k$ to $0$ in $L^n(B)$:
\begin{equation*}
\left|\int_B u_k|\nabla u_k|^{n-2}
\nabla u_k\cdot\nabla\varphi dx\right|
\leq\|\nabla\varphi\|_{L^\infty(B)}
\|u_k\|_{L^n(B)}
\|\nabla u_k\|_{L^n(B)}^{n-1}
\to0
\quad\text{as }k\to\infty.
\end{equation*}
Hence, $|\nabla u_k|^n dx\rightharpoonup\delta_0$
weakly in the sense of measures.
This completes the proof of Theorem \ref{Th1.1}.
\end{proof}

\section{Higher-order asymptotic expansion and refined energy quantization } 
In the preceding section, we showed that the Dirichlet energy of every blowing-up sequence converges to the critical level $1$. Motivated by the work of Mancini and Martinazzi~\cite{ManciniMartinazzi}, we now refine this result by deriving a second-order asymptotic expansion of the rescaled solutions.

We begin by refining the asymptotic expansion of $\eta_k$.
\begin{lemma}
\label{secondorder} Let $\varepsilon _{k}=c_{k}^{-\frac{n}{n-1}}$ and let $%
\omega $ be the function given by Lemma \ref{omegak}. Then there exists a
unique function $z\in C^{1}\left( [0,\infty )\right) $ such that, as $%
k\rightarrow \infty $, 
\begin{equation*}
\eta _{k}=\eta _{0}+\varepsilon _{k}\omega +\varepsilon
_{k}^{2}z+o(\varepsilon _{k}^{2})  \text{ in }C_{\mathrm{loc}}^{1}\left(
[0,\infty )\right) .
\end{equation*}%
Moreover, $z\left( 0\right) =z^{\prime }\left( 0\right) =0$, and there
exists a constant $C>0$ such that 
\begin{equation*}
\left\vert z\left( r\right) \right\vert \leq C\xi ,~~  \left\vert
rz^{\prime }\left( r\right) \right\vert \leq C ~~ \text{ for}~r\geq 0,
\end{equation*}%
where $\xi (r):=1+\log (1+r)$.
\end{lemma}

\begin{proof}
We write $V_{k}(r):=\frac{P_{k}(r)}{r^{n}}$ and $V_{0}(r):=\frac{P_{0}(r)}{%
r^{n}}$, with $P_{k},P_{0}$ as in \eqref{Pk}. Integrating \eqref{Pkdef} and using $P_k(0)=\eta_k(0)=0$, we have 
\begin{equation}
\left\{ 
\begin{array}{l}
\displaystyle V_{k}(r)=C_{0}\int_{0}^{1}t^{n-1}F_{\varepsilon _{k}}\left(
\eta _{k}(rt)\right)  dt, \\[2pt] 
\displaystyle\eta _{k}(r)=-\int_{0}^{r}s^{\frac{1}{n-1}}V_{k}(s)^{\frac{1}{%
n-1}} ds.%
\end{array}%
\right.  \label{redefine}
\end{equation}%
Similarly, from \eqref{P0def}, we obtain
\begin{equation}
V_{0}(r)=C_{0}\int_{0}^{1}t^{n-1}e^{\eta _{0}(rt)} dt,~~  V_{0}(0)=\frac{%
C_{0}}{n}>0.  \label{redefine1}
\end{equation}%
Set $U_{1}:=\frac{Q_{1}}{r^{n}}$, with $Q_{1}$ as in \eqref{Q1}. By %
\eqref{Qdef} and $Q_1(0)=0$, we have 
\begin{equation}
U_{1}(r)=C_{0}\int_{0}^{1}t^{n-1}e^{\eta _{0}(rt)}\left[ \omega (rt)+\frac{1%
}{n\alpha _{n}}\left( \eta _{0}(rt)+\frac{\eta _{0}^{2}(rt)}{2}\right) %
\right]  dt.  \label{RF2}
\end{equation}%
With $\chi_k$ and $\psi_k$ as in the proof of Lemma \ref{leq},
we set
\[
W_k(r):=\frac{\chi_k(r)}{\varepsilon_k^2r^n},
   \  \  
z_k(r):=\frac{\psi_k(r)}{\varepsilon_k^2}.
\]
Then
\begin{equation}
V_{k}=V_{0}+\varepsilon _{k}U_{1}+\varepsilon _{k}^{2}W_{k},  \label{Wdef}
\end{equation}%
\begin{equation}
\eta _{k}=\eta _{0}+\varepsilon _{k}\omega +\varepsilon _{k}^{2}z_{k}.
\label{zdef}
\end{equation}%
Inserting \eqref{redefine}, \eqref{redefine1} and \eqref{RF2} into %
\eqref{Wdef}, we obtain 
\begin{eqnarray}
W_{k} &=&\frac{C_{0}}{\varepsilon _{k}^{2}}
\int_{0}^{1}t^{n-1}\left\{
F_{\varepsilon _{k}}\left(\eta _{0}+\varepsilon _{k}\omega
+\varepsilon _{k}^{2}z_{k}\right)(rt)
-e^{\eta _{0}(rt)}\right. \notag \\
&&\left.-\varepsilon _{k}e^{\eta _{0}(rt)}
\left[\omega+\frac{1}{n\alpha _{n}}
\left(\eta _{0}+\frac{\eta _{0}^{2}}{2}\right)
\right](rt)\right\}dt \label{integrate} \\
&=&C_{0}\int_{0}^{1}t^{n-1}
\left[B_{k}(rt)z_{k}(rt)+H_{k}(rt)\right]dt
\notag
\end{eqnarray}
where 
\begin{equation*}
B_{k}(r)=\int_{0}^{1}F_{\varepsilon _{k}}^{\prime }\left( \eta
_{0}(r)+\varepsilon _{k}\omega (r)+\theta \varepsilon
_{k}^{2}z_{k}(r)\right)  d\theta
\end{equation*}%
and 
\[
\begin{aligned}
H_k(r)=\frac{1}{\varepsilon_k^2}\Biggl\{
& F_{\varepsilon_k}\bigl(\eta_0(r)+\varepsilon_k\omega(r)\bigr)
-e^{\eta_0(r)} \\
&-\varepsilon_k e^{\eta_0(r)}
\biggl[\omega(r)+\frac{1}{n\alpha_n}
\biggl(\eta_0(r)+\frac{\eta_0^2(r)}{2}\biggr)\biggr]
\Biggr\}.
\end{aligned}
\]
Combining \eqref{Wdef} and \eqref{zdef} with the 
definitions of $V_k$, $V_0$ and $U_1$, we obtain
\begin{equation}
z_{k}^{\prime }=-\frac{r^{\frac{1}{n-1}}}{\varepsilon _{k}^{2}}\left\{
V_{k}^{\frac{1}{n-1}}-V_{0}^{\frac{1}{n-1}}-\frac{\varepsilon _{k}}{n-1}%
V_{0}^{\frac{2-n}{n-1}}U_{1}\right\} =-r^{\frac{1}{n-1}}\left[
J_{k}(r)W_{k}(r)+L_{k}(r)\right] ,  \label{equalityzk}
\end{equation}%
where 
\begin{equation*}
J_{k}(r)=\frac{1}{n-1}\int_{0}^{1}\left( V_{0}+\varepsilon _{k}U_{1}+\theta
\varepsilon _{k}^{2}W_{k}\right) ^{\frac{2-n}{n-1}}(r) d\theta
\end{equation*}%
and 
\begin{equation*}
L_{k}(r)=\frac{2-n}{(n-1)^{2}}U^{2}_{1}(r)\int_{0}^{1}(1-\theta )\left(
V_{0}+\theta \varepsilon _{k}U_{1}\right) ^{\frac{3-2n}{n-1}} d\theta .
\end{equation*}%
In view of $z_k(0)=0$, it follows from \eqref{equalityzk} that
\begin{equation}
z_{k}(r)=-\int_{0}^{r}s^{\frac{1}{n-1}}\bigl(J_{k}(s)W_{k}(s)+L_{k}(s)\bigr)%
 ds.  \label{defz}
\end{equation}%
We claim that for every fixed $T>0$, 
\begin{equation}
\sup_{0\leq r\leq T}\left( |B_{k}|+|H_{k}|+|J_{k}|+|L_{k}|\right) \leq C_{T}.
\label{BHJL}
\end{equation}%
Indeed, by Lemma \ref{th1.1} and Lemma \ref{omegak}, for $\theta \in \lbrack 0,1]$
\begin{equation*}
\eta _{0}+\varepsilon _{k}\omega +\theta \varepsilon _{k}^{2}z_{k}=(1-\theta
)(\eta _{0}+\varepsilon _{k}\omega )+\theta \eta _{k}
\end{equation*}%
is uniformly bounded on $[0,T]$. This, together with \eqref{partial}, yields 
\begin{equation}
\sup_{0\leq r\leq T}|B_{k}|\leq C_{T}.  \label{Bdef}
\end{equation}%
By \eqref{Qrn}, \eqref{ckrn} and \eqref{phibound},
$U_1$ and $W_k$ are uniformly bounded on $[0,T]$.
Hence, by \eqref{P0rn},
\[
\begin{aligned}
V_0+\varepsilon_k U_1+\theta\varepsilon_k^2W_k
&\geq\frac{c_T}{2},\\
V_0+\theta\varepsilon_k U_1
&\geq\frac{c_T}{2}
\end{aligned}
\]
uniformly on $[0,T]$ for large $k$.
Consequently,
\begin{equation}
    \sup_{0\leq r\leq T}(|J_k(r)|+|L_k(r)|)\leq C_T.
    \label{Jdef}
\end{equation}
A direct expansion of $F_\varepsilon$ gives
\[
F_\varepsilon(t)=e^t\left[
1+\frac{\varepsilon}{n\alpha_n}
\left(t+\frac{t^2}{2}\right)
+\varepsilon^2A_n(t)+O_T(\varepsilon^3)
\right],\quad |t|\leq T,
\]
where
\[
A_n(t)=\frac{1}{n^2\alpha_n^2}
\left(\frac{2-n}{2}t^2+\frac{5-n}{6}t^3
+\frac{t^4}{8}\right).
\]
 Taking $t=\eta
_{0}+\varepsilon _{k}\omega $ and $\varepsilon =\varepsilon _{k}$ in the above expansion, we obtain, uniformly on $[0,T]$
\begin{equation}
F_{\varepsilon _{k}}\left( \eta _{0}+\varepsilon _{k}\omega \right) =e^{\eta
_{0}}\left[ 1+\varepsilon _{k}\left( \omega +\frac{1}{n\alpha _{n}}\left(
\eta _{0}+\frac{\eta _{0}^{2}}{2}\right) \right) +\varepsilon
_{k}^{2}G_{n}+O_{T}\left( \varepsilon _{k}^{3}\right) \right] ,
\label{extend F}
\end{equation}%
where 
\begin{equation}
\label{Gn}
G_{n}=\frac{\omega ^{2}}{2}+\frac{1}{n\alpha _{n}}\left( 1+2\eta _{0}+%
\frac{\eta _{0}^{2}}{2}\right) \omega +A_{n}\left( \eta _{0}\right) . 
\end{equation}
Consequently, by the definition of $H_k$,
\begin{equation}
    H_k=e^{\eta_0}G_n+O_T(\varepsilon_k),
       \  \  
    \sup_{0\leq r\leq T}|H_k(r)|\leq C_T.
    \label{Hdef}
\end{equation}
Combining \eqref{Bdef}, \eqref{Jdef} and \eqref{Hdef}, the
claim \eqref{BHJL} follows.

Combining \eqref{p'k} and \eqref{phibound} with the boundedness of $W_k$, we obtain
\begin{equation}
    \sup_{0\leq r\leq T}
    \left(|z_k(r)|+|W_k(r)|\right)\leq C_T,
    \label{3.16}
\end{equation}
and
\[
|z_k'(r)|\leq C_T r^{\frac{1}{n-1}},
   \  \   0\leq r\leq T.
\]
By the Arzel\`a--Ascoli theorem, up to a subsequence,
\[
z_k\to z\quad\text{in }C([0,T]).
\]

It follows from \eqref{partial}, \eqref{extend F}, \eqref{Hdef} and \eqref{3.16} that
\begin{align}
    B_k&\to e^{\eta_0}, \label{3.17}\\
    H_k&\to e^{\eta_0}G_n. \label{3.18}
\end{align}
The estimates \eqref{P0rn}, \eqref{Qrn} 
and \eqref{3.16} also yield
\begin{align}
    J_k&\to\frac{1}{n-1}V_0^{\frac{2-n}{n-1}},
    \label{3.19}\\
    L_k&\to\frac{2-n}{2(n-1)^2}
    V_0^{\frac{3-2n}{n-1}}U_1^2.
    \label{3.20}
\end{align}
All the above limits are uniform on $[0,T]$.

By \eqref{integrate}, \eqref{3.17} and \eqref{3.18},
the convergence of $z_k$ implies that
$W_k\to W$ in $C([0,T])$, where
\begin{equation}
    W(r)=C_0\int_0^1 t^{n-1}e^{\eta_0(rt)}
    [z(rt)+G_n(rt)] dt.
    \label{integrate of W}
\end{equation}
In view of \eqref{3.19} and \eqref{3.20}, 
passing to the limit in \eqref{defz} yields
\begin{equation}
    z(r)=-\int_0^r s^{\frac{1}{n-1}}
    \left[
    \frac{1}{n-1}V_0^{\frac{2-n}{n-1}}W
    +\frac{2-n}{2(n-1)^2}
    V_0^{\frac{3-2n}{n-1}}U_1^2
    \right](s) ds.
    \label{integrate of z}
\end{equation}
Moreover, \eqref{equalityzk} implies that 
$z_k\to z$ in $C^1([0,T])$. To establish uniqueness of $z$, let $(z_1,W_1)$ and 
$(z_2,W_2)$ be two solutions of 
\eqref{integrate of W}--\eqref{integrate of z}. Set
\[
K(r):=\sup_{0\leq s\leq r}|z_1(s)-z_2(s)|.
\]By \eqref{integrate of W} and $\eta_0\leq 0$,
\[
|W_1(r)-W_2(r)|
\leq C_0\int_0^1 t^{n-1}
|(z_1-z_2)(rt)| dt
\leq \frac{C_0}{n}K(r).
\]
From \eqref{integrate of z} and \eqref{P0rn}, we further have
\[
K(r)
\leq C_T\int_0^r s^{\frac{1}{n-1}}
|W_1(s)-W_2(s)| ds\\
\leq C_T\int_0^r s^{\frac{1}{n-1}}K(s) ds.
\]
Gr\"onwall's inequality implies $K\equiv0$, and hence the limit $z$ is unique.

Set $Q_2:=r^nW$. Upon differentiating \eqref{integrate of z}
and invoking \eqref{Q1} and \eqref{Pk}, we arrive at
\begin{equation}
\begin{aligned}
Q_2
&=-(n-1)P_0^{\frac{n-2}{n-1}}rz'
+\frac{n-2}{2(n-1)}\frac{Q_1^2}{P_0}\\
&=-(n-1)r^{n-1}|\eta_0'|^{n-2}z'+\frac{(n-1)(n-2)}{2}
r^{n-1}|\eta_0'|^{n-3}(\omega')^2.
\end{aligned}
\label{Q2de}
\end{equation}
Moreover, by \eqref{integrate of W}, $Q_{2}$ satisfies 
\begin{equation}
Q_{2}^{\prime }(r)=C_{0}r^{n-1}e^{\eta _{0}(r)}\left[ z(r)+G_{n}(r)\right]
,  Q_{2}(0)=0.  \label{eq of Q2}
\end{equation}

Finally, let $R>T\geq 1$, with $T$ to be chosen 
sufficiently large, and set
\[
M_R:=\sup_{T\leq r\leq R}|Q_2(r)|.
\]
Recall that \eqref{conver} and the proof of Lemma \ref{aloglemmas} ensure
\[
\inf_{r\geq1}(-r\eta_0'(r))>0,
   \  \  
\sup_{r\geq1}|r\omega'(r)|<\infty.
\]
Consequently, \eqref{Q2de} gives
\begin{equation}
    |rz'(r)|\leq C(1+M_R),
       \  \   T\leq r\leq R.
    \label{3.24}
\end{equation}
Integration over $[T,r]$ gives
\begin{equation}
    |z(r)|\leq |z(T)|+C(1+M_R)\log\frac{r}{T}.
    \label{3.25}
\end{equation}
On the other hand, \eqref{eq of Q2} implies
\begin{equation}
    |Q_2(r)|\leq |Q_2(T)|
    +C_0\int_T^r s^{n-1}e^{\eta_0(s)}
    \bigl(|z(s)|+|G_n(s)|\bigr) ds.
    \label{3.26}
\end{equation}
Combining \eqref{3.25} and \eqref{3.26} with 
$|G_n|\leq C\xi^4$, we find
\[
\begin{aligned}
|Q_2(r)|
&\leq C_T+CM_R\int_T^\infty
s^{n-1}e^{\eta_0(s)}\log\frac{s}{T} ds\\
&\leq C_T+\frac12 M_R
\end{aligned}
\]
for sufficiently large $T$, since
\[
s^{n-1}e^{\eta_0(s)}
=O\left(s^{-1-\frac{n}{n-1}}\right)
\quad\text{as }s\to\infty.
\]
Taking the supremum over $r\in[T,R]$, we obtain 
$M_R\leq 2C_T$. Letting $R\to\infty$, we conclude 
that $Q_2$ is bounded on $[0,\infty)$. 
Returning to \eqref{3.24} and \eqref{3.25}, we have
\begin{equation}
    |z(r)|\leq C\xi(r),   \  \   |rz'(r)|\leq C,
       \  \   r\geq 0.
    \label{3.27}
\end{equation}
This completes the proof.
\end{proof}

\begin{lemma}
\label{Phik} Let $0\leq S\leq s_{k}\leq
e^{\varepsilon _{k}^{-1/2}}$, and let $\phi :[S,s_{k}]\rightarrow \mathbb{R}$
satisfy $\varepsilon _{k}^{3}\phi =o_k(1)$ uniformly on $[S,s_{k}]$. Set 
\begin{equation*}
\eta =\eta _{0}+\varepsilon _{k}\omega +\varepsilon _{k}^{2}z+\varepsilon
_{k}^{3}\phi ,
\end{equation*}%
and 
\begin{equation*}
\Phi _{k}(r,\phi ):=\varepsilon _{k}^{-3}\left\{ F_{\varepsilon _{k}}(\eta
)-e^{\eta _{0}}\left[ 1+\varepsilon _{k}\left( \omega +\frac{1}{n\alpha _{n}}%
\left( \eta _{0}+\frac{\eta _{0}^{2}}{2}\right) \right) +\varepsilon
_{k}^{2}\left( z+G_{n}\right) \right] \right\} ,  
\end{equation*}%
where $G_{n}$ is given in (\ref{Gn}). Then 
\begin{equation}
\Phi _{k}(r,\phi )=e^{\eta _{0}}\left[ \phi +O\left( \varepsilon _{k}\xi
^{2}\right) \phi +o(1)\phi +O\left( \xi ^{6}\right) \right]   \text{%
uniformly for }r\in \lbrack S,s_{k}].  \label{Phiconcl}
\end{equation}%
Moreover, if $\phi _{1},\phi _{2}$ are two functions satisfying the same
uniform smallness condition, then 
\begin{equation}
\left\vert \Phi _{k}(r,\phi _{1})-\Phi _{k}(r,\phi _{2})\right\vert \leq
Ce^{\eta _{0}(r)}\left\vert \phi _{1}(r)-\phi _{2}(r)\right\vert   
\text{uniformly for }r\in \lbrack S,s_{k}],  \label{Phidiff}
\end{equation}%
where $C$ is independent of $k,r$ and the pair $(\phi _{1},\phi _{2})$.
\end{lemma}

\begin{proof}
Set 
\begin{equation*}
t_{\varepsilon _{k}}(r):=\eta _{0}(r)+\varepsilon _{k}\omega (r)+\varepsilon
_{k}^{2}z(r),~~  f_{\varepsilon _{k}}(r):=e^{-\eta _{0}(r)}F_{\varepsilon
_{k}}(t_{\varepsilon _{k}}(r)).
\end{equation*}%
Since $s_k\leq e^{\varepsilon_k^{-1/2}}$, we have
\begin{equation}
    \varepsilon_k\xi(r)\leq C\varepsilon_k^{1/2},
       \  \  
    \varepsilon_k\xi(r)^2\leq C,
       \  \   r\in[S,s_k].
    \label{kesi}
\end{equation}
Moreover, by \eqref{conver}, \eqref{Alog} and \eqref{3.27}, 
\begin{equation}
|\eta _{0}(r)|+|\omega (r)|+|z(r)|\leq C\xi (r).  \label{summ}
\end{equation}%
In particular, $|t_{\varepsilon_k}|\leq C\xi$ and 
$\varepsilon_k|t_{\varepsilon_k}|\to0$ uniformly 
on $[S,s_k]$. Taking the logarithm in \eqref{Taylor}
and expanding for small $|\varepsilon t|$, we have
\begin{equation}
\begin{aligned}
\log F_\varepsilon(t)
&=t+\frac{\varepsilon}{n\alpha_n}
\left(t+\frac{t^2}{2}\right)\\
&\quad+\frac{\varepsilon^2}{n^2\alpha_n^2}
\left(-\frac{n-1}{2}t^2+\frac{2-n}{6}t^3\right)
+O\left(\varepsilon^3(|t|^3+t^4)\right).
\end{aligned}
\label{logF}
\end{equation}
Inserting $t=t_{\varepsilon _{k}}(r)$ and $\varepsilon =\varepsilon _{k}$
into \eqref{logF}, we obtain 
\begin{equation}
\begin{aligned} \log f_{\varepsilon _{k}}(r)&=\varepsilon _{k}\left[ \omega
+\frac{1}{n\alpha _{n}}\left( \eta _{0}+\frac{\eta _{0}^{2}}{2}\right)
\right] \\ &\quad +\varepsilon _{k}^{2}\left[ z+\frac{1}{n\alpha
_{n}}(1+\eta _{0})\omega +\frac{1}{n^{2}\alpha _{n}^{2}}\left(
-\frac{n-1}{2}\eta _{0}^{2}+\frac{2-n}{6}\eta _{0}^{3}\right) \right]
+O\left( \varepsilon _{k}^{3}\xi ^{4}\right) . \end{aligned}  \label{logf}
\end{equation}%
uniformly on $[S,s_k]$.

From \eqref{logf}, \eqref{kesi} and \eqref{summ}, we have
\begin{equation*}
\left\vert \log f_{\varepsilon _{k}}(r)\right\vert \leq C\varepsilon _{k}\xi
^{2}.
\end{equation*}%
Applying Taylor's formula to $e^{\log f_{\varepsilon_k}}$
and using \eqref{logf}, we obtain
\begin{equation*}
\begin{aligned} f_{\varepsilon _{k}}(r)&=1+\log f_{\varepsilon
_{k}}(r)+\frac{1}{2}\left( \log f_{\varepsilon _{k}}(r)\right) ^{2}+O\left(
\varepsilon _{k}^{3}\xi ^{6}\right) \\ &=1+\varepsilon _{k}\left[ \omega
+\frac{1}{n\alpha _{n}}\left( \eta _{0}+\frac{\eta _{0}^{2}}{2}\right)
\right] +\varepsilon _{k}^{2}\left( z+G_{n}\right) +O\left( \varepsilon
_{k}^{3}\xi ^{6}\right) . \end{aligned}
\end{equation*}%
Thus 
\begin{equation}
\begin{aligned} F_{\varepsilon _{k}}\left( t_{\varepsilon _{k}}\right)
&=e^{\eta _{0}}\left[ 1+\varepsilon _{k}\left( \omega +\frac{1}{n\alpha
_{n}}\left( \eta _{0}+\frac{\eta _{0}^{2}}{2}\right) \right) \right. \\
&\quad \left. +\varepsilon _{k}^{2}\left( z+G_{n}\right) +O\left(
\varepsilon _{k}^{3}\xi ^{6}\right) \right] . \end{aligned}  \label{t_eta}
\end{equation}

For $\theta\in[0,1]$, set
$t_\theta:=t_{\varepsilon_k}+\theta\varepsilon_k^3\varphi$.
Since $\varepsilon_k^3\varphi=o(1)$ uniformly on $[S,s_k]$, by \eqref{kesi} and \eqref{summ},
\begin{equation*}
    |t_\theta-\eta_0|=o_k(1) \text{ and }
   |t_\theta|\leq C\xi,
\end{equation*}
uniformly on $[S,s_{k}]$. Substituting $t=t_{\theta }$ and $\varepsilon
=\varepsilon _{k}$ into \eqref{logF}, the expansion \eqref{logF} therefore reduces to
\[
\begin{aligned}
\log F_{\varepsilon_k}(t_\theta)
&=t_\theta+O(\varepsilon_k\xi^2)\\
&=\eta_0+O(\varepsilon_k\xi^2)+o_k(1).
\end{aligned}
\]
Hence,
\begin{equation}
F_{\varepsilon _{k}}(t_{\theta })=e^{\eta _{0}}\left( 1+O\left( \varepsilon
_{k}\xi ^{2}\right) +o_k(1)\right) .  \label{par}
\end{equation}
Since $\varepsilon_k|t_\theta|\leq C\varepsilon_k\xi=o(1)$,
we infer from \eqref{partial} and \eqref{par} that
\begin{equation}
\begin{aligned}
F_{\varepsilon_k}'(t_\theta)
&=F_{\varepsilon_k}(t_\theta)
\bigl(1+O(\varepsilon_k\xi)\bigr)\\
&=e^{\eta_0}\bigl(1+O(\varepsilon_k\xi^2)+o_k(1)\bigr).
\end{aligned}
\label{Fprim}
\end{equation}
From \eqref{t_eta} and the fundamental theorem of calculus,
\[
\begin{aligned}
\Phi_k(r,\phi)
&=\varepsilon _{k}^{-3}\left[ F_{\varepsilon
_{k}}(t_{\varepsilon _{k}}+\varepsilon _{k}^{3}\phi )-F_{\varepsilon
_{k}}(t_{\varepsilon _{k}})\right]
+e^{\eta_0}O(\xi^6)\\
&=\phi\int_0^1 F_{\varepsilon_k}'(t_\theta) d\theta
+e^{\eta_0}O(\xi^6)\\
&=e^{\eta_0}\left[
\phi+O(\varepsilon_k\xi^2)\phi
+o(1)\phi+O(\xi^6)
\right],
\end{aligned}
\]
uniformly on $[S,s_k]$.

 Finally, for two admissible functions $\phi
_{1},\phi _{2}$, the fundamental theorem of calculus gives 
\begin{equation*}
\Phi _{k}(r,\phi _{1})-\Phi _{k}(r,\phi _{2})=\left( \phi _{1}-\phi
_{2}\right) \int_{0}^{1}F_{\varepsilon _{k}}^{\prime }\left( t_{\varepsilon
_{k}}+\varepsilon _{k}^{3}\left[ \phi _{2}+\theta \left( \phi _{1}-\phi
_{2}\right) \right] \right) d\theta ,
\end{equation*}%
and \eqref{Fprim} yields \eqref{Phidiff}. This proves the lemma.
\end{proof}
Combining the second-order expansion established in Lemma \ref{secondorder} with the estimates obtained in Lemma \ref{Phik}, we derive the following asymptotic expansion of $\eta_k$ with uniform bounds on the remainder over expanding intervals.
\begin{proposition}
\label{Prop9}
\bigskip There exist $M>0$ and $T>0$ such that 
\begin{equation*}
\eta _{k}=\eta _{0}+\varepsilon _{k}\omega +\varepsilon
_{k}^{2}z+\varepsilon _{k}^{3}\phi _{k},
\end{equation*}%
with 
\begin{equation*}
\left\vert \phi _{k}(r)\right\vert \leq M\xi (r)\quad \text{for }r\in
\lbrack 0,e^{\varepsilon _{k}^{-1/2}}],  \left\vert \phi _{k}^{\prime
}(r)\right\vert \leq \frac{M}{r}\quad \text{for }r\in \lbrack
T,e^{\varepsilon _{k}^{-1/2}}],
\end{equation*}%
for $k$ large (depending on M and T).
\end{proposition}

\begin{proof}
This follows from a fixed-point argument and the uniqueness of solutions of
ODEs. We first verify that for $k$ sufficiently large,%
\begin{equation}
S_{k}:=e^{\varepsilon _{k}^{-1/2}}<r_{k}^{-1}\text{.}  \label{aloglemma}
\end{equation}%
By Lemma \ref{th1.1}, $u_{k}(r_{k})=c_{k}(1+o(1))$. Applying the radial
estimate $u_{k}(r)\leq C\left( \log \frac{1}{r}\right) ^{\frac{n-1}{n}}$ at $%
r=r_{k}$ gives 
\begin{equation*}
c_{k}(1+o(1))\leq C\left( \log \frac{1}{r_{k}}\right) ^{\frac{n-1}{n}}.
\end{equation*}%
Recalling that $\varepsilon _{k}=c_{k}^{-\frac{n}{n-1}}$, we obtain%
\begin{equation*}
\log \frac{1}{r_{k}}\geq C^{-1}\varepsilon _{k}^{-1}>\varepsilon _{k}^{-%
\frac{1}{2}}\text{,}
\end{equation*}%
for sufficiently large $k$, which yields (\ref{aloglemma}).

Set 
\begin{equation*}
R_{k}:=\varepsilon _{k}^{3}\phi _{k},~~~  \chi _{2k}:=P_{k}-P_{0}-
\varepsilon _{k}Q_{1}-\varepsilon _{k}^{2}Q_{2},
\end{equation*}%
where $Q_{1},P_{k},P_{0}$ are as in \eqref{Q1}, \eqref{Pk} and $Q_{2}$ is as
in \eqref{Q2de}. Then 
\begin{equation}
R_{k}^{\prime }(r)=-\frac{1}{r}H_{2k}(r,\chi _{2k}(r)),  \label{Rkeq}
\end{equation}
where 
\begin{equation}
\begin{aligned} H_{2k}(r,\chi ):=& \left( P_{0}+\varepsilon
_{k}Q_{1}+\varepsilon _{k}^{2}Q_{2}+\chi \right)
^{\frac{1}{n-1}}-P_{0}^{\frac{1}{n-1}}-\frac{\varepsilon
_{k}}{n-1}P_{0}^{\frac{2-n}{n-1}}Q_{1} \\ &-\frac{\varepsilon
_{k}^{2}}{n-1}P_{0}^{\frac{2-n}{n-1}}Q_{2}+\frac{(n-2)\varepsilon
_{k}^{2}}{2(n-1)^{2}}P_{0}^{\frac{3-2n}{n-1}}Q_{1}^{2}, \end{aligned}
\label{H2kdef}
\end{equation}
and, by Lemma \ref{secondorder} and Lemma \ref{Phik}, 
\begin{equation}
\chi _{2k}(r)=C_{0}\int_{0}^{r}s^{n-1}E_{2k}(s,R_{k}(s)) ds,  \label{chidef}
\end{equation}
where $E_{2k}(r,R):=\varepsilon _{k}^{3}\Phi _{k}(r,\varepsilon _{k}^{-3}R)$%
, with $\Phi _{k}$ as in Lemma \ref{Phik}.

\medskip Fix $T>0$. Since $R_{k}=o\left( \varepsilon _{k}^{2}\right) $
uniformly on $\left[ 0,T\right] $ by Lemma \ref{secondorder}, it follows
from (\ref{chidef}) and (\ref{Phiconcl}) that 
\begin{equation}
\frac{\left\vert \chi _{2k}(r)\right\vert }{r^{n}}\leq C_{T}\left(
\sup_{0\leq s\leq r}\left\vert R_{k}(s)\right\vert +\varepsilon
_{k}^{3}\right) ,\text{ }0<r\leq T\text{.}  \label{chi2kbound}
\end{equation}%
We write $V_0=P_0/r^n$, $U_1=Q_1/r^n$ and $W=Q_2/r^n$
as in Lemma~\ref{secondorder}. By \eqref{P0rn}, \eqref{Qrn}, (\ref{integrate of W}) and (\ref{chi2kbound}
\[
V_0\geq c_T>0,   \  \  
|V_0|+|U_1|+|W|\leq C_T,   \  \  
\frac{\chi_{2k}}{r^n}=o(\varepsilon_k^2)
\]
uniformly on $(0,T]$. Set $f(s)=s^{\frac{1}{n-1}}$.
Taylor's formula gives
\begin{align*}
f\left(V_0+\varepsilon_k U_1+\varepsilon_k^2 W
+\frac{\chi_{2k}}{r^n}\right)
=&f(V_0)+f'(V_0)\left(\varepsilon_k U_1
+\varepsilon_k^2 W+\frac{\chi_{2k}}{r^n}\right)\\
&\quad+\frac{\varepsilon_k^2}{2}f''(V_0)U_1^2
+O_T(\varepsilon_k^3).
\end{align*}
Substituting this into (\ref{H2kdef}), we obtain
\[
\frac{H_{2k}(r,\chi_{2k}(r))}{r^{\frac{n}{n-1}}}
=f'(V_0)\frac{\chi_{2k}(r)}{r^n}
+O_T(\varepsilon_k^3).
\]
Hence, by (\ref{Rkeq}),
\begin{equation*}
\left\vert R_{k}^{\prime }(r)\right\vert \leq C_{T}r^{\frac{1}{n-1}}\left( 
\frac{\left\vert \chi _{2k}(r)\right\vert }{r^{n}}+\varepsilon
_{k}^{3}\right) ,  0<r\leq T.  
\end{equation*}%
By Gr\"{o}nwall's lemma as in Lemma \ref{leq}, 
\begin{equation}
\left\vert R_{k}(r)\right\vert +\left\vert \chi _{2k}(r)\right\vert \leq
C_{T}\varepsilon _{k}^{3} \text{ for }  0\leq r\leq T.  \label{localthird}
\end{equation}

We next derive estimates on $[T,S_{k}]$. Fix $T_{0}\geq 1$. Since $P_{0}$ is
bounded away from zero and $Q_{1},Q_{2}$ are bounded on $[T_{0},\infty )$,
Taylor's formula yields 
\begin{equation}
\left\vert H_{2k}(r,\chi )\right\vert \leq C\left( \left\vert \chi
\right\vert +\varepsilon _{k}^{3}\right) ,  \left\vert H_{2k}(r,\chi
)-H_{2k}(r,\widehat{\chi })\right\vert \leq C\left\vert \chi -\widehat{\chi }%
\right\vert ,  \label{H2kest}
\end{equation}%
for $\chi ,\widehat{\chi }$ sufficiently small, with constants independent
of $T\geq T_{0}$. Moreover, by (\ref{Phiconcl}) and (\ref{Phidiff}), we have 
\begin{equation}
\left\vert E_{2k}(r,R)\right\vert \leq Ce^{\eta _{0}(r)}\left( \left\vert
R\right\vert +\varepsilon _{k}^{3}\xi (r)^{6}\right) ,  \left\vert
E_{2k}(r,R)-E_{2k}(r,\widehat{R})\right\vert \leq Ce^{\eta
_{0}(r)}\left\vert R-\widehat{R}\right\vert ,  \label{E2kest}
\end{equation}%
for $R,\widehat{R}=o(1)$ uniformly on $[T,S_{k}]$.

As in Lemma \ref{leq}, consider the mapping 
\begin{equation}
\widetilde{R}(r)=R_{k}(T)-\int_{T}^{r}\frac{H_{2k}(s,\chi (s))}{s}%
 ds,  \widetilde{\chi }(r)=\chi
_{2k}(T)+C_{0}\int_{T}^{r}s^{n-1}E_{2k}(s,R(s)) ds,  \label{mapping}
\end{equation}%
on the set 
\begin{equation}
\mathcal{B}_{2k}=\left\{ (R,\chi ):R(T)=R_{k}(T),\ \chi (T)=\chi _{2k}(T),\
\left\Vert R-R_{k}(T)\right\Vert _{\ast }\leq MN\varepsilon _{k}^{3},\
\left\Vert \chi \right\Vert _{\infty }\leq M\varepsilon _{k}^{3}\right\} ,
\label{B2k}
\end{equation}%
equipped with the metric of Lemma \ref{leq}, the weighted norm $\left\Vert
\cdot \right\Vert _{\ast }$ being taken on $[T,S_{k}]$. For $(R,\chi )\in 
\mathcal{B}_{2k}$, by \eqref{localthird}, 
\begin{equation*}
\left\Vert R\right\Vert _{\infty }\leq C_{T}\varepsilon
_{k}^{3}+MN\varepsilon _{k}^{3}\log (S_{k}/T)=O\left( \varepsilon
_{k}^{5/2}\right) ,
\end{equation*}%
together with (\ref{B2k}), this ensures that (\ref{H2kest}) and (\ref{E2kest}%
) hold on $\mathcal{B}_{2k}$ and that the mapping (\ref{mapping}) is well
defined for sufficiently large $k$. Since 
\begin{equation*}
\int_{T}^{\infty }r^{n-1}e^{\eta _{0}(r)}\xi (r)^{6} dr\rightarrow 0\quad 
\text{as }T\rightarrow \infty ,
\end{equation*}%
by (\ref{localthird})-(\ref{E2kest}), arguing as in Steps 3 and 4 of the
proof of Lemma \ref{leq}, we conclude that, for suitable choices of $N$, $T$
and $M$, the mapping (\ref{mapping}) is a contraction on the nonempty
complete metric space $\mathcal{B}_{2k}$. By Banach's fixed point theorem
and uniqueness for the corresponding Cauchy problem, as in Lemma \ref{leq},
we obtain%
\begin{equation*}
\left( R_{k},\chi _{2k}\right) \in \mathcal{B}_{2k}
\end{equation*}%
Consequently, 
\begin{equation*}
\left\vert R_{k}(r)\right\vert \leq C\varepsilon _{k}^{3}\xi (r), 
\left\vert \chi _{2k}(r)\right\vert \leq C\varepsilon _{k}^{3}  \text{%
for }T\leq r\leq S_{k}.
\end{equation*}%
Together with \eqref{localthird}, this gives 
\begin{equation*}
\left\vert \phi _{k}(r)\right\vert \leq C\xi (r) \text{ for } 0\leq r\leq S_{k}.
\end{equation*}%
Finally, by \eqref{Rkeq} and \eqref{H2kest}, 
\begin{equation*}
\left\vert \phi _{k}^{\prime }(r)\right\vert =\left\vert \frac{R_{k}^{\prime
}(r)}{\varepsilon _{k}^{3}}\right\vert \leq \frac{C}{r},  T\leq r\leq
S_{k}.
\end{equation*}%
This completes the proof.
\end{proof}
We next use the asymptotic expansion of $\eta_k$ to derive a refined expansion of the Dirichlet energy of $u_k$. We begin with a precise estimate of the energy in a neighborhood of the blow-up point.
\begin{proposition}
\label{Prop10} Given $s_{k}=\exp (\varepsilon _{k}^{-\gamma })$ for $\gamma
\in (0,\frac{1}{2})$, we have 
\begin{equation}
\int_{B_{r_{k}s_{k}}}\lambda _{k}u_{k}^{\frac{n}{n-1}}e^{\alpha _{n}u_{k}^{%
\frac{n}{n-1}}} dx=1+\frac{n(n-1)}{2\alpha _{n}^{2}}H_{n-1}^{(2)} %
\varepsilon _{k}^{2}+o(\varepsilon _{k}^{2}).  \label{Prop10main}
\end{equation}%
Moreover, 
\begin{equation}
-s_{k}\eta _{k}^{\prime }(s_{k})=\frac{n^{2}}{n-1}\Bigl(1+\frac{H_{n-1}}{\alpha _{n}}%
\varepsilon _{k}+O(\varepsilon _{k}^{2})\Bigr)\text{,}  \label{Prop10more}
\end{equation}%
where $H_{n-1}^{(2)}=\sum_{j=1}^{n-1}\frac{1}{j^{2}}$ and $%
H_{n-1}=\sum_{j=1}^{n-1}\frac{1}{j}$.
\end{proposition}

\begin{proof}
We write $\varepsilon $ for $\varepsilon _{k}$ for simplicity. Since $0<\gamma<\frac12$, it follows from (\ref{aloglemma}) that,
for sufficiently large $k$,
\begin{equation*}
s_{k}<\exp (\varepsilon ^{-1/2})<r_{k}^{-1}.
\end{equation*}%
Define
\[
    E_\varepsilon(t):=
    \exp\left\{
        \frac{\alpha_n}{\varepsilon}
        \left[
            \left(1+\frac{n-1}{n\alpha_n}\varepsilon t
            \right)^{\frac{n}{n-1}}-1
        \right]
    \right\}.
\]
Then
\begin{equation}
    F_\varepsilon(t)=
    \left(1+\frac{n-1}{n\alpha_n}\varepsilon t
    \right)^{\frac{1}{n-1}}E_\varepsilon(t).
    \label{DEF}
\end{equation}
With the change of variables $x=r_{k}y$, the  left-hand side of \eqref{Prop10main}
becomes 
\begin{equation}
I_{k}=\int_{B_{s_{k}}}\left( 1+\frac{n-1}{n\alpha _{n}}\varepsilon \eta
_{k}\right) ^{\frac{n}{n-1}}E_{\varepsilon }(\eta _{k}) dx.  \label{Ikdef}
\end{equation}%
Recall that $\xi(r)=1+\log(1+r)$. It follows from (\ref{rn-1}) that, for every fixed $j\geq 0$,
\begin{equation}
    \int_{\mathbb{R}^n\setminus B_s}
    e^{\eta_0}\xi^j dx
    =O\left(s^{-\frac{n}{n-1}}(1+\log s)^j\right),
    \label{tail}
\end{equation}
as $s\to\infty$.
 By Lemmas~\ref{th1.1}, \ref{aloglemmas}, \ref{secondorder} and Proposition~\ref{Prop9}, we have, uniformly on $[0,s_{k}]$,
\begin{equation}
\eta _{k}=\eta _{0}+\varepsilon \omega +\varepsilon ^{2}z+\varepsilon
^{3}\phi _{k},~~  |\eta_0|+|\omega |+|z|+|\phi _{k}|\leq C\xi .  \label{etaexp}
\end{equation}%
Since $\varepsilon\xi(s_k)^2
    =O(\varepsilon^{1-2\gamma})=o_k(1)$, it follows from (\ref{etaexp}) and Taylor's formula
that, uniformly on $[0,s_k]$,
\[
    \begin{aligned}
        \log E_\varepsilon(\eta_k)
        &=\eta_k+O(\varepsilon\eta_k^2)=\eta_0+O(\varepsilon\xi^2).
    \end{aligned}
\]
Hence,
\begin{equation}
    E_\varepsilon(\eta_k)
    =e^{\eta_0}\left(1+O(\varepsilon\xi^2)\right).
    \label{Eexp}
\end{equation}
Recall from (\ref{Pk}) and (\ref{Pkdef}) that 
\begin{equation}
P_{k}(r)=\bigl(-r\eta _{k}^{\prime }(r)\bigr)^{n-1},  P_{k}^{\prime
}(r)=C_{0}r^{n-1}F_{\varepsilon }(\eta _{k}(r)).  \label{PkdefP10}
\end{equation}%
A direct computation gives $E_{\varepsilon }^{\prime }(t)=F_{\varepsilon
}(t) $. Consequently, 
\begin{eqnarray*}
\frac{d}{dr}\bigl[r^{n}E_{\varepsilon }(\eta _{k}(r))\bigr] %
&=&nr^{n-1}E_{\varepsilon }(\eta _{k})+r^{n}F_{\varepsilon }(\eta _{k})\eta
_{k}^{\prime } \\
&=&nr^{n-1}E_{\varepsilon }(\eta _{k})-\frac{1}{C_{0}}P_{k}^{\frac{1}{n-1}%
}P_{k}^{\prime }.
\end{eqnarray*}%
Integrating the above equality over $[0,s_{k}]$ and using $P_{k}(0)=0$, we
obtain 
\begin{equation}
\int_{0}^{s_{k}}r^{n-1}E_{\varepsilon }(\eta _{k}(r))dr=\frac{s_{k}^{n}}{n}%
E_{\varepsilon }(\eta _{k}(s_{k}))+\frac{n-1}{n^{2}C_{0}}P_{k}^{\frac{n}{n-1}%
}(s_{k}).  \label{Pohozaev}
\end{equation}%
Set $m_k:=\int_{B_{s_k}}F_\varepsilon(\eta_k) dx$.
Then (\ref{PkdefP10}) gives
\begin{equation}
    \begin{aligned}
        P_k(s_k)
        &=C_0\int_0^{s_k}
        r^{n-1}F_\varepsilon(\eta_k(r)) dr=\frac{C_0}{\omega_{n-1}}m_k.
    \end{aligned}
    \label{Pkseq}
\end{equation}
Taking (\ref{Pkseq}) into (\ref{Pohozaev}), we conclude that%
\begin{equation}
\int_{B_{s_{k}}}E_{\varepsilon }(\eta _{k})dx=m_k^{\frac{n}{n-1}}+\frac{%
\omega _{n-1}}{n}s_{k}^{n}E_{\varepsilon }(\eta _{k}(s_{k}))  \label{Jk}
\end{equation}%
By \eqref{Eexp} and (\ref{rn-1}),
\[s_k^nE_\varepsilon(\eta_k(s_k))
        =s_k^ne^{\eta_0(s_k)}(1+o_k(1))=O\left(s_k^{-\frac{n}{n-1}}\right)
        =o(\varepsilon^2).\]
Consequently, (\ref{Jk}) reduces to
\begin{equation}
    \int_{B_{s_k}}E_\varepsilon(\eta_k) dx
    =m_k^{\frac{n}{n-1}}+o(\varepsilon^2).
    \label{Jkmpk}
\end{equation}
We next derive an asymptotic expansion of $m_k$
by estimating $-s_k\eta_k'(s_k)$. From (\ref{conver}),
\begin{equation}
-s_{k}\eta _{0}^{\prime }(s_{k})=\frac{n^{2}}{n-1}+O(s_{k}^{-\frac{n}{n-1}}).
\label{deofA}
\end{equation}%
Recall from the proof of Lemma~\ref{aloglemmas} that
\begin{equation}
r\omega ^{\prime }(r)=A+O\left(r^{-\frac{n}{n-1}}(\log r)^2\right),~~  A=-\frac{n^{2}%
}{\left( n-1\right) \alpha _{n}}H_{n-1}.  \label{deofB}
\end{equation}%
The estimate in Lemma~\ref{secondorder} and Proposition~\ref{Prop9} yield, 
\begin{equation}
s_{k}z^{\prime }(s_{k})=O_(1)\text{, }~~s_{k}\phi _{k}^{\prime
}(s_{k})=O_(1).  \label{deodC}
\end{equation}%
Thus, combining  \eqref{etaexp}, (\ref{deofA}), (\ref{deofB}) and (\ref%
{deodC}), we have
\begin{align*}
-s_{k}\eta _{k}^{\prime }(s_{k})& =-s_{k}\eta _{0}^{\prime
}(s_{k})-\varepsilon s_{k}\omega ^{\prime }(s_{k})-\varepsilon
^{2}s_{k}z^{\prime }(s_{k})-\varepsilon ^{3}s_{k}\phi _{k}^{\prime }(s_{k})
\\
& =\frac{n^{2}}{n-1}+\varepsilon \frac{n^{2}}{\left( n-1\right) \alpha _{n}}%
H_{n-1}+O(\varepsilon ^{2}) \\
& =\frac{n^{2}}{n-1}\Bigl(1+\frac{\varepsilon }{\alpha _{n}}%
H_{n-1}+O(\varepsilon ^{2})\Bigr)\text{.}
\end{align*}%
This proves \eqref{Prop10more}. In particular, from \eqref{Pkseq}
\[ m_k
        =\left(-\frac{(n-1)s_k\eta_k'(s_k)}{n^2}
        \right)^{n-1}
        =1+\varepsilon\frac{n-1}{\alpha_n}H_{n-1}
        +O(\varepsilon^2).
\]
We now turn to the proof of (\ref{Prop10main}). Set $y_k:=1+\frac{n-1}{n\alpha_n}\varepsilon\eta_k$.
From (\ref{Ikdef}) and (\ref{DEF}),
\begin{equation}
        I_k={}nm_k-(n-1)\int_{B_{s_k}}
        E_\varepsilon(\eta_k) dx\\
        +\int_{B_{s_k}}
        \left(y_k^{\frac{n}{n-1}}
        -ny_k^{\frac{1}{n-1}}+n-1\right)
        E_\varepsilon(\eta_k) dx.
    \label{3.65}
\end{equation}
By Taylor's formula and \eqref{etaexp}, uniformly on $[0,s_k]$,
\begin{equation}
    \begin{aligned}
        y_k^{\frac{n}{n-1}}
        -ny_k^{\frac{1}{n-1}}+n-1=&\frac{n}{2(n-1)}(y_k-1)^2
        +O(|y_k-1|^3)\\
        =&\frac{n-1}{2n\alpha_n^2}
        \varepsilon^2\eta_0^2+O(\varepsilon^3\xi^3).
    \end{aligned}
    \label{hyk}
\end{equation}
Substituting (\ref{hyk}) and (\ref{Eexp}) into (\ref{3.65})
and applying (\ref{tail}), we find
\begin{equation*}
        I_k={}nm_k-(n-1)\int_{B_{s_k}}
E_\varepsilon(\eta_k)dx\\
        +\frac{n-1}{2n\alpha_n^2}\varepsilon^2
\int_{\mathbb{R}^n}e^{\eta_0}\eta_0^2dx
        +O(\varepsilon^3).
\end{equation*}
In view of (\ref{Jkmpk}), this reduces to
\begin{equation*}
        I_k={}nm_k-(n-1)m_k^{\frac{n}{n-1}}
        +\frac{n-1}{2n\alpha_n^2}\varepsilon^2
        \int_{\mathbb{R}^n}e^{\eta_0}\eta_0^2 dx
        +o(\varepsilon^2).
\end{equation*}

Let $g\left( y\right) =ny-\left( n-1\right) y^{\frac{n}{n-1}}$. Then the Taylor expansion
of $g$ at $1$ is%
\begin{equation*}
    \begin{aligned}
        g(m_k)
        &=1-\frac{n}{2(n-1)}(m_k-1)^2
        +O(|m_k-1|^3)\\
        &=1-\frac{n(n-1)}{2\alpha_n^2}
        H_{n-1}^2\varepsilon^2+O(\varepsilon^3).
    \end{aligned}
\end{equation*}
which implies 
\begin{equation}
I_{k}=1+K_{n}\varepsilon ^{2}+o(\varepsilon ^{2})\text{,}~~  ~K_{n}=\frac{%
n-1}{2n\alpha _{n}^{2}}\left( \int_{\mathbb{R}^{n}}e^{\eta _{0}}\eta
_{0}^{2}dx-n^{2}H_{n-1}^{2}\right) .  \label{Ikexp}
\end{equation}
To evaluate $K_n$, set 
\begin{equation*}
t=\frac{\frac{\alpha _{n}}{n^{\frac{n}{n-1}}}r^{\frac{n}{n-1}}}{1+\frac{%
\alpha _{n}}{n^{\frac{n}{n-1}}}r^{\frac{n}{n-1}}}.
\end{equation*}%
Then $\eta_0=n\log(1-t)$, and for $\tau>-1$,
\begin{eqnarray*}
\int_{\mathbb{R}^{n}}e^{\eta _{0}}e^{\tau \eta _{0}/n}dx
&=&(n-1)\int_{0}^{1}t^{n-2}(1-t)^{\tau } dt \\
&=&\frac{\Gamma (n)\Gamma (1+\tau )}{\Gamma (n+\tau )}=\prod_{j=1}^{n-1}%
\frac{j}{j+\tau }.
\end{eqnarray*}%
Differentiating twice at $\tau =0$ yields 
\begin{equation}
 \int_{\mathbb{%
R}^{n}}e^{\eta _{0}}\eta _{0}^{2}dx=n^{2}\bigl(H_{n-1}^{(2)}+H_{n-1}^{2}%
\bigr).  \label{moments}
\end{equation}%
Inserting \eqref{moments} into \eqref{Ikexp} yields 
\begin{equation*}
K_{n}=\frac{n(n-1)}{2\alpha _{n}^{2}}H_{n-1}^{(2)}>0.   
\end{equation*}%
Combining this with \eqref{Ikdef} and \eqref{Ikexp} proves \eqref{Prop10main}%
. We complete the proof.
\end{proof}
We now turn to the complementary region
$B\setminus B_{r_ks_k}$, for which we have the following result.
\begin{proposition}
\label{Prop11} Under the assumptions of Proposition~\ref{Prop10}, we have 
\begin{equation}
\int_{B\setminus B_{r_{k}s_{k}}}\lambda _{k}u_{k}^{\frac{n}{n-1}}e^{\alpha
_{n}u_{k}^{\frac{n}{n-1}}} dx=\frac{e^{-H_{n-1}}\Gamma (\frac{2n-1}{n-1})}{%
\alpha _{n}^{\frac{n}{n-1}}}\varepsilon _{k}^{\frac{n}{n-1}}+o(\varepsilon
_{k}^{\frac{n}{n-1}}).  \label{Prop11ext}
\end{equation}
\end{proposition}

\begin{proof}
As before, write $\varepsilon $ = $\varepsilon _{k}$. Set 
\begin{equation*}
L_{k}=P_{k}^{\frac{1}{n-1}}(s_{k})=-s_{k}\eta _{k}^{\prime }(s_{k}).
\end{equation*}%
Then \eqref{Prop10more} reads, 
\begin{equation}
L_{k}=\frac{n^{2}}{n-1}\left( 1+\frac{H_{n-1}}{\alpha _{n}}\varepsilon
+O(\varepsilon ^{2})\right) .  \label{thetak}
\end{equation}%
Using \eqref{etaexp} and (\ref{conver}), we get 
\begin{equation}
\eta _{k}(s_{k})=-\frac{n^{2}}{n-1}\log s_{k}-n\log \frac{\alpha _{n}}{n^{\frac{n}{n-1}}}%
+o_{k}(1).  \label{etask}
\end{equation}
Since $P_{k}^{\prime }=C_{0}r^{n-1}F_{\varepsilon }(\eta _{k})\geq
0$, 
\begin{equation*}
-r\eta _{k}^{\prime }(r)\geq L_{k}.
\end{equation*}%
for $s_{k}\leq r\leq r_{k}^{-1}$.
Integrating this inequality yields 
\begin{equation}
\eta _{k}(r)\leq \bar{\eta}_{k}(r):= \eta _{k}(s_{k})-L_{k}\log (r/s_{k}).
\label{logub}
\end{equation}%
Define 
\begin{equation}
R_{k}=s_{k}\exp \Bigl(\frac{(\frac{n-1}{n\alpha _{n}}\varepsilon )^{-1}+\eta
_{k}(s_{k})}{L_{k}}\Bigr).  \label{Rkstar}
\end{equation}%
Using $\eta _{k}(r_{k}^{-1})=-(\frac{n-1}{n\alpha _{n}}\varepsilon )^{-1}$
and \eqref{logub}, we deduce that $r_{k}^{-1}\leq R_{k}$.

Let $t=\log(R_k/r)$ and set
\[
    t_{0,k}:=\log(R_kr_k),   \  \  
    t_{1,k}:=\log(R_k/s_k).
\]
Since $s_k\leq r_k^{-1}\leq R_k$, we have
$0\leq t_{0,k}\leq t_{1,k}$ and $t_{1,k}=O({\varepsilon}^{-1})$.

Define
 \[
    \begin{aligned}
        Y_k(t)&:=1+\frac{n-1}{n\alpha_n}\varepsilon
        \eta_k(R_ke^{-t}),\\
        v_k(t)&:=\frac{n-1}{n\alpha_n}\varepsilon L_kt.
    \end{aligned}
\]
 In view of (\ref{logub}) and (\ref{Rkstar}),
\begin{equation}
    0\leq Y_k(t)\leq v_k(t),
       \  \   t\in[t_{0,k},t_{1,k}].
    \label{3.78}
\end{equation}
and 
\[
    0\leq v_k(t)\leq v_k(t_{1,k})
    =1+\frac{n-1}{n\alpha_n}
    \varepsilon\eta_k(s_k)<1
\]
for $t\in[0,t_{1,k}]$.
With \eqref{thetak} and \eqref{etask}, the definition (\ref{Rkstar}) gives
\[
    \log R_k
    =\frac{\alpha_n}{n\varepsilon}
    -\frac{n-1}{n}\log\frac{\alpha_n}{n^{\frac{n}{n-1}}}
    -\frac{H_{n-1}}{n}+o_k(1).
\] 
  Consequently,
\begin{equation}
\hat{R}_{k}:=R_{k}^{n}e^{-\alpha _{n}/\varepsilon }\rightarrow \frac{%
n e^{-H_{n-1}}}{\omega _{n-1}} \label{limitRstar}
~~\text{as}~ k\rightarrow +\infty.
\end{equation}

For $j\in \{\frac{1}{n-1},\frac{n}{n-1}\}$, define 
\begin{equation}
G_{j,k}(t)=\Bigl(\frac{v_{k}(t)}{\varepsilon }\Bigr)^{j}\exp \Bigl(-nt+\frac{%
\alpha _{n}}{\varepsilon }v_{k}^{\frac{n}{n-1}}(t)\Bigr),~~~  0\leq t\leq
t_{1,k}.  \label{Gjk}
\end{equation}%
Since $\frac{n^2}{(n-1)L_k}=1+O(\varepsilon)$ by (\ref{thetak}),
\[
    \begin{aligned}
        -nt+\frac{\alpha_n}{\varepsilon}v_k^{\frac{n}{n-1}}
        &=\frac{\alpha_n}{\varepsilon}
        \left(v_k^{\frac{n}{n-1}}
        -\frac{n^2v_k}{(n-1)L_k}\right)\\
        &=-\frac{\alpha_n}{\varepsilon}
        \left(v_k-v_k^{\frac{n}{n-1}}\right)+O(1)
    \end{aligned}
\]
uniformly on $[0,t_{1,k}]$.
For some constant $\delta=\delta(n)>0$,
\begin{equation*}
    v-v^{\frac{n}{n-1}}
    \geq\delta\min\{v,1-v\},
    \quad 0\leq v\leq1.
\end{equation*}
Hence, for $0\leq t\leq t_{1,k}$,
\begin{equation}
    \exp\left(-nt+\frac{\alpha_n}{\varepsilon}
    v_k^{\frac{n}{n-1}}\right)
    \leq C\exp\left(
    -\frac{\alpha_n\delta}{\varepsilon}
    \min\{v_k,1-v_k\}\right).\label{decays}
\end{equation}
For $v_k(t)\leq\frac12$, (\ref{decays}) and (\ref{thetak}) imply
\begin{equation}
    G_{j,k}(t)\leq Ct^je^{-c_0t},
    \label{3.83}
\end{equation}
where $c_0>0$ is independent of $k$.

For $v_k(t)>\frac12$, we note that
\[
        1-v_k(t)
        \geq 1-v_k(t_{1,k})
        =-\frac{n-1}{n\alpha_n}
        \varepsilon\eta_k(s_k)\geq\frac{n}{2\alpha_n}
        \varepsilon\log s_k
\]
for sufficiently large $k$, by (\ref{etask}).
Consequently, (\ref{decays}) reduces to the bound
\begin{equation}
    G_{j,k}(t)\leq
    C\varepsilon^{-j}s_k^{-n\delta/2},
       \  \   v_k(t)>\frac12.\label{3.84}
\end{equation}
The estimates (\ref{3.83}) and (\ref{3.84}), together with
$t_{1,k}=O(\varepsilon^{-1})$, give
\[
        \int_0^{t_{1,k}}(1+t)
        G_{\frac{1}{n-1},k}(t) dt
        \leq C\int_0^\infty
        (1+t)t^{\frac{1}{n-1}}e^{-c_0t} dt
        +C\varepsilon^{-2-\frac{1}{n-1}}
        s_k^{-n\delta/2}\leq C.
\]
Using $r=R_ke^{-t}$ and (\ref{3.78})--(\ref{Gjk}),
\begin{equation}
    \begin{aligned}
        &\int_{s_k}^{r_k^{-1}}r^{n-1}
        F_\varepsilon(\eta_k(r))
        \left(1+\log\frac{R_k}{r}\right) dr\\
        &=\widehat R_k\int_{t_{0,k}}^{t_{1,k}}
        (1+t)Y_k^{\frac{1}{n-1}}
        \exp\left(-nt+\frac{\alpha_n}{\varepsilon}
        Y_k^{\frac{n}{n-1}}\right) dt\\\label{3.85}
        &\leq\widehat R_k\varepsilon^{\frac{1}{n-1}}
        \int_0^{t_{1,k}}(1+t)
        G_{\frac{1}{n-1},k}(t) dt\\
        &=O\left(\varepsilon^{\frac{1}{n-1}}\right).
    \end{aligned}
\end{equation}
In particular, for $s_k\leq r\leq r_k^{-1}$,
\begin{equation}
        0\leq P_k(r)-P_k(s_k)
        =C_0\int_{s_k}^{r}\rho^{n-1}
        F_\varepsilon(\eta_k(\rho)) d\rho
        \leq C\varepsilon^{\frac{1}{n-1}}.\label{3.86}
\end{equation}
Integrating $-r\eta_k'=P_k^{\frac{1}{n-1}}$
and recalling (\ref{Rkstar}), we obtain
\[
        \int_{s_k}^{r_k^{-1}}
        P_k^{\frac{1}{n-1}}(r)\frac{dr}{r}
        =\eta_k(s_k)-\eta_k(r_k^{-1})
        =L_k\log\frac{R_k}{s_k}.
\]
Since $P_k(r)\geq P_k(s_k)=L_k^{n-1}\geq c>0$,
the mean value theorem, together with (\ref{3.86}), yields
\begin{equation*}
    \begin{aligned}
        0\leq L_kt_{0,k}
        &=\int_{s_k}^{r_k^{-1}}
        \left(P_k^{\frac{1}{n-1}}(r)-L_k\right)
        \frac{dr}{r}\\
        &\leq C\int_{s_k}^{r_k^{-1}}
        \left(P_k(r)-P_k(s_k)\right)\frac{dr}{r}\\
        &\leq C\int_{s_k}^{r_k^{-1}}
    \left(\int_{s_k}^{r}
        \rho^{n-1}F_\varepsilon(\eta_k(\rho))d\rho
        \right)\frac{dr}{r}\\
        &=C\int_{s_k}^{r_k^{-1}}
        \rho^{n-1}F_\varepsilon(\eta_k(\rho))
        \log\frac{r_k^{-1}}{\rho}d\rho\\
        &=O\left(\varepsilon^{\frac{1}{n-1}}\right),
    \end{aligned}
\end{equation*}
where the last estimate follows from (\ref{3.85})
and $r_k^{-1}\leq R_k$. Hence,
\begin{equation*}
t_{0,k}=O\left(\varepsilon^{\frac{1}{n-1}}\right)
    =o_k(1).
\end{equation*}
To evaluate the integral in (\ref{Prop11ext}), we first deduce
from \eqref{3.86} and \eqref{thetak} that
\begin{equation}
P_{k}^{\frac{1}{n-1}}(r)=\frac{n^{2}}{n-1}+o_{k}(1)  \text{ uniformly
for }s_{k}\leq r\leq r_{k}^{-1}.  \label{Pqunif}
\end{equation}%

Set
\[
J_k:=\int_{B\setminus B_{r_ks_k}}
\lambda_k u_k^{\frac{n}{n-1}}
e^{\alpha_n u_k^{\frac{n}{n-1}}} dx.
\]
By the definitions of $Y_k$ and \eqref{limitRstar}, we have
\begin{equation}
\varepsilon^{-\frac{n}{n-1}}J_k
=\omega_{n-1}\widehat R_k
\int_{t_{0,k}}^{t_{1,k}}
e^{-nt}\left(\frac{Y_k(t)}{\varepsilon}\right)^{\frac{n}{n-1}}
\exp\left(\frac{\alpha_n}{\varepsilon}
Y_k(t)^{\frac{n}{n-1}}\right) dt.\label{Ikout}
\end{equation}
Since $t_{0,k}\to 0$ and $t_{1,k}\to\infty$,
for any fixed $t>0$, we have $t_{0,k}<t<t_{1,k}$
for sufficiently large $k$.
Recall that%
\begin{equation*}
\eta _{k}\left( r_{k}^{-1}\right) =-\frac{n\alpha _{n}}{\left( n-1\right)
\varepsilon }\text{, \ }\eta _{k}^{\prime }\left( r\right) =-\frac{P_{k}^{%
\frac{1}{n-1}}\left( r\right) }{r},
\end{equation*}%
we obtain 
\begin{eqnarray*}
\frac{Y_{k}(t)}{\varepsilon } &=&\frac{n-1}{n\alpha _{n}}\left[ \eta
_{k}\left( R_{k}e^{-t}\right) -\eta _{k}\left( r_{k}^{-1}\right) \right] \\
&=&\frac{n-1}{n\alpha _{n}}\int_{R_{k}e^{-t}}^{r_{k}^{-1}}\left( -\eta
_{k}^{\prime }\left( r\right) \right) dr \\
&=&\frac{n-1}{n\alpha _{n}}\int_{R_{k}e^{-t}}^{r_{k}^{-1}}\frac{P_{k}^{\frac{%
1}{n-1}}\left( r\right) }{r}dr,
\end{eqnarray*}%
which, together with \eqref{Pqunif} yields 
\begin{equation*}
\frac{Y_{k}(t)}{\varepsilon }=\frac{n}{\alpha _{n}}(t-t_{0,k})+o_{k}(1)%
\rightarrow \frac{n}{\alpha _{n}}t.
\end{equation*}%
This also gives $\frac{Y_{k}(t)^{\frac{n}{n-1}}}{\varepsilon }=O(\varepsilon
^{\frac{1}{n-1}})$ for fixed $t>0$. Consequently, as $k\rightarrow +\infty$,
\begin{equation*}
e^{-nt}\left( \frac{Y_{k}(t)}{\varepsilon }\right) ^{\frac{n}{n-1}}\exp
\left( \frac{\alpha _{n}}{\varepsilon }Y_{k}^{\frac{n}{n-1}}(t)\right)
\rightarrow e^{-nt}\left( \frac{n}{\alpha _{n}}t\right) ^{\frac{n}{n-1}}%
\text{.}
\end{equation*}%
By (\ref{3.78}) and (\ref{3.83}), for $t\in \left[ t_{0,k},t_{1,k}\right]
\cap \left\{ v_{k}\left( t\right) \leq \frac{1}{2}\right\} $, we have%
\begin{eqnarray*}
0 &\leq &e^{-nt}\left( \frac{Y_{k}(t)}{\varepsilon }\right) ^{\frac{n}{n-1}%
}\exp \left( \frac{\alpha _{n}}{\varepsilon }Y_{k}^{\frac{n}{n-1}}(t)\right)
\\
&\leq &e^{-nt}\left( \frac{v_{k}\left( t\right) }{\varepsilon }\right) ^{%
\frac{n}{n-1}}\exp \left( \frac{\alpha _{n}}{\varepsilon }v_{k}^{\frac{n}{n-1%
}}(t)\right) =G_{\frac{n}{n-1},k}\left( t\right) \leq Ct^{\frac{n}{n-1}%
}e^{-c_{0}t}\text{.}
\end{eqnarray*}%
Note that $C\int_{0}^{\infty }t^{\frac{n}{n-1}}e^{-c_{0}t}dt<+\infty $, we
deduce from the dominated convergence theorem that%
\begin{eqnarray}
&&\underset{k\rightarrow \infty }{\lim }\int_{\left\{ \left[ t_{0,k},t_{1,k}%
\right] \cap \left\{ v_{k}\left( t\right) \leq \frac{1}{2}\right\} \right\}
}e^{-nt}\left( \frac{Y_{k}\left( t\right) }{\varepsilon }\right) ^{\frac{n}{%
n-1}}\exp \left( \frac{\alpha _{n}}{\varepsilon }Y_{k}^{\frac{n}{n-1}%
}(t)\right) dt  \label{xiao} \\
&=&\int_{0}^{\infty }e^{-nt}\left( \frac{n}{\alpha _{n}}t\right) ^{\frac{n}{%
n-1}}dt  \notag \\
&=&\frac{1}{n\alpha _{n}^{\frac{n}{n-1}}}\int_{0}^{\infty }s^{\frac{n}{n-1}%
}e^{-s}ds  \notag \\
&=&\frac{\Gamma \left( \frac{2n-1}{n-1}\right) }{n\alpha _{n}^{\frac{n}{n-1}}}%
\text{.}  \notag
\end{eqnarray}%
On the remaining domain $\left\{ v_{k}> 1/2\right\} $, it follows from (%
\ref{3.84}) and (\ref{3.78}) that%
\begin{equation}\label{da}
\begin{aligned}
&\quad \int_{[t_{0,k},t_{1,k}]\cap\{v_k(t)>1/2\}}
e^{-nt}\left(\frac{Y_k(t)}{\varepsilon}\right)^{\frac{n}{n-1}}
\exp\left(\frac{\alpha_n}{\varepsilon}
Y_k^{\frac{n}{n-1}}(t)\right) dt\\
&\leq \int_{[t_{0,k},t_{1,k}]\cap\{v_k(t)>1/2\}}
G_{\frac{n}{n-1},k}(t) dt=o_k(1).
\end{aligned}
\end{equation}
Combining (\ref{xiao}) and (\ref{da}), we obtain%
\begin{equation*}
\underset{k\rightarrow \infty }{\lim }\int_{t_{0,k}}^{t_{1,k}}e^{-nt}\left( 
\frac{Y_{k}\left( t\right) }{\varepsilon }\right) ^{\frac{n}{n-1}}\exp
\left( \frac{\alpha _{n}}{\varepsilon }Y_{k}^{\frac{n}{n-1}}(t)\right) dt=%
\frac{\Gamma \left( \frac{2n-1}{n-1}\right) }{n\alpha _{n}^{\frac{n}{n-1}}}%
\text{.}
\end{equation*}%
Together with \eqref{limitRstar} and \eqref{Ikout}, we have 
\begin{eqnarray*}
\lim_{k\rightarrow \infty }\varepsilon ^{-\frac{n}{n-1}}J_{k}
&=&n e^{-H_{n-1}}\Bigl(\frac{n}{\alpha _{n}}\Bigr)^{\frac{n}{n-1}%
}\int_{0}^{\infty }t^{\frac{n}{n-1}}e^{-nt} dt \\
&=&n e^{-H_{n-1}}\Bigl(\frac{n}{\alpha _{n}}\Bigr)^{\frac{n}{n-1}}\frac{%
\Gamma (\frac{2n-1}{n-1})}{n^{\frac{2n-1}{n-1}}}=\frac{e^{-H_{n-1}}\Gamma
\left( \frac{2n-1}{n-1}\right) }{\alpha _{n}^{\frac{n}{n-1}}}\text{.}
\end{eqnarray*}%
This is precisely \eqref{Prop11ext} and we complete the proof.
\end{proof}
We are now in a position to give the proof of Theorem \ref{Th1.2}.
\begin{proof}[Proof of Theorem \protect\ref{Th1.2}]
Testing \eqref{eq of uk} with $u_{k}$ and using Propositions~\ref{Prop10}
and \ref{Prop11}, we obtain 
\begin{eqnarray*}
\int_{B}|\nabla u_{k}|^{n} dx &=&\int_{B}\lambda _{k}u_{k}^{\frac{n}{n-1}%
}e^{\alpha _{n}u_{k}^{\frac{n}{n-1}}} dx \\
&=&\left( \int_{B_{r_{k}s_{k}}}+\int_{B\setminus B_{r_{k}s_{k}}}\right)
\lambda _{k}u_{k}^{\frac{n}{n-1}}e^{\alpha _{n}u_{k}^{\frac{n}{n-1}}} dx \\
&=&1+\frac{n(n-1)H_{n-1}^{(2)}}{2\alpha _{n}^{2}}\varepsilon
_{k}^{2}+o(\varepsilon _{k}^{2})+\frac{e^{-H_{n-1}}\Gamma (\frac{2n-1}{n-1})%
}{\alpha _{n}^{\frac{n}{n-1}}}\varepsilon _{k}^{\frac{n}{n-1}}+o(\varepsilon
_{k}^{\frac{n}{n-1}}).
\end{eqnarray*}%
This completes the proof.
\end{proof}
\begin{proof}[Proof of Corollary \ref{1.55}]
For $n=2$, we have $\alpha_2=4\pi$, $H_1=H_1^{(2)}=1$ and
$\Gamma(3)=2$.
In view of Propositions~\ref{Prop10} and~\ref{Prop11}, we obtain
\[
\begin{aligned}
\int_{B_{r_ks_k}}\lambda_k u_k^2e^{4\pi u_k^2} dx
&=1+\frac{1}{16\pi^2}c_k^{-4}+o(c_k^{-4}),\\
\int_{B\setminus B_{r_ks_k}}\lambda_k u_k^2e^{4\pi u_k^2} dx
&=\frac{1}{8e\pi^2}c_k^{-4}+o(c_k^{-4}).
\end{aligned}
\]
Consequently,
\[
\begin{aligned}
\int_B|\nabla u_k|^2dx
&=\int_B\lambda_k u_k^2e^{ 4\pi u_k^2}dx\\
&=1+\frac{1}{16\pi^2c_k^4}
\left(1+\frac{2}{e}\right)+o(c_k^{-4}).
\end{aligned}
\]
For $n\geq3$, we have $1<\frac{n}{n-1}<2$, and hence
\[
\varepsilon_k^2=o\left(\varepsilon_k^{\frac{n}{n-1}}\right).
\]
Thus, the assertion for $n\geq 3$ follows from Theorem~\ref{Th1.2}.
This completes the proof.
\end{proof}

Finally, we give the

\begin{proof}[Proof of Corollary \ref{cor:multiplicity}]
By radial shooting theory (see \cite[Lemma~2.1]{Adimurthi-2016}), for each $c>0$
there exists a unique pair $(\lambda_c,u_c)$,
with $\lambda_c>0$ and $u_c$ radially symmetric,
satisfying
\begin{equation}\label{eq:shooting}
\begin{cases}
-\Delta_n u_c
=\lambda_c u_c^{\frac{1}{n-1}}
e^{\alpha_n u_c^{\frac{n}{n-1}}}
&\text{in } B,\\
u_c>0 &\text{in } B,\\
u_c=0 &\text{on } \partial B,\\
u_c(0)=c.
\end{cases}
\end{equation}
Moreover, the function
\[
    \mathcal{E}(c):=\int_B|\nabla u_c|^n dx
\]
is continuous on $(0,+\infty)$.

Testing \eqref{eq:shooting} with $u_c$ and
using (\ref{eig}), we obtain
\begin{align*}
    \mathcal{E}(c)
    &=\lambda_c\int_B
    u_c^{\frac{n}{n-1}}
    e^{\alpha_n u_c^{\frac{n}{n-1}}} dx\\
    &\leq\lambda_1(B)|B|c^n
    e^{\alpha_n c^{\frac{n}{n-1}}},
\end{align*}
which implies
\[
    \lim_{c\to0^+}\mathcal{E}(c)=0.
\]
On the other hand, Theorem~\ref{Th1.2} yields
\[
    \lim_{c\to+\infty}\mathcal{E}(c)=1,
\]
with $\mathcal{E}(c)>1$ for all sufficiently
large $c$.

Consequently, by the continuity of $\mathcal{E}$
and its limiting behavior at zero and infinity,
we have
\[
    1<\alpha^*:=\max_{c>0}\mathcal{E}(c)<+\infty.
\]
Let $c_*>0$ be such that
$\mathcal{E}(c_*)=\alpha^*$.
For every $\alpha\in(1,\alpha^*)$, there exist $c_1,c_2>0$ with
$c_1<c_*<c_2$ such that
\[
    \mathcal{E}(c_1)=\mathcal{E}(c_2)=\alpha.
\]
Hence $u_{c_1}$ and $u_{c_2}$ are two distinct
positive critical points of $M|_{E_\alpha}$.

Finally, by the uniqueness of the radial shooting solution,
every positive critical point of $M|_{E_\alpha}$
belongs to the family $\{u_c:c>0\}$.
The definition of $\alpha^*$ therefore implies
that $M|_{E_\alpha}$ admits no positive critical
points whenever $\alpha>\alpha^*$.
\end{proof}

\noindent School of Mathematics and Statistics, Wuhan University, Wuhan, 430072, P. R. China.\\
\textit{Email address:} jiangrou2023@126.com

\vspace{8pt}
\noindent School of Mathematics and Statistics, Nanjing University of Science and Technology, Nanjing, 210094, P. R. China.\\
\textit{Email address:}   jzxjw88@126.com

\vspace{8pt}
\noindent School of Mathematics and Statistics, Nanjing University of Science and Technology, Nanjing, 210094, P. R. China.\\
\textit{Email address:}  zhumaochun2006@126.com

\end{document}